\documentclass{compositio}
\usepackage{amsmath}
\usepackage{booktabs}
\usepackage{array}
\providecommand{\noopsort}[1]{} 
\usepackage{enumitem}
\setlist[enumerate]{label=\textup{(\arabic*)}}
\usepackage[colorlinks=true,linkcolor=blue,citecolor=blue,urlcolor=blue,linktoc=page]{hyperref}
\usepackage[pagewise, mathlines]{lineno}

\newcommand{\Z}{\mathbb{Z}}
\newcommand{\Q}{\mathbb{Q}}
\newcommand{\F}{\mathbb{F}}

\newcommand{\C}{\mathbb{C}}
\newcommand{\wh}[1]{\widehat{#1}}
\newcommand{\hZ}{\wh{\Z}}
\newcommand{\GL}{\mathrm{GL}}
\newcommand{\SL}{\mathrm{SL}}
\newcommand{\PGL}{\mathrm{PGL}}
\newcommand{\PSL}{\mathrm{PSL}}
\newcommand{\Out}{\mathrm{Out}}
\newcommand{\Aut}{\mathrm{Aut}}
\newcommand{\Inn}{\mathrm{Inn}}
\newcommand{\Hom}{\mathrm{Hom}}
\newcommand{\Epi}{\mathrm{Epi}}
\newcommand{\Sym}{\mathrm{Sym}}
\newcommand{\tr}{\mathrm{tr}}
\DeclareMathOperator{\ord}{ord}
\newcommand{\Pic}{\mathrm{Pic}}
\newcommand{\Frob}{\mathrm{Frob}}
\DeclareMathOperator{\Fix}{Fix}
\newcount\nowhh\newcount\nowmm
\newcommand{\now}{\nowhh=\time\divide\nowhh by 60\relax\nowmm=\nowhh\multiply\nowmm by -60\relax\advance\nowmm by \time\ifnum\nowhh<10 0\fi\the\nowhh:\ifnum\nowmm<10 0\fi\the\nowmm}

\usepackage{aliascnt}
\newcommand{\sharedthm}[2]{%
  \newaliascnt{#1}{theorem}\newtheorem{#1}[#1]{#2}\aliascntresetthe{#1}%
  \expandafter\providecommand\csname #1autorefname\endcsname{#2}}
\makeatletter\thm@style{plain}\makeatother
\newtheorem{theorem}{Theorem}[section]
\sharedthm{proposition}{Proposition}
\sharedthm{lemma}{Lemma}
\sharedthm{corollary}{Corollary}
\makeatletter\thm@style{definition}\makeatother
\sharedthm{conjecture}{Conjecture}
\sharedthm{question}{Question}
\sharedthm{definition}{Definition}
\sharedthm{example}{Example}
\makeatletter\thm@style{remark}\makeatother
\sharedthm{remark}{Remark}
\makeatletter\thm@style{plain}\makeatother
\newtheorem{alphathm}{Theorem}

\usepackage{cleveref}
\crefname{theorem}{Theorem}{Theorems}
\crefname{alphathm}{Theorem}{Theorems}
\crefname{proposition}{Proposition}{Propositions}
\crefname{lemma}{Lemma}{Lemmas}
\crefname{corollary}{Corollary}{Corollaries}
\crefname{conjecture}{Conjecture}{Conjectures}
\crefname{question}{Question}{Questions}
\crefname{definition}{Definition}{Definitions}
\crefname{example}{Example}{Examples}
\crefname{remark}{Remark}{Remarks}
\Crefname{theorem}{Theorem}{Theorems}
\Crefname{alphathm}{Theorem}{Theorems}
\Crefname{proposition}{Proposition}{Propositions}
\Crefname{lemma}{Lemma}{Lemmas}
\Crefname{corollary}{Corollary}{Corollaries}
\Crefname{conjecture}{Conjecture}{Conjectures}
\Crefname{question}{Question}{Questions}
\Crefname{definition}{Definition}{Definitions}
\Crefname{example}{Example}{Examples}
\Crefname{remark}{Remark}{Remarks}
\crefname{table}{Table}{Tables}
\Crefname{table}{Table}{Tables}
\crefformat{section}{\S#2#1#3}
\Crefformat{section}{Section~#2#1#3}
\Crefrangeformat{section}{Sections~#3#1#4--#5#2#6}
\Crefmultiformat{section}{Sections~#2#1#3}{ and #2#1#3}{, #2#1#3}{ and #2#1#3}
\crefrangeformat{section}{\S\S#3#1#4--#5#2#6}
\crefmultiformat{section}{\S\S#2#1#3}{ and #2#1#3}{, #2#1#3}{ and #2#1#3}
\crefformat{subsection}{\S#2#1#3}
\Crefformat{subsection}{Section~#2#1#3}
\Crefrangeformat{subsection}{Sections~#3#1#4--#5#2#6}
\Crefmultiformat{subsection}{Sections~#2#1#3}{ and #2#1#3}{, #2#1#3}{ and #2#1#3}
\crefrangeformat{subsection}{\S\S#3#1#4--#5#2#6}
\crefmultiformat{subsection}{\S\S#2#1#3}{ and #2#1#3}{, #2#1#3}{ and #2#1#3}

\title[Effective detection of $F_2$-by-$\Z$ groups]%
{Effective detection of $F_2$-by-$\Z$ groups by finite groups} 
\author[J. Ueki]{Jun Ueki}
\email{uekijun46@gmail.com}
\address{Department of Mathematics, Ochanomizu University,
2-1-1 Otsuka, Bunkyo-ku, Tokyo 112-8610, Japan}
\classification{Primary 57K32, 20E18; Secondary 11R29, 11D25, 37P25, 20E26}
\keywords{profinite rigidity, free-by-cyclic group, once-punctured torus
bundle, Markoff equation modulo $p$, cycle type, class number,
Latimer--MacDuffee correspondence, effective detection}

\begin{document}

\begin{abstract}
By a recent theorem of Xu, two non-isomorphic once-punctured torus bundle
groups are distinguished by some finite quotient. We ask which finite groups
receive different numbers of homomorphisms from the two groups, how small such
a group can be, and by what law. The groups whose monodromies share a
characteristic polynomial fall into congruence classes counted by class
numbers, and no metabelian group distinguishes two groups in one class. To
distinguish groups in one class, we use an invariant of the profinite
completion: the cycle type of the monodromy acting on the trace triples of
representations of $F_2$ in $\SL_2\F_q$. Let $p_{\min}(D)$ denote the least
prime $p$ such that the primes $q\le p$ together distinguish every pair of
groups in a congruence class of discriminant $D$, up to the sign of the
monodromy. A search over all monodromies of determinant $1$ and trace
$T\le20\,000$ gives $p_{\min}(D)\le13$. We prove that
$p_{\min}(D)\ge c(\log D)^{2/5}$ for a constant $c>0$ whenever such a pair
exists. For each prime $p$ we construct a pair of groups that no prime
$q\le p$ distinguishes, with monodromy trace $T_p$ satisfying
$\log T_p=(1+o(1))p$; hence $p_{\min}(D)\ge(1+o(1))\tfrac12\log D$ along
this family. We conjecture that $p_{\min}(D)\le C\log D$ for a constant $C$.
\end{abstract}

\maketitle
{\renewcommand{\thefootnote}{}\footnotetext{\textit{Date:} \today \ \ \now \ (GMT=JST$-9$)}}
\setcounter{tocdepth}{2}
\tableofcontents

\section{Introduction}\label{sec:intro}

\subsection{A puzzle}\label{sec:puzzle}

Consider the two integer matrices
\[
A=\begin{pmatrix}7&6\\1&1\end{pmatrix},\qquad
B=\begin{pmatrix}7&3\\2&1\end{pmatrix}.
\]
Both have determinant $1$ and trace $8$, hence the same characteristic
polynomial $f(X)=X^2-8X+1$. The associated once-punctured torus bundles $M_A$
and $M_B$ have isomorphic homology, and more: $A$ and $B$ are conjugate in
$\GL_2(\Z/n\Z)$ for every $n$. The counts $\#\Hom(\pi_1,G)$ then
agree for every group $G$ of order less than $24$
(\cref{prop:below24}), and also for $S_4$ and $\SL_2\F_3$. Pairs of this
kind go back to Stebe \cite[Example 1]{Stebe1972ProcAMS}, who found one at
trace $365$.

Yet the two manifolds are distinct, and one computation proves
it. The free group
$F_2$ has nine normal subgroups with quotient $S_4$, and the monodromies
permute these nine subgroups with cycle types $[6,2,1]\ne[2,2,2,2,1]$
(\cref{ex:detect}). Both permutations fix one subgroup, and the
non-surjective homomorphisms take values in proper subgroups of
$S_4$, which are metabelian and do not distinguish the pair
(\cref{prop:below24}); so the counts to $S_4$ agree. The difference is in
the longer cycles, and a count detects it in the double covers $M_{A^2}$ and
$M_{B^2}$: they have $744$ and $888$ homomorphisms to $S_4$. In a single quotient, the
wreath product $S_4\wr\Z/2\Z=(S_4\times S_4)\rtimes\Z/2\Z$ receives $88\,704$
and $89\,856$ homomorphisms from $\pi_1(M_A)$ and $\pi_1(M_B)$. This \emph{cycle type} is a
profinite invariant of $\pi_1$, so the finite quotients distinguish $M_A$ from
$M_B$. The smallest groups $G$ with
$\#\Hom(\pi_1(M_A),G)\ne\#\Hom(\pi_1(M_B),G)$ have order $48$: $\GL_2\F_3$,
with $480$ against $576$, and the binary octahedral group, with $384$ against
$288$ (\cref{ex:fake}). For the closed torus bundles with the same
monodromies, no finite quotient distinguishes the two: the groups
$\Z^2\rtimes_A\Z$ and $\Z^2\rtimes_B\Z$ are not isomorphic, but their
profinite completions are isomorphic (\cref{rem:nery}).

This paper develops a systematic theory of such detection. For finitely
generated groups the three conditions of being distinguished by their finite
quotients, by the numbers of surjections onto finite groups, and by the
numbers of homomorphisms to finite groups are equivalent
(\cref{lem:formulations}); we work with numbers of homomorphisms, which is
what our invariants compute. For knot groups, Sakuma
\cite[Problems 1 and 3]{Sakuma-RIMS2011} asked whether the numbers of
transitive representations to the symmetric groups form a complete
invariant, and whether the profinite completion, which determines these
numbers, does. We ask three questions about detection: which finite groups
detect, how small they can be, and what laws govern them.

\subsection{Setup and rigidity}\label{sec:main}

\begin{definition}\label{def:anosov}
A matrix $A\in\GL_2\Z$ is said to be \emph{Anosov} if it has two real
eigenvalues off the unit circle; equivalently, $\det A=1$ and $|\tr A|>2$, or
$\det A=-1$ and $\tr A\ne0$.
\end{definition}

An Anosov matrix $A$ determines the $F_2$-by-$\Z$ group
$\Gamma_A=F_2\rtimes_A\Z$, the fundamental group of a once-punctured torus
bundle $M_A$. Its characteristic polynomial is $f(X)=X^2-tX+d$, of
discriminant $D:=t^2-4d$. We call $D$ an \emph{Anosov discriminant}; thus the
Anosov discriminants are the integers $t^2-4$ with $|t|\ge3$ and $t^2+4$ with
$t\ne0$. We have the following \emph{qualitative}
classification.

\begin{theorem}[({Profinite rigidity; \cite[Corollary 1.2]{BogopolskiMartinoVentura2007CA},
\cite[Theorem B]{BridsonReid2020AMS} with \cite[Theorem 1.2 and Corollary 1.8]{Xu2026-fullrigidity-arXiv}})]\label{thm:frame}
For Anosov matrices $A,B\in\GL_2\Z$ the following are equivalent:
\begin{enumerate}
\item $\Gamma_A\cong\Gamma_B$;
\item $A$ is conjugate to $B$ or to $B^{-1}$ in $\GL_2\Z$;
\item $\wh{\Gamma}_A\cong\wh{\Gamma}_B$.
\end{enumerate}
Moreover a compact $3$-manifold group with profinite completion isomorphic to
$\wh{\Gamma}_A$ is isomorphic to $\Gamma_A$.
\end{theorem}

The equivalence \textup{(1)}$\Longleftrightarrow$\textup{(2)} is the theorem of
Bogopolski--Martino--Ventura. For \textup{(3)}$\Rightarrow$\textup{(1)} and
the last sentence we use the theorem of Xu. The group $\Gamma_{A^2}$, of
index $2$ in $\Gamma_A$, is the fundamental group of an orientable
once-punctured torus bundle with Anosov monodromy, hence a torsion-free
lattice in $\PSL_2\C$; so $\Gamma_A$ is virtually a lattice in $\PSL_2\C$,
and it is itself such a lattice when $\det A=1$. A compact $3$-manifold group
with the same profinite completion as $\Gamma_A$, in particular $\Gamma_B$,
is therefore isomorphic to $\Gamma_A$ by
\cite[Corollary 1.8]{Xu2026-fullrigidity-arXiv}; when $\det A=1$ this is
\cite[Theorem 1.2]{Xu2026-fullrigidity-arXiv}. That such a group is again of
the form $F_2\rtimes_B\Z$ with $B$ Anosov was known before, by
\cite[Theorems B and D]{BridsonReid2020AMS}, since $b_1=1$. The statement was announced
earlier by Bridson--Reid--Wilton \cite[Theorem A]{BridsonReidWilton2017} by a
congruence argument; \cref{rem:brw} explains how that argument is to be read.

The closed torus bundles over $S^1$ provide a contrast. For an Anosov matrix
$B$, the group $\Z^2\rtimes_B\Z$ is the fundamental group of the closed torus
bundle with monodromy $B$, a manifold with Sol geometry. As in the
once-punctured case, this group determines the manifold, and it is isomorphic
to $\Z^2\rtimes_A\Z$ exactly when $B$ is conjugate to $A$ or to $A^{-1}$ in
$\GL_2\Z$. The profinite completion of $\Z^2\rtimes_A\Z$, however, determines
only the congruence equivalence class of $A$ (\cref{def:congeq}), and if
$\det A=-1$, only up to the sign of $A$ (\cref{rem:orders}). Funar
\cite[Proposition 1.3]{Funar2013GT} gave such pairs, and \cref{rem:nery}
counts the groups with a given profinite completion. The congruence layer of
\cref{thmA} is thus already present in the closed case; in the once-punctured
case the profinite completion goes beyond it (\cref{thm:frame}).

The contrapositive of \textup{(3)}$\Rightarrow$\textup{(2)} says that if
$A\not\sim B^{\pm1}$ (not conjugate in $\GL_2\Z$), then some finite group $G$
satisfies $\#\Hom(\Gamma_A,G)\ne\#\Hom(\Gamma_B,G)$. What we pursue is this
implication in effective form: which group, and how small? The theorem of Xu settles existence; the effective refinement is the
subject of this paper (see \cref{sec:context} for this program and its
precedents). Of the results below, \cref{thmA,thmB} organize counts that
were known in other forms. The certificate of \cref{thmC} is elementary,
and its minimality is proved from a theorem of Chen and Deligne.
\Cref{thmD,thmE,thmF}, the experiments of \cref{sec:records}, and
\cref{conj:effective} are new.

\subsection{Results}\label{sec:results}

In outline, the results are as follows. The groups whose monodromies share a
characteristic polynomial fall into congruence equivalence classes
(\cref{def:congeq}), and the number of groups in a class is given by an ideal
class group (\cref{thmA}). Inside a class, no metabelian group and no group
of order less than $24$ distinguishes two groups
(\cref{prop:metabelian,prop:below24,prop:congblind}). To distinguish groups
inside a class, we use the cycle type of the monodromy on $\F_q^3$ and let the
prime $q$ grow. This cycle type is an invariant of the profinite completion,
and it is computed in time polynomial in $q$ and $\log T$
(\cref{sec:protocol}). In a search over all traces $T\le20\,000$ of
determinant $1$, the primes up to $13$ together detect every pair
(\cref{ex:experiments}). This does not hold in general. For every prime $p$
there is an explicit pair of trace $T$ with $\log T=(1+o(1))p$ that no prime
$q\le p$ detects, and for $p=11$ it is the pair that the search found at
$T=18\,476$ (\cref{thmD}, \cref{rem:compare}). Moreover, no finite set of
primes detects every pair (\cref{thmE}). We conjecture that the primes up to
$C\log D$ always suffice (\cref{conj:effective}).

\subsubsection{The congruence layer}
Let $A\in\GL_2\Z$ be an Anosov matrix with characteristic polynomial $f$ and
discriminant $D$. Since $f$ is irreducible (\cref{sec:orders}), the ring
$O_f=\Z[X]/(f)$ may be regarded as a subring of $K=\Q(\sqrt D)$, free of rank
two over $\Z$; such a subring is called an \emph{integral ring}, or an order,
of $K$. The module $\Z^2$ admits an action of $O_f$ with $A$ acting as $X$,
and among the integral rings of $K$ that act on $\Z^2$ there is a largest
one, \emph{the multiplicator ring} $\mathcal O(A)$; see \cref{def:mult} for
the definition. The index of $O_f$ in the ring of integers $\mathcal O_K$ is
\emph{the conductor} $f_0$, and $D=f_0^2d_K$, where $d_K$ is the discriminant
of $K$.

\begin{definition}\label{def:congeq}
Two Anosov matrices $A,B\in\GL_2\Z$ are said to be \emph{congruence
equivalent} if they are conjugate in $\GL_2(\Z/n\Z)$ for every $n\ge1$.
\end{definition}

\begin{alphathm}[({\cref{thm:bound}})]\label{thmA}
For Anosov matrices $A,B\in\GL_2\Z$, with $f$, $f_0$, and
$\mathcal O=\mathcal O(A)$ attached to $A$ as above, congruence equivalence is
equivalent to conjugacy in $\GL_2\hZ$, to conjugacy in $\GL_2(\Z/f_0\Z)$
together with sharing $f$, and to sharing $f$ and the multiplicator ring
$\mathcal O$. The $\GL_2\Z$-conjugacy classes in one congruence equivalence
class form a torsor under $\Pic(\mathcal O)$, and the groups in it fall into
exactly $\#(\Pic(\mathcal O)/\langle\iota\rangle)$ isomorphism classes if
$\det A=1$, and into exactly $\#\Pic(\mathcal O)$ isomorphism classes if
$\det A=-1$.
\end{alphathm}

Here $\Pic(\mathcal O)$ denotes the ideal class group of the integral ring
$\mathcal O$. That the classes form a torsor means that $\Pic(\mathcal O)$
acts on them simply transitively. The involution $\iota$ is the one induced by
$\mathfrak a\mapsto\mathfrak a^{-1}$ on ideal classes, which corresponds to
$A\mapsto tI-A=dA^{-1}$ on matrices: to $A\mapsto A^{-1}$ if $\det A=1$, and to
$A\mapsto-A^{-1}$ if $\det A=-1$. For $\det A=1$ this is exactly the ambiguity
of the group $\Gamma_A$ by \cref{thm:frame}; for $\det A=-1$ it interchanges
the groups $\Gamma_A$ and $\Gamma_{-A^{-1}}\cong\Gamma_{-A}$ of
\cref{rem:sign}. \Cref{thmA} makes precise two remarks of Bridson and Reid
\cite[Remarks 3.7 and 3.8]{BridsonReid2020AMS}: the abelian-fiber quotients
of $\Gamma_A$ depend only on the classes of $A$ in $\GL_2(\Z/n\Z)$ for $n\ge1$, and the
$\GL_2\Z$-classes with a given characteristic polynomial are counted by
class field theory. The pairs of Funar mentioned in \cref{sec:main} are
two-block classes in the sense of \cref{def:twoblock}, and \cref{rem:nery} compares
the count of \cref{thmA} with the one of Nery \cite{Nery2020CA}.

\begin{alphathm}[({\cref{thm:torsion}; compare \cite[Proposition 3.2]{BridsonReid2020AMS}})]\label{thmB}
Let $u_m$ denote the order of the torsion subgroup of $H_1(M_{A^m})$; here
$M_{A^m}$ is the cyclic cover of degree $m$ of $M_A$ in the bundle direction.
Then $u_m=|\det(A^m-I)|$, and $(u_1,u_2)$ determines
$(\det A,|\tr A|)$, hence $f$ up to $X\mapsto-X$, and $f$ itself when
$\det A=1$.
\end{alphathm}

Thus, for $\det A=1$, a congruence equivalence class contains
$\#(\Pic(\mathcal O)/\langle\iota\rangle)$ groups, a number bounded by the
class number of $O_f$, and $u_1$ and $u_2$ already determine $f$ up to
$X\mapsto-X$. Two groups whose polynomials remain distinct after that
substitution are therefore distinguished by the homology of $M_A$ and
$M_{A^2}$, and the remaining problem is to distinguish groups sharing $f$;
for $\det A=-1$ it also includes the pairs $(\Gamma_A,\Gamma_{-A})$ of
\cref{rem:sign}.

\subsubsection{Certificates and experiments}
For a finite group $G$ put $X_G=\Hom(F_2,G)/\Inn(G)$. The group
$\Out(F_2)\cong\GL_2\Z$ acts on $X_G$, and the cycle type of the permutation
induced by $A$ is determined by the numbers $\#\Hom(\Gamma_{A^k},G)$ of
homomorphisms from the cyclic covers, $k\ge1$, equivalently by the numbers of homomorphisms $\Gamma_A\to G\wr\Z/k\Z$ counted in \cref{lem:count}. The certificate of
\cref{sec:puzzle} is of this kind.

\begin{alphathm}[({\cref{lem:count}, \cref{prop:below24}})]\label{thmC}
If $\#\Hom(\Gamma_{A^k},G)\ne\#\Hom(\Gamma_{B^k},G)$ for some finite group $G$
and some $k\ge1$, that is, if the cycle types of $A$ and $B$ on $X_G$ differ,
then $\wh{\Gamma}_A\not\cong\wh{\Gamma}_B$. For the pair of \cref{sec:puzzle}
this happens at $G=S_4\cong\PGL_2\F_3$, of order $24$, with $k=2$, and it
happens for no group of order less than $24$ and no $k$
(\cref{prop:below24}).
\end{alphathm}

Behind the minimality in \cref{thmC} is the notion of a congruence group:
$G$ is said to be congruence when the action of $\GL_2\Z$ on $X_G$ extends
to an action of $\GL_2(\Z/N\Z)$ for some $N$ (\cref{def:level} states the
precise condition), and the cycle types on $X_G$ then depend only on the
congruence equivalence class (\cref{prop:congblind}). Every group of order less than
$24$ is congruence, which is proved from a theorem of Ben-Ezra
\cite{BenEzra2016GGD} and of Chen and Deligne \cite{ChenDeligne2017arXiv} on
metabelian levels, recalled in \cref{rem:chenlevels}. The condition is
stronger than the one of Chen \cite[Definition 4.3.1]{Chen2018MathAnn} for
elliptic curves with $G$-structure, and the difference matters
(\cref{rem:congblind}). Every metabelian group is congruence
(\cref{prop:metabelian}), but not conversely: the smallest non-metabelian
congruence group that is generated by two elements has order $72$
(\cref{prop:order54}).

The second and third questions are studied on one family of
finite sets with $\GL_2\Z$-action, the levels of \cref{def:level}, attached
to the groups $\SL_2\F_q$ for primes $q$. A representation
$\rho\colon F_2=\langle a,b\rangle\to\SL_2\F_q$ has the trace triple
$(\tr\rho(a),\tr\rho(b),\tr\rho(ab))\in\F_q^3$, and every triple arises, by a
theorem of Macbeath. The matrices
$L=\left(\begin{smallmatrix}1&0\\1&1\end{smallmatrix}\right)$ and
$R=\left(\begin{smallmatrix}1&1\\0&1\end{smallmatrix}\right)$ generate
$\SL_2\Z$ and act on triples by the polynomial maps $(x,y,z)\mapsto(z,y,yz-x)$
and $(x,y,z)\mapsto(x,z,xz-y)$. These maps preserve
$\kappa:=x^2+y^2+z^2-xyz=\tr\rho([a,b])+2$, and the action extends to a
homomorphism $\sigma_q\colon\GL_2\Z\to\Sym(\F_q^3)$ (\cref{sec:cycletype}).
The maps $R$ and $L$ are the Vieta moves of the Markoff-type surfaces
modulo $q$. The work on Markoff dynamics is discussed in
\cref{sec:connections}; none of it is used in this paper.

The cycle type of $\sigma_q(A)$ is an invariant of $\wh{\Gamma}_A$
(\cref{lem:mu}); if it differs from that of $\sigma_q(B)$, then
$\wh{\Gamma}_A\not\cong\wh{\Gamma}_B$, and we say that the prime $q$
\emph{detects} the pair. The two maps are linear on the fibers of the
coordinate projections (\cref{lem:fiber}). Hence, if $A\in\SL_2\Z$ has trace
$T$ and period $2k$, that is, if $A$ is conjugate to a word
$L^{a_1}R^{a_2}\cdots L^{a_{2k-1}}R^{a_{2k}}$ with all $a_i\ge1$
(\cref{def:period}), then the cycle type of $\sigma_q(A)$ is computed in
$O(q^{3}k\log T)$ operations (\cref{sec:protocol}). The least detecting
prime can thus be followed over all classes of a discriminant.

The fixed points of
$\sigma_q(A)$ are the $\F_q$-points of an algebraic subset of affine
$3$-space, a union of curves and finitely many points, and this connects the
least detecting prime to arithmetic (\cref{sec:route}). For example, for the
pair $(A,B)$ of \cref{sec:puzzle} and every prime $q\ge7$, the difference
$\#\Fix\sigma_q(A)-\#\Fix\sigma_q(B)$ equals $a_q(E)$ plus a sum of four
Dirichlet characters, where $E$ is the elliptic curve $y^2=(x-3)(x^2-5)$ and
$a_q(E)=q+1-\#E(\F_q)$; so for this pair the fixed-point counts are controlled
by the modularity theorem for $E$. The pair is detected already at $q=5$, by
the whole cycle type rather than by the fixed points (\cref{ex:puzzleq}). Whether the family
always suffices is \cref{conj:effective}.

Two quantities measure detection. For a genuine pair
$(\mathfrak a,\mathfrak b)$, that is, a pair of $\GL_2\Z$-conjugacy classes
with the same $f$ and the same multiplicator ring such that
$\mathfrak a\ne\mathfrak b$ and
$\mathfrak a\ne\mathfrak b^{-1}$, let $p_{\min}(\mathfrak a,\mathfrak b)$
denote the least prime that detects the pair, or $\infty$ if no prime does,
and let $p_{\min}(D)$ denote the maximum over the genuine pairs of discriminant
$D$ with multiplicator ring $O_f$, defined when such a pair exists; equivalently, the least $p$ such that the
primes up to $p$ together detect every such pair. For $\det A=1$ the genuine
pairs are the pairs of non-isomorphic groups in one fiber of the congruence
layer. For $\det A=-1$ the classes $\mathfrak a$ and $\mathfrak a^{-1}$ are
the groups $\Gamma_A$ and $\Gamma_{-A}$ of \cref{rem:sign}, which no prime
separates, and a genuine pair is a pair of groups distinct up to this sign
(\cref{def:pmin}). Whether $p_{\min}(\mathfrak a,\mathfrak b)=\infty$ occurs
is open, and \cref{conj:effective} below rules it out. We use $D$ rather than
the trace as the parameter, because $D$ covers both signs of the determinant
at once and because the class numbers that count the classes are functions
of $D$.

\begin{example}[(Experimental results; \cref{sec:records}, \cref{tab:rule,tab:records})]\label{ex:experiments}
In the family $\det=1$, $D=T^2-4$: for every $T\le20\,000$, with up to $976$
classes modulo inversion for each $D$, one has $p_{\min}(D)\le13$, and
$p_{\min}(D)\le11$ except at three traces. The least traces with simultaneous
failure of $\{3,5,7\}$ and of $\{3,5,7,11\}$ are $T=1350$ and $T=18\,476$,
both minimal by exhaustive search; the least trace known to fail at
$\{3,5,7,11,13\}$ is $T=240\,236$, from the construction of \cref{thmD}. Among
genuine pairs with $T\le4000$, the proportion of pairs that none of $3,5,7$
detects depends on the period of the classes (\cref{sec:periodlaw}): it is
$7.0\times10^{-5}$ when one class has period $2$, and it decays to $0$ as
their periods grow, vanishing once both periods are at least $8$; a uniform
independence model would give about $3\times10^{-12}$.
\end{example}

\subsubsection{Limits and capacity}
For a prime $q$ let $e(q)$ denote the exponent of $\SL_2\F_q$, the least
$n\ge1$ with $g^{n}=1$ for every $g\in\SL_2\F_q$, and put
$\Lambda_p:=\mathrm{lcm}\{e(q):q\le p\}$.

The permutation of $X_G$
induced by a word $L^{a_1}R^{a_2}\cdots L^{a_{2k-1}}R^{a_{2k}}$
depends on the exponents $a_i$ only through their residues modulo $\exp G$,
and $\exp G$ is the least modulus with this property (\cref{lem:exponent}).

\begin{alphathm}[({Blindness law; \cref{thm:family}, \cref{cor:Mp},
\cref{cor:order}})]\label{thmD}
For every even $N\ge6$ the classes of $A=L\,R^{2N-6}$ and $B=L^{2}R^{N-3}$
form a genuine pair of trace $T=2N-4$, and
$\#\Hom(\Gamma_{A^k},G)=\#\Hom(\Gamma_{B^k},G)$ for every finite group $G$ of
exponent dividing $N$ and every $k\in\Z_{\ge1}$. For
$N=\Lambda_p$ no prime $q\le p$ detects the pair, and $\log T=(1+o(1))p$. For
$N=\mathrm{lcm}(1,2,\dots,M)$ no group of order at most $M$ distinguishes the
two groups, and $\log T=(1+o(1))M$, so that every distinguishing quotient has
order greater than $(1+o(1))\tfrac12\log D$.
\end{alphathm}

\begin{alphathm}[({\cref{thm:pigeon}})]\label{thmE}
For every finite set $S$ of primes there are discriminants with arbitrarily
many classes, pairwise distinct modulo inversion, that have the same cycle
type at every $q\in S$; in particular no prime in $S$ detects any pair among
them.
\end{alphathm}

\begin{alphathm}[({\cref{prop:capacity}})]\label{thmF}
Let $N(q)$ denote the number of cycle types realized on $\F_q^3$ by the
elements of the image of $\sigma_q$. Let $f$ be the characteristic polynomial
of an Anosov matrix, of discriminant $D$, and let $k(D)$ denote the number of
classes with characteristic polynomial $f$ and multiplicator ring $O_f$,
modulo inversion (\cref{def:pmin}). Suppose that $k(D)\ge2$, so that
$p_{\min}(D)$ is defined. Then
\[
\prod_{q\le p_{\min}(D)}N(q)\ \ge\ k(D).
\]
Moreover, there is a constant $c>0$ such that
$p_{\min}(D)\ge c(\log D)^{2/5}$ for every such $D$. The proof does not
assume the Generalized Riemann Hypothesis (GRH), and the constant $c$ is
ineffective.
\end{alphathm}

The lower bound follows from the product bound. Indeed
$\log N(q)\ll q^{3/2}$, and $k(D)=D^{1/2+o(1)}$ by the class number formula,
since the regulator of $O_f$ is $\asymp\log D$ and $L(1,\chi)=D^{o(1)}$ by
Siegel's bound. Siegel's bound is the source of the ineffectivity (proof of
\cref{prop:capacity}).

The lower bound of \cref{thmF} and the above experiments differ by a wide
margin. We expect the experiments to be closer to the truth.

\begin{conjecture}[(Effectivity)]\label{conj:effective}
There is a constant $C>0$ such that $p_{\min}(D)\le C\log D$ for every Anosov
discriminant $D$ with $k(D)\ge2$.
\end{conjecture}

By \cref{cor:Mp}(1) the exponent $1$ is best possible: along the two-block
family, the pairs of \cref{thmD} (the classes of words $L^{u}R^{v}$,
\cref{def:twoblock}), one has $p_{\min}(D)\ge(1+o(1))\tfrac12\log D$.

A bound weaker than \cref{conj:effective} is within reach of known methods. In \cref{sec:capacity} we
attach a virtual Galois representation $W$ to each genuine pair $(\mathfrak a,\mathfrak b)$. If $W\ne0$ and GRH holds, then the method by which Serre compares two elliptic curves \cite[\S8.3]{Serre1981PMIHES} gives $p_{\min}(\mathfrak a,\mathfrak b)\ll(\log D)^2(\log\log D)^{c}$, with $c$ and the implied constant depending on the rank of $W$, provided that the fixed loci have good reduction outside $2D$. Both
hypotheses are open in general. There is mathematics in the effectiveness.

\subsection{Organization}\label{sec:organization}

\Cref{sec:context} places the program: the precedent of effectivization
in arithmetic, the connections to Markoff dynamics and to profinite rigidity,
and the sequels. \Cref{sec:invariant} introduces the invariant: the
trace-coordinate permutation $\sigma_q$, its fiberwise linearization
(\cref{lem:fiber}), and its profinite meaning (\cref{lem:mu,lem:count}),
which give the certificate of \cref{thmC} and the certificate by a prime
$q$; it ends with the dictionary
between classes, geodesics, bundles, and groups. \Cref{sec:bound} treats the
congruence layer and proves \cref{thmA} (\cref{thm:bound}) and \cref{thmB}
(\cref{thm:torsion}), with the examples behind \cref{sec:puzzle}.
\Cref{sec:records} contains the experiments: the protocol, the rule
$p_{\min}\le13$ (\cref{tab:rule}), the records of blindness
(\cref{tab:records}), and the two laws in the exceptions
(\cref{tab:periodlaw}); it also contains \cref{prop:below24}, which completes \cref{thmC}.
\Cref{sec:limits} proves the two obstructions, \cref{thmD}
(\cref{thm:family,cor:Mp,cor:order}) and \cref{thmE} (\cref{thm:pigeon}),
and presents a sign-twisted refinement. \Cref{sec:capacity} proves the
capacity bound \cref{thmF} (\cref{prop:capacity}) and describes the
conditional approach to \cref{conj:effective}. \Cref{sec:outlook} settles
the reflection of conjugacy by $\Out(\wh{F_2})$ and collects the open
problems. The code and the data that accompany this paper are in
\cite{Ueki2026_Code_F2byZ_effective_detection}.
\section{Background and context}\label{sec:context}

\subsection{From rigidity to effectivity}

The implication \textup{(3)}$\Rightarrow$\textup{(2)} of \cref{thm:frame} rests on the
theorem of Xu \cite{Xu2026-fullrigidity-arXiv}: a lattice in $\PSL_2\C$ is
determined by its profinite completion, among such lattices, and so is a
group that is virtually such a lattice, among finitely generated groups that
are virtually $3$-manifold groups. This settles the
qualitative question and opens the quantitative one. The
pattern is familiar from arithmetic. Faltings' finiteness theorem
\cite{Faltings1983Invent-Finiteness} opened the problem of effective Mordell;
the Chebotarev density theorem was followed by the effective version of
Lagarias--Odlyzko \cite{LagariasOdlyzko1977}; Dirichlet's theorem was
followed by Linnik's theorem \cite{Linnik1944RM-lp1} on the least prime in a
progression.

The same pattern is visible on the Markoff surface itself. Baragar conjectured
that the Markoff graph modulo $p$ is connected for every prime $p$
\cite{Baragar1991PhDthesis}. The work of Bourgain, Gamburd, and Sarnak
\cite{BourgainGamburdSarnak2026JAMS}, together with the divisibility theorem of
Chen \cite{Chen2024AnnMath}, proves this for all sufficiently large $p$. Making
the threshold explicit is a separate problem, and the proved range and the
verified range do not yet meet. Eddy, Fuchs, Litman, Martin, and Tripeny
\cite{EddyFuchsLitmanMartinTripeny2025PLMS} reach every $p>3.45\cdot10^{392}$,
while Brown \cite{Brown2025RNT} verifies every $p<10^{6}$. Silverman
\cite{Silverman2026NoticeAMS} surveys this development. This paper takes the
same step for once-punctured torus bundles.

Two remarks locate the role of Xu's theorem. First, we do not use it to
distinguish two groups: a cycle-type certificate as in \cref{sec:puzzle}
proves $\wh{\Gamma}_A\not\cong\wh{\Gamma}_B$ by itself. What rests on Xu's
theorem is the promise that such a certificate always exists. \cref{conj:effective} is a quantitative form of this promise: as in Linnik's theorem, the question is no longer whether a
detecting quotient exists, but how small the first one is.
\Cref{tab:imports} lists the results of others that the proofs use, and
the results of others that are discussed but not used.

\begin{table}[ht]
\caption{Results of others and where they are used.}\label{tab:imports}
\centering
\small
\renewcommand{\arraystretch}{1.25}
\setlength{\tabcolsep}{4pt}
\begin{tabular}{|>{\raggedright\arraybackslash}p{5.1cm}||>{\raggedright\arraybackslash}p{4.6cm}|>{\raggedright\arraybackslash}p{4.6cm}|}
\hline
Result & Used in & Needed for\\
\hline\hline
Bogopolski--Martino--Ventura \cite[Corollary 1.2]{BogopolskiMartinoVentura2007CA} & \cref{thm:frame}, \cref{thm:bound} & \cref{thmA}\\
\hline
Latimer--MacDuffee correspondence \cite{LatimerMacDuffee1933,Taussky1949Canad} & \cref{sec:orders}, \cref{thm:bound} & \cref{thmA}\\
\hline
Bridson--Reid \cite[Lemma 2.2]{BridsonReid2020AMS}, the closure of the fiber & \cref{lem:muexist} & \cref{lem:mu}, hence the certificates\\
\hline
Chen--Deligne \cite[Theorem 5.1.1, Proposition 5.2.3, Lemma 5.6.3]{ChenDeligne2017arXiv} & \cref{prop:metabelian}, \cref{prop:below24} & the minimality in \cref{thmC}\\
\hline
Macbeath \cite{Macbeath1969NT}, Horowitz \cite{Horowitz1975TransAMS} & \cref{sec:cycletype} & the definition of $\sigma_q$\\
\hline
Prime number theorem & \cref{cor:Mp} & \cref{thmD}\\
\hline
Class number formula, Siegel's bound & \cref{prop:capacity} & \cref{thmF}\\
\hline
Xu \cite[Theorems 1.2 and 1.6, Corollary 1.8]{Xu2026-fullrigidity-arXiv} & \cref{thm:frame}, \cref{conj:reflection} & none of \cref{thmA,thmB,thmC,thmD,thmE,thmF}\\
\hline
Bourgain--Gamburd--Sarnak, Chen, Meiri--Puder, Cerbu--Gunther--Magee--Peilen & \cref{sec:connections} & none\\
\hline
Tillmann--Yao \cite{TillmannYao2025AGT}, Serre \cite{Serre1981PMIHES} & \cref{sec:route} & none; the conditional bound of \cref{sec:route}\\
\hline
\end{tabular}
\end{table}

Second, the step from qualitative to effective also occurred for the weaker statement of finiteness.
Before Xu, Bridson--Reid \cite[Theorem 7.1]{BridsonReid2020AMS} had
proved that the profinite genus of $\Gamma_A$ among compact $3$-manifold
groups is finite. \cref{thmA} measures the congruence part of this
finiteness by a class number.

The last statement of \cref{thmD} is a bound of the kind studied by Lawton,
Louder, and McReynolds \cite[\S2.1]{LawtonLouderMcReynolds2017GGD}, who
measure the conjugacy separability of a group by the least order of a finite
quotient that separates two of its conjugacy classes, as a function of word
length; Bou-Rabee \cite{BouRabee2010JAlg} introduced the analogous measure of
residual finiteness. Here the two objects to be separated are the groups
$\Gamma_A$ and $\Gamma_B$ of \cref{thmD}, and the parameter is $\log D$.

Detection statements are graded by the ambient class of groups. A certificate
distinguishes the completions absolutely, among all finitely generated
residually finite groups. The converse, that the completion determines the
group, is relative to a class: \cref{thm:frame} gives it within compact
$3$-manifold groups, and Xu's theorem within lattices in $\PSL_2\C$. The absolute statement is known for a
few arithmetic Kleinian groups, among them $\PSL_2(\Z[\omega])$, $\omega$ a
primitive cube root of unity, the lattices
containing it, and the group of the Weeks manifold
\cite{BridsonMcReynoldsReidSpitler2020}, with further examples in
\cite{BridsonReid2022Michigan}; no once-punctured torus bundle group is known
to be rigid in this absolute sense, although the figure-eight knot group and
its sister are subgroups of index $12$ in $\PSL_2(\Z[\omega])$.

\subsection{Connections}\label{sec:connections}

\subsubsection{Markoff dynamics}
The permutation $\sigma_q(A)$ acts on the $\F_q$-points of the level sets of
the Markoff-type cubic, and each level has its own literature. Silverman
\cite{Silverman2026NoticeAMS} surveys that literature. The survey also explains the
identification, through the Fricke identity, of the Markoff graph modulo $p$
with the action of the extended mapping class group of the once-punctured torus
on the $\F_p$-points of the character variety. That identification is the framework
used here. On the Markoff
level $\kappa=0$, the cycle structure was studied by
Cerbu--Gunther--Magee--Peilen \cite{CerbuGuntherMageePeilen2020JNT} and the
permutation group induced on the blocks by Meiri--Puder
\cite{MeiriPuder2018Duke}; transitivity is the theme of
Bourgain--Gamburd--Sarnak
\cite{BourgainGamburdSarnak2016CRM,BourgainGamburdSarnak2026JAMS}, Chen
\cite{Chen2024AnnMath}, Martin \cite{Martin2025Invent}, and
Eddy--Fuchs--Litman--Martin--Tripeny
\cite{EddyFuchsLitmanMartinTripeny2025PLMS}, with numerical confirmation at
small primes by de Courcy-Ireland and Lee
\cite{deCourcyIrelandLee2022ExpMath}. On general levels, Martin
\cite{Martin2025-MarkoffNielsen-arXiv} obtains single-orbit results uniform
in $\kappa$ for the primes $p$ with $24\,504\,480\nmid p^2-1$, and
Kingsbury-Neuschotz \cite{KingsburyNeuschotz2026-arXiv} treats the relative
character variety of the four-times punctured sphere for a set of primes of
density one. The small orbits excluded from these statements are classified
by Campos-Vargas \cite{CamposVargas2025-arXiv}, and the Cayley cubic
$\kappa=4$ by de Courcy-Ireland and Lee \cite{deCourcyIrelandLee2022ExpMath}.
All of these fix one level, and they fix the group or one element and let
$q$ grow. This paper fixes $q$, lets the class vary, and compares cycle
types across all levels at once; none of these results is used in the
proofs (\cref{tab:imports}).

One arithmetic quantity is common to transitivity and to detection. Martin's
proof turns on the rotation order of $\alpha$, the least positive even $n$
with $\zeta^n=1$ where $\zeta+\zeta^{-1}=\alpha$
\cite[Definition 3.5]{Martin2025-MarkoffNielsen-arXiv}. For $\alpha\ne\pm2$ this is the order of the fiber matrix $N(\alpha)$ of \cref{lem:fiber} if that order is even, and twice
that order if it is odd. His condition constrains the orders of the elements
$\zeta$ with $\zeta+\zeta^{-1}\in\F_q$, which are the divisors of $q-1$ and of
$q+1$, and our threshold $e(q)=q\,\mathrm{lcm}(q-1,q+1)$ collects those orders
together with the order $q$ of the unipotent part. The two moduli are close as
well. Martin's modulus is $24\,504\,480=2\,\mathrm{lcm}(1,2,\dots,17)$, the prime
powers up to $17$ being the ones he verifies, and it happens to equal
$2\Lambda_{17}$. The trace $2\Lambda_{17}-4$ is the one recorded at $p=17$ in
\cref{tab:records}. The equality $\Lambda_p=\mathrm{lcm}(1,2,\dots,p)$ holds for $p=5$, $17$, $19$,
and $23$, and for no other prime $p\le79$; for instance
$\Lambda_{13}=120\,120$, while $\mathrm{lcm}(1,2,\dots,13)=360\,360$.

\subsubsection{Nielsen equivalence}
Each Nielsen class of generating pairs of $\SL_2\F_q$ maps into a single
level set.
Whether the Higman invariant classifies those classes is the subject of the
conjectures of McCullough and Wanderley
\cite{McCulloughWanderley2013Glasgow}; the level $\kappa$ determines the trace
of the commutator, $\tr[a,b]=\kappa-2$, one of the two invariants studied
there, and the cycle type can be refined by that invariant (\cref{rem:levelwise}). What the trace coordinates forget is known exactly away from the
degenerate locus: the pairs with a given non-singular trace triple form one
$\GL_2\F_q$-conjugacy class and exactly two $\SL_2\F_q$-classes, each of size
$|\PSL_2\F_q|$ \cite[Theorem 5 and Corollary 11]{CamposVargas2025-arXiv}. The
residual ambiguity is a square class of $\F_q^\times$, and it is invisible in
trace coordinates; the sign ambiguity of \cref{sec:signtwist} is a different
one, the center of $\SL_2\F_q$, and it does act on the trace coordinates.
Reciprocal geodesics \cite{Sarnak2007ANT} are among the ambiguous classes of
\cref{sec:orders}, and every collision in our scan involves an ambiguous class
(\cref{sec:periodlaw}).

\subsubsection{Alexander invariants and regularity}
The profinite completion of a knot group determines its Alexander polynomial
\cite[Theorem 1.1]{Ueki5}, and it determines the twisted Alexander polynomials
up to several types of finite ambiguity \cite[Theorem 1.2]{Ueki6}, an ambiguity
that Hanany \cite[Corollary 1.5]{Hanany2026regularity-arXiv} has since reduced;
see also \cite[Lemma 3.35]{CheethamWestMaUekiYao-taut}. Those results read the
abelian and the twisted layers, while the mod-$q$ data of this paper read
non-abelian levels.

The regularity of profinite isomorphisms, that is, $\mu=\pm1$ in
\cref{lem:muexist}, is due to Xu \cite[Theorem 1.4]{Xu2025regularity-arXiv}
in the cusped case, which is the case at hand, and to Hanany
\cite[Theorem 1.1]{Hanany2026regularity-arXiv} for finite-volume hyperbolic
$3$-manifolds in general, building on the $\hZ^\times$-regularity of Liu
\cite{YiLiu2023Invent} and its refinement \cite[Lemma 7.1]{YiLiu2025Peking}
for closed manifolds. \Cref{lem:mu} shows that detection by cycle types does
not depend on it.

\subsection{Origin and sequels}\label{sec:origin}

This paper grew out of the joint work \cite{CheethamWestMaUekiYao-taut},
where the profinite completion of a fibered hyperbolic $3$-manifold group is
shown to determine the taut polynomial of a fibered face, through a result on
twisted multivariable Alexander polynomials. That work preceded the theorem
of Xu, and it went beyond the finite ambiguity in the theorem of Liu
\cite{YiLiu2023Invent}.
Remark~8.6 there observes that fourteen
once-punctured torus bundle groups from the veering census are profinitely
rigid among $3$-manifold groups independently of \cite{BridsonReidWilton2017},
and announces the framework of effective detection that the present paper
provides. Two sequels are planned. The first is the companion paper
\cite{Ueki-F2byZ-2-arXiv}, which studies the permutation group that
$\sigma_q$ induces on a single level set. The second
\cite{Ueki-F2byZ-3-arXiv} studies the fixed curves of an Anosov class on the character variety, the counting function
$\#\Fix\sigma_q(A)$ of \cref{sec:route}, and through it the statistics of
witness primes.

\section{The invariant}\label{sec:invariant}

\subsection{Anosov matrices and quadratic integral rings}\label{sec:orders}

Recall from \cref{def:anosov} that $A$ is Anosov exactly when $\det A=1$ and
$|\tr A|>2$, or $\det A=-1$ and $\tr A\ne0$. The two cases give $D=t^2-4$ with
$|t|\ge3$ and $D=t^2+4$ with $t\ne0$. Each such $D$ is positive and not a
square, since $t^2\mp4=s^2$ gives $(t-s)(t+s)=\pm4$ and hence $|t|\le2$. So
$\Q(\sqrt D)$ is a real quadratic field. The integers $D=t^2\mp4$
arising this way are called \emph{Anosov discriminants}.

\begin{definition}[(Levels and terminology)]\label{def:level}
A \emph{level} is a finite set with an action of $\Out(F_2)\cong\GL_2\Z$; the
levels used in this paper are the trace-coordinate sets $X(\F_q)=\F_q^3$ with
their level sets $X_\kappa(\F_q)$, and the sets $X_G=\Hom(F_2,G)/\Inn(G)$ and
$\mathcal N_G$ for a finite group $G$. \Cref{sec:cycletype} introduces all of
them. We say that the action of $\GL_2\Z$ on a finite set $Y$ \emph{extends
to} $\GL_2(\Z/N\Z)$ if there is an action of $\GL_2(\Z/N\Z)$ on $Y$ under
which every $g\in\GL_2\Z$ acts as its reduction modulo $N$. A level is said to
be \emph{congruence}, of level $N$, if its action extends to $\GL_2(\Z/N\Z)$.
The kernel of the action on a congruence level is then a congruence subgroup
of $\GL_2\Z$, but the converse fails: the image of $\GL_2\Z$ in
$\GL_2(\Z/N\Z)$ is the subgroup of determinant $\pm1$, and an action of this
subgroup need not extend to $\GL_2(\Z/N\Z)$ (\cref{rem:congblind}).

A finite
group $G$ is said to be \emph{congruence}, of level $N$, if for every subgroup
$H$ of $G$ the action of $\GL_2\Z$ on $\Epi(F_2,H)/\Inn(H)$ extends to
$\GL_2(\Z/N\Z)$ and the extended action commutes with the action of
$\Aut(H)$. For such $G$ the levels $X_G$ and $\mathcal N_G$ are congruence of
level $N$, since $X_G$ is the union, over the conjugacy classes of subgroups
$H$ of $G$, of the quotients of $\Epi(F_2,H)/\Inn(H)$ by $N_G(H)$, and
$\mathcal N_G=\Epi(F_2,G)/\Aut(G)$.

The finite quotients of $\Gamma_A/[F_2,F_2]=\Z^2\rtimes_A\Z$, that is, the
groups $(\Z/n\Z)^2\rtimes\Z/m\Z$ and their quotients, are called the
\emph{abelian-fiber quotients} of $\Gamma_A$; they are metabelian. The
partition of Anosov matrices into congruence equivalence classes (\cref{def:congeq}) is \emph{the congruence layer}. We reserve the phrase
\emph{congruence quotient} for quotients of $\GL_2\Z$ by congruence
subgroups.

A caution on usage: in \cite{Asada2001JPAA,BuxErshovRapinchuk2011}
a subgroup of $\Aut(F_n)$ containing the kernel of
$\Aut(F_n)\to\Aut(F_n/K)$ for a characteristic subgroup $K$ of finite index
is called a congruence subgroup of $\Aut(F_n)$; in that sense every level of
this paper is congruence, which is Asada's theorem. Our word ``congruence''
always refers to $\GL_2\Z=\Out(F_2)$ and its principal congruence subgroups $\Gamma(N)$, the kernels of the reduction
maps $\GL_2\Z\to\GL_2(\Z/N\Z)$.
\end{definition}

Two Anosov matrices $A,B\in\GL_2\Z$ have isomorphic towers of abelian-fiber
quotients exactly when $A$ is congruence equivalent to $B$, or $\det A=-1$
and $A$ is congruence equivalent to $-B$ (\cref{rem:orders}).

Let $f(X)=X^2-tX+d$ be the characteristic polynomial of an Anosov matrix
$A\in\GL_2\Z$, and let $K_f=\Q[X]/(f)$ and $O_f=\Z[X]/(f)$. Regard $\Z^2$ as an $O_f$-module $V_A$ via $X\cdot v=Av$.

\begin{definition}\label{def:mult}
\emph{The multiplicator ring} of $A$ is
$\mathcal{O}(A)=\{\xi\in K_f : \xi V_A\subset V_A\}$, an integral ring with
$O_f\subset\mathcal{O}(A)\subset O_{K_f}$. Here an \emph{integral ring} of
a number field $K$ is a subring that is free of rank $[K:\Q]$ over $\Z$; it is what
the literature calls an order, and we use the first term throughout, since
\emph{order} is needed for the order of a group element.
\end{definition}

By the Latimer--MacDuffee correspondence \cite{LatimerMacDuffee1933,Taussky1949Canad} (see also \cite{ConradK2012matrixconj}),
the $\GL_2\Z$-conjugacy classes of matrices with characteristic polynomial $f$ are in
bijection with the classes of full $O_f$-lattices in $K_f$; the classes with
multiplicator ring exactly $\mathcal{O}'$ form a torsor under $\Pic(\mathcal{O}')$,
and the extension maps $\Pic(O_f)\to\Pic(\mathcal{O}')$ are surjective: the
proof of \cite[Proposition I.12.9]{Neukirch}, stated there for the
normalization, applies to the intermediate ring $\mathcal{O}'$, since
invertible ideals of the semilocal localizations of $\mathcal{O}'$ are
principal.

In the language of binary quadratic forms, the classes whose multiplicator ring is $O_f$ itself correspond to the
primitive forms of discriminant $D$. Here forms are taken up to
$\GL_2\Z$-equivalence, that is, up to proper equivalence together with
$(a,b,c)\mapsto(-a,b,-c)$, so that a $\GL_2\Z$-conjugacy class of matrices
corresponds to one or two proper equivalence classes of forms. The matrix class corresponding to a
form is that of its \emph{automorph}: for a form $\varphi=(a,b,c)$ of
discriminant $D$ and the fundamental solution $(T,U)$ of the Pell equation
$T^2-DU^2=4$, the automorph is
$\left(\begin{smallmatrix}(T-bU)/2&-cU\\aU&(T+bU)/2\end{smallmatrix}\right)$,
the matrix in $\SL_2\Z$ that preserves $\varphi$ and generates its proper
automorphisms up to sign \cite[Theorem 3.9]{Buell1989book}, with the analogous
formula for the equation $T^2-DU^2=-4$.

A second classical description of the same classes is the one we compute
with. Write
\[
R=\begin{pmatrix}1&1\\0&1\end{pmatrix},\qquad
L=\begin{pmatrix}1&0\\1&1\end{pmatrix}
\]
for the Nielsen generators of $\SL_2\Z$.

Every Anosov matrix $A\in\SL_2\Z$ with $\tr A>2$ is conjugate in $\SL_2\Z$ to
a positive word
\[
L^{a_1}R^{a_2}\cdots L^{a_{2k-1}}R^{a_{2k}},\qquad a_i\ge1,
\]
and the exponent vector $(a_1,\dots,a_{2k})$ is unique up to cyclic rotation by
an even amount; this is the reduction theory of indefinite forms in the
language of words (see \cite{Series1985JLMS}).

\begin{definition}[(Word and period)]\label{def:period}
The exponent vector $(a_1,\dots,a_{2k})$ is called \emph{the word} of the class
of $A$, and the even integer $2k$ is called its \emph{period}. Conjugation by
the permutation matrix
$\left(\begin{smallmatrix}0&1\\1&0\end{smallmatrix}\right)$, of determinant
$-1$, interchanges $R$ and $L$, and it sends the word
$(a_1,a_2,\dots,a_{2k})$ to the rotation $(a_2,\dots,a_{2k},a_1)$. The word of
a $\GL_2\Z$-conjugacy class is therefore well defined up to cyclic rotation by
an arbitrary amount. Inversion reverses the word, so the word of the pair
$\{\mathfrak a,\mathfrak a^{-1}\}$, that is, of the group $\Gamma_A$, is well
defined up to cyclic rotation and reversal. The period is an invariant of
both.
\end{definition}

For an Anosov matrix $A\in\SL_2\Z$ with $\tr A<-2$ we use the word of $-A$;
by \cref{rem:sign} this does not change the permutations $\sigma_q(A)$ of
\cref{sec:cycletype}.

The word is the continued fraction expansion of the corresponding quadratic
irrational, and the period is the length of the cycle of reduced forms. A
class is said to be \emph{ambiguous} if it is $2$-torsion in the class group
$\Pic(\mathcal O)$, that is, if $A$ is conjugate in $\GL_2\Z$ to
$tI-A=dA^{-1}$, which is $A^{-1}$ when $\det A=1$. A word is called a
\emph{cyclic palindrome} if it coincides with its reversal after a cyclic
rotation, and a class of determinant $1$ is ambiguous exactly when its word is
a cyclic palindrome. When the
conjugation can be taken in $\SL_2\Z$ (the word is a palindrome up to rotation
by an even amount), the closed geodesic of the class is \emph{reciprocal} in
the sense of Sarnak \cite{Sarnak2007ANT}; when it needs determinant $-1$ (an
odd rotation), the class is ambiguous in the sense of Gauss. The two notions
coincide when $\mathcal O$ has a unit of norm $-1$, and differ otherwise: the
class of $LR^{2}$, of discriminant $12$, is ambiguous but not reciprocal.

\begin{remark}[(Continued fractions with minus signs)]\label{rem:minuscf}
The word of \cref{def:period} is the period of a regular continued fraction, that is, of a continued fraction with plus signs.
The same classes are described by continued fractions with minus signs, as follows.
For $b\in\Z$ put $M(b):=\left(\begin{smallmatrix}b&-1\\1&0\end{smallmatrix}\right)$, which acts on the projective line by $w\mapsto b-1/w$.
One has $M(b)=R^{\,b-1}LR^{-1}$, so the product $M(b_1)\cdots M(b_r)$ is conjugate in $\SL_2\Z$ to $R^{\,b_1-2}L\,R^{\,b_2-2}L\cdots R^{\,b_r-2}L$.
Hence the class of the word $(a_1,\dots,a_{2k})$ is the class of $M(b_1)\cdots M(b_r)$ for the sequence
\[
(b_1,\dots,b_r)=(a_2+2,\underbrace{2,\dots,2}_{a_3-1},\,a_4+2,\underbrace{2,\dots,2}_{a_5-1},\,\dots,\,a_{2k}+2,\underbrace{2,\dots,2}_{a_1-1}),
\]
of length $r=a_1+a_3+\dots+a_{2k-1}$, and the larger fixed point $w$ of this product has the periodic expansion $w=b_1-1/(b_2-1/(b_3-\cdots))$.
Interchanging $R$ and $L$ gives a second sequence, of length $a_2+a_4+\dots+a_{2k}$.
For example, the classes of $LR^{6}$ and $L^{2}R^{3}$, which are the classes of the pair of \cref{sec:puzzle} (\cref{ex:puzzleq}), have the sequences $(8)$ and $(5,2)$.
The word $(1,u'-2,1,w'-2)$ of the companion family of \cref{sec:twoblock} has the sequence $(u',w')$, so that family consists of the classes with a sequence of length $2$.
This is the convention of Hirzebruch \cite[\S2]{Hirzebruch1973EM}.
Suppose that $\det A=1$ and $\tr A>2$, and regard the module $V_A$ of \cref{sec:orders} as a lattice in $K_f$, on which $A$ acts as multiplication by a totally positive unit.
Then the closed torus bundle with monodromy $A$ of \cref{sec:main} is the boundary of a neighborhood of the cusp singularity attached to this lattice and to the group generated by that unit.
The exceptional curves in the resolution of this singularity form a cycle of rational curves.
If the cycle consists of $r\ge2$ curves, then their self-intersection numbers are $-b_1,\dots,-b_r$, where $(b_1,\dots,b_r)$ is one of the two sequences above, according to the orientation of the lattice \cite[\S\S2.4--2.5]{Hirzebruch1973EM}.
The integer
\[
\sum_{i=1}^{r}(b_i-3)=(a_2+a_4+\dots+a_{2k})-(a_1+a_3+\dots+a_{2k-1})
\]
is, up to sign, the Rademacher symbol of $A$.
Up to sign, it equals $3$ times the signature defect of the cusp \cite[\S3.2]{Hirzebruch1973EM}.
If $A$ is not a proper power in $\SL_2\Z$, then, up to sign, it also equals $12$ times the value at $s=0$ of the partial zeta function of the corresponding narrow ideal class, by a theorem of Meyer \cite[\S3]{Zagier1977Asterisque}; see also \cite[\S4]{Zagier1975MathAnn} and \cite[Theorem 5.60]{Atiyah1987MA}.
Its absolute value is an invariant of the group $\Z^2\rtimes_A\Z$.
On the pair of \cref{sec:puzzle} it takes the values $5$ and $1$, although the profinite completions of the two groups $\Z^2\rtimes_A\Z$ and $\Z^2\rtimes_B\Z$ are isomorphic (\cref{rem:nery}).
The proofs of this paper use the word of \cref{def:period} alone.
\end{remark}

\subsection{The permutation invariant}\label{sec:cycletype}
Fix a prime $q$ and consider the three polynomial maps of $\F_q^3$
\[
R\colon(x,y,z)\mapsto(x,z,xz-y),\quad
L\colon(x,y,z)\mapsto(z,y,yz-x),\quad
\varepsilon\colon(x,y,z)\mapsto(x,y,xy-z).
\]
These three maps are bijections: the map $\varepsilon$ is an involution, and
$R$ and $L$ have inverses
\[
R^{-1}(x,y,z)=(x,xy-z,y),\qquad L^{-1}(x,y,z)=(xy-z,y,x).
\]

These maps come from the action of $\Aut(F_2)$ on characters. Let
$F_2=\langle a,b\rangle$, and identify $\Out(F_2)$ with $\GL_2\Z$ through the
action on $F_2^{\mathrm{ab}}=\Z^2$ with basis $(a,b)$, matrices acting on
column vectors; the Nielsen moves $(a,b)\mapsto(a,ab)$, $(a,b)\mapsto(ab,b)$,
and $(a,b)\mapsto(a,b^{-1})$ then have the matrices $R$, $L$, and
$\mathrm{diag}(1,-1)$. For a representation $\rho$ of $F_2$ in $\SL_2$ of a
commutative ring, the trace of $\rho(w)$ is, for every $w\in F_2$, an integral
polynomial in the trace triple
$(x,y,z)=(\tr\rho(a),\tr\rho(b),\tr\rho(ab))$
\cite[\S5]{Horowitz1975TransAMS}. Hence an automorphism $\varphi$ of $F_2$
induces the polynomial map
$(x,y,z)\mapsto(\tr\rho\varphi(a),\tr\rho\varphi(b),\tr\rho\varphi(ab))$ of
affine $3$-space over $\Z$, inner automorphisms induce the identity, and the
three Nielsen moves induce $R$, $L$, and $\varepsilon$ (compare Goldman
\cite[\S\S1.2, 2.2.3]{Goldman2003GT}). Precomposition is a right action, so
this rule is an anti-homomorphism on $\GL_2\Z$. The map $g\mapsto\mathrm{diag}(1,-1)\,g^{-1}\,\mathrm{diag}(1,-1)$ is an anti-automorphism of $\GL_2\Z$ that fixes $R$, $L$, and $\mathrm{diag}(1,-1)$. Composing the two and passing to $\F_q$-points, we obtain a
homomorphism
\[
\sigma_q\colon \GL_2\Z\longrightarrow \Sym(\F_q^3),\qquad A\mapsto\sigma_q(A),
\]
under which the matrices $R$, $L$, and $\mathrm{diag}(1,-1)$ act by the three
maps above. By Macbeath's theorem \cite[Theorem 1]{Macbeath1969NT} every triple in
$\F_q^3$ is the trace triple of a representation $F_2\to\SL_2\F_q$. The \emph{cycle type} of $\sigma_q(A)$, and its restriction to the
level sets $\{x^2+y^2+z^2-xyz=\kappa\}$, are conjugacy invariants of $A$, unchanged
under $A\mapsto PAP^{-1}$ for $P\in\GL_2\Z$.

The same construction applies with $\F_q^3$ replaced by any finite level: for a finite
group $G$, let $\mathcal{N}_G=\{N\trianglelefteq F_2 : F_2/N\cong G\}$; then
$\Out(F_2)$ acts on the finite sets $X_G=\Hom(F_2,G)/\Inn(G)$ and
$\mathcal{N}_G$. We write $\sigma_G(A)$ for the permutation induced by $A$,
defined in the same way as $\sigma_q(A)$, and we name the set on which it acts
whenever both sets occur. For $G=S_4\cong\PGL_2\F_3$, the level used in \cref{sec:puzzle}, an
elementary count gives
$\#\mathcal{N}_{S_4}=\#\Epi(F_2,S_4)/\#\Aut(S_4)=216/24=9$.

The permutations attached to the two Nielsen generators are linear on fibers,
and this controls every computation in the paper. The fiber matrix $N(x)$
below is the rotation of \cite[(7)]{BourgainGamburdSarnak2026JAMS}, which
those authors trace to Goldman \cite{Goldman2003GT}.

\begin{lemma}[(Fiberwise linearization)]\label{lem:fiber}
The permutation $\sigma_q(R)$ fixes the coordinate $x$ and acts on each fiber
$\{x\}\times\F_q^2$ by the matrix
$N(x):=\left(\begin{smallmatrix}0&1\\-1&x\end{smallmatrix}\right)\in\SL_2\F_q$
in the coordinates $(y,z)$; similarly $\sigma_q(L)$ fixes $y$ and acts on $(x,z)$
by $N(y)$. Consequently
\begin{align*}
\ord\sigma_q(R)&=\ord\sigma_q(L)=e(q),\\
e(q)&=\exp\SL_2\F_q=q\cdot\mathrm{lcm}(q-1,q+1),
\end{align*}
and in the image of any word in $R,L,\varepsilon$ the exponent of each maximal
$R$- or $L$-block matters only modulo $e(q)$, and $e(q)$ is the least integer
for which this holds.
\end{lemma}

\begin{proof}
The map $R\colon(x,y,z)\mapsto(x,z,xz-y)$ is linear in $(y,z)$ with matrix $N(x)$ of
determinant $1$, and a linear map has permutation order equal to its matrix
order, which divides the exponent of $\SL_2\F_q$; likewise for $L$. Hence
$\ord\sigma_q(R)=\mathrm{lcm}_{x\in\F_q}\ord N(x)$, and this least common multiple equals $e(q)$:
$N(x)$ has characteristic polynomial $t^2-xt+1$, so taking $x=\lambda+\lambda^{-1}$
for $\lambda$ a generator of $\F_q^\times$ gives an element whose order is divisible by $q-1$,
taking $\lambda\in\F_{q^2}^\times$ of order $q+1$ and norm $1$ gives one of order
$q+1$, and $x=2$ gives a nontrivial unipotent, of order $q$. Consequently $\sigma_q(R)^{a}=\sigma_q(R)^{a\bmod e(q)}$ as
permutations, and blockwise substitution in a word leaves the total permutation
unchanged.
\end{proof}

Two consequences are worth stating at once. The order of $\sigma_q(R)$
depends on $q$ alone, and the cycle type of a word in $R$ and $L$
depends on its exponents only through their residues modulo $e(q)$: by
\cref{def:period}, a class of period $2k$ is therefore described at
$q$ by a point of $(\Z/e(q)\Z)^{2k}$. Short words carry little information, which
is the theme of \cref{sec:limits}. Large exponents are quick to evaluate, and
the computations of \cref{sec:limits} therefore reach traces of size $10^{21}$
(\cref{tab:twoblock}).

\begin{example}[(The pair of \cref{sec:puzzle} on $\F_q^3$)]\label{ex:puzzleq}
The matrices $A$ and $B$ of \cref{sec:puzzle} satisfy
$P^{-1}AP=LR^{6}=\left(\begin{smallmatrix}1&6\\1&7\end{smallmatrix}\right)$
and
$P'^{-1}BP'=L^{2}R^{3}=\left(\begin{smallmatrix}1&3\\2&7\end{smallmatrix}\right)$,
where $P=\left(\begin{smallmatrix}-1&-6\\0&-1\end{smallmatrix}\right)$ and
$P'=\left(\begin{smallmatrix}-1&-3\\0&-1\end{smallmatrix}\right)$; note that
$\tr(L^{a}R^{b})=2+ab$. We write $c^{m}$ for $m$ cycles of length $c$, so that
$\sum cm=q^{3}$. At $q=3$ both $\sigma_3(A)$ and $\sigma_3(B)$ have cycle type
$1^{3}\,2^{4}\,4^{1}\,12^{1}$. At $q=5$ the cycle types are
\[
1^{5}\,2^{8}\,3^{2}\,4^{6}\,6^{1}\,8^{4}\,12^{3}
\quad\text{and}\quad
1^{5}\,2^{8}\,3^{2}\,4^{4}\,5^{2}\,6^{1}\,10^{1}\,12^{2}\,16^{2},
\]
and at $q=7$ they are
\[
1^{7}\,2^{40}\,3^{2}\,4^{2}\,5^{4}\,6^{5}\,8^{2}\,10^{2}\,12^{2}\,16^{4}\,20^{2}\,28^{1}
\quad\text{and}\quad
1^{9}\,2^{33}\,3^{2}\,4^{11}\,6^{1}\,12^{8}\,28^{1}\,36^{1}\,52^{1},
\]
with $7$ and $9$ fixed points. So the primes $2$ (\cref{prop:q2}) and $3$ are
blind to the pair, while $5$ and $7$ detect it. Since these are the only two
classes of discriminant $60$ (\cref{ex:fake}), one has $p_{\min}(60)=5$. For
$q\ge7$ the fixed points of $\sigma_q(A)$ and $\sigma_q(B)$ are, up to finitely
many points, the $\F_q$-points of a rational curve and of an elliptic curve
(\cref{sec:route}), which accounts for $7$ and $9$.
\end{example}

\begin{remark}[(Why the levels $\SL_2\F_q$)]\label{rem:whysl2}
The levels $\SL_2\F_q$ are a choice of convenience, made for the coordinates
of this subsection: cycle types are computed in polynomial time
(\cref{sec:protocol}), the fixed loci are algebraic sets of dimension
at most one (\cref{sec:route}), and the least detecting prime is a statistic
of Linnik type. Other levels sometimes detect earlier: $\GL_2\F_3$
distinguishes the pair of \cref{sec:puzzle} while $\SL_2\F_3$ does not
(\cref{ex:fake}), and the pair of \cref{rem:wreathneeded} is detected on the
level $\mathcal{N}_{\SL_2\F_3}$. Whether the family $\SL_2\F_q$ always suffices
is part of \cref{conj:effective}.
\end{remark}

\subsection{Profinite meaning and coprime powers}\label{sec:profinite}
We first explain why the three formulations of \cref{sec:puzzle} are one.

\begin{lemma}[(Three formulations)]\label{lem:formulations}
For finitely generated groups $\Gamma$ and $\Gamma'$ the following are
equivalent:
\begin{enumerate}
\item $\wh{\Gamma}\cong\wh{\Gamma'}$;
\item $\Gamma$ and $\Gamma'$ have the same finite quotients up to isomorphism;
\item $\#\Epi(\Gamma,G)=\#\Epi(\Gamma',G)$ for every finite group $G$;
\item $\#\Hom(\Gamma,G)=\#\Hom(\Gamma',G)$ for every finite group $G$.
\end{enumerate}
\end{lemma}

\begin{proof}
For a finite group $G$ one has $\Hom(\Gamma,G)=\Hom(\wh{\Gamma},G)$, which
gives \textup{(1)}$\Rightarrow$\textup{(4)}. A homomorphism is a surjection
onto its image, so $\#\Hom(\Gamma,G)=\sum_{H\le G}\#\Epi(\Gamma,H)$, the sum
over the subgroups of $G$; this gives
\textup{(3)}$\Rightarrow$\textup{(4)} at once and
\textup{(4)}$\Rightarrow$\textup{(3)} by induction on $\#G$.
\textup{(3)}$\Rightarrow$\textup{(2)} is clear, and
\textup{(2)}$\Rightarrow$\textup{(1)} is the theorem of Dixon, Formanek,
Poland, and Ribes
\cite{DixonFormanekPolandRibes1982JPAA}; see also
\cite[Theorem 2.2]{Reid2018ProcICM}.
\end{proof}

The natural map $\Out(F_2)\to\Out(\wh{F_2})$ is injective: the group $F_2$
is conjugacy separable, and every automorphism of $F_2$ that preserves each
conjugacy class is inner, by a theorem of Grossman \cite{Grossman1974JLMS}. Since $\wh{F_2}$ is topologically finitely generated, $\Out(\wh{F_2})$ is a
profinite group, and the map extends continuously to
$\wh{\Out}(F_2)=\wh{\GL}_2\Z$. Asada's theorem, proved group-theoretically in
\cite{BuxErshovRapinchuk2011}, says that the finite characteristic quotients
of $F_2$ induce the full profinite topology on $\Out(F_2)$, and hence that this
extension is injective. Here $\wh{\GL}_2\Z$ is
the profinite completion of $\GL_2\Z$, and it is not $\GL_2\hZ$. The
difference between the two is the non-congruence part, and it is where the
invariants of this paper live (\cref{rem:noncongruence}). Since $\GL_2\Z$ is free-by-finite, it is
conjugacy separable \cite{Stebe1972ProcAMS,Dyer1979JLMS}: $A\sim B$ in $\GL_2\Z$ if and only if $A\sim B$ in
$\wh{\GL}_2\Z$.

The group $\Out(\wh{F_2})$ acts on $X_G=\Hom(\wh{F_2},G)/\Inn(G)$ and on
$\mathcal{N}_G$, and these actions extend those of $\Out(F_2)$. They also
descend to $\F_q^3$. Indeed, let $K$ denote the intersection of the kernels of
all homomorphisms $\wh{F_2}\to\SL_2\F_q$; it is an open characteristic
subgroup. For $\Phi\in\Aut(\wh{F_2})$ there are words $w_a,w_b\in F_2$ with
$\Phi(a)\equiv w_a$ and $\Phi(b)\equiv w_b$ modulo $K$, so that
$\rho\circ\Phi=(\rho(w_a),\rho(w_b))$ for every $\rho\colon F_2\to\SL_2\F_q$,
and the traces of $\rho(w_a)$, $\rho(w_b)$, and $\rho(w_aw_b)$ are integral
polynomials in the trace triple of $\rho$ (\cref{sec:cycletype}). Since every
triple arises, $\Phi$ induces a bijection of $\F_q^3$ that is compatible with
the trace map $X_{\SL_2\F_q}\to\F_q^3$. Hence the cycle types of $A$ on $X_G$,
on $\mathcal{N}_G$, and on $\F_q^3$ are invariants of the conjugacy class of
the image of $A$ in $\Out(\wh{F_2})$.

For $B\in\GL_2\Z$ and $\mu\in\hZ^\times$ we write $B^\mu$ for the $\mu$-th power of
$B$ in the closure of $\langle B\rangle$ in $\wh{\GL}_2\Z$, which is a
procyclic group.

\begin{lemma}\label{lem:muexist}
Let $A,B\in\GL_2\Z$ with $b_1(\Gamma_A)=b_1(\Gamma_B)=1$. If
$\wh{\Gamma}_A\cong\wh{\Gamma}_B$, then there is $\mu\in\hZ^\times$ such that
$A$ and $B^\mu$ are conjugate in $\Out(\wh{F_2})$; in particular the images of
$A$ and $B$ in $\GL_2(\Z/n\Z)$ generate conjugate cyclic subgroups for every
$n$. Moreover $\wh{\Gamma}_{A^k}\cong\wh{\Gamma}_{B^k}$ for every
$k\in\Z_{\ge1}$.
\end{lemma}

\begin{proof}
Let $\Psi\colon\wh{\Gamma}_A\to\wh{\Gamma}_B$ be an isomorphism. Since $b_1=1$,
the projection $\wh{\Gamma}\to\hZ$ to the maximal torsion-free abelian quotient
is unique up to a unit of $\hZ$, and its kernel is the closure of $F_2$ in
$\wh{\Gamma}$. That closure is isomorphic to $\wh{F_2}$, because $F_2$ is
finitely generated and normal in $\Gamma$ with quotient $\Z$, so that $\Gamma$
induces the full profinite topology on $F_2$
\cite[Lemma 2.2 and \S3]{BridsonReid2020AMS}. Hence $\Psi$ restricts to an
isomorphism $\psi\colon\wh{F_2}\to\wh{F_2}$, and $\Psi(t_A)=w\,t_B^{\mu}$ for
some $w\in\wh{F_2}$ and some $\mu\in\hZ^\times$, where $t_A$ and $t_B$ denote
the generators of the $\Z$-factors. Comparing the conjugation actions on
$\wh{F_2}$ gives
$\psi\circ\varphi_A\circ\psi^{-1}=c_w\circ\varphi_B^{\mu}$, where $\varphi_A$
and $\varphi_B$ lift $A$ and $B$, and $c_w$ denotes conjugation by $w$. This is
the asserted conjugacy, and its image in $\GL_2\hZ$ gives the statement on
$\GL_2(\Z/n\Z)$. Finally, the closure of $\Gamma_{A^k}$ in $\wh{\Gamma}_A$ is
the preimage of $k\hZ$, the isomorphism $\Psi$ maps it onto the preimage of
$\mu k\hZ=k\hZ$ in $\wh{\Gamma}_B$, and the closure of a subgroup of finite
index is its profinite completion.
\end{proof}

\begin{remark}[(The argument of Bridson--Reid--Wilton)]\label{rem:brw}
\Cref{lem:muexist} is the corrected form of
\cite[Lemma 2.5]{BridsonReidWilton2017}. Let $A,B\in\GL_2\Z$ satisfy
$\wh{\Gamma}_A\cong\wh{\Gamma}_B$, and let $K$ be a characteristic subgroup
of finite index in $F_2$. Lemma 2.5 there claims that the images of $A$ and
$B$ under $\Out(F_2)\to\Out(F_2/K)$ generate the same cyclic subgroup. The
proof identifies the two copies of $\wh{F_2}$ through the isomorphism and
lets $\hZ$ act on the common quotient $F_2/K$; but the identification is an
automorphism of $\wh{F_2}$ that need not restrict to an automorphism of $F_2$,
so the two images generate subgroups of $\Out(F_2/K)$ that are conjugate by
an element coming from $\Out(\wh{F_2})$, and not necessarily the same
subgroup. The proof of \cite[Theorem 2.4]{BridsonReidWilton2017} then
compares the orders of the images of $A$ and $B$ in a finite quotient $Q$ of
the image of a subgroup $H\leq\Out(F_2)$ in $\Out(F_2/K)$; the
conjugating element need not act on $Q$, so conjugate subgroups can have
images of different orders in $Q$. If $Q$ is a quotient of $\Out(F_2/K)$
itself, then conjugate elements have the same order in $Q$ and the argument
is complete. The conclusions of \cite{BridsonReidWilton2017} stand: for
Anosov monodromies by \cref{thm:frame}, and
for the other monodromies by \cite[Theorem 3.1]{BridsonReidWilton2017}, whose
proof uses only the equality of the orders of the images in $\Out(F_2/K)$,
which conjugacy does give.
\end{remark}

By \cref{lem:muexist}, the numbers $\#\Hom(\Gamma_{A^k},G)$, $k\ge1$, are
invariants of $\wh{\Gamma}_A$ for every finite group $G$. For the cycle type on
$\F_q^3$, which is not a number of homomorphisms (\cref{rem:notcount}), we use
the conjugacy of $A$ and $B^\mu$. The exponent $\mu$ leaves cycle types
unchanged:

\begin{lemma}[(Coprime powers)]\label{lem:mu}
Let $\sigma\in\Sym(X)$ be a permutation of a finite set and let
$k\in\Z_{\ge1}$ be prime to $\ord\sigma$. Then $\sigma^{k}$ has the cycle type of $\sigma$.
Consequently, for $\mu\in\hZ^\times$, the cycle type of $\sigma_G(B^\mu)$
equals that of $\sigma_G(B)$, on $\mathcal N_G$ and on every
$\langle\sigma_G(B)\rangle$-invariant subset. In particular, if the cycle
types of $\sigma_G(A)$ and $\sigma_G(B)$ differ, then
$\wh{\Gamma}_A\not\cong\wh{\Gamma}_B$.
\end{lemma}

\begin{proof}
A cycle of length $c$ of $\sigma$ splits under $\sigma\mapsto\sigma^{k}$
into $\gcd(c,k)$ cycles of length $c/\gcd(c,k)$; when $k$ is prime to
$\ord\sigma$, which is the least common multiple of the cycle lengths $c$, every
$\gcd(c,k)$ equals $1$ and the cycle type is unchanged. For the second
statement, $\sigma_G(B^\mu)=\sigma_G(B)^{\overline{\mu}}$ where $\overline{\mu}$ is the
image of $\mu$ in $\Z/m\Z$, $m=\ord\sigma_G(B)$; since $\mu$ is a unit of
$\hZ$, $\overline{\mu}$ is prime to $m$. The last statement combines this with \cref{lem:muexist}.
\end{proof}

Thus the ambiguity in $\mu$ has no effect: cycle types are invariants of the
set $\{A^{\mu}:\mu\in\hZ^\times\}$, and detection needs no comparison against
powers.

On the levels $X_G$ the cycle types carry the same information as counts of
homomorphisms. Recall
from \cref{def:level} the level
$X_G=\Hom(F_2,G)/\Inn(G)$, on which $\Out(F_2)$ acts. Let
$X_G^{\mathrm{epi}}\subset X_G$ denote the set of classes of surjections. Then
$\mathcal N_G=X_G^{\mathrm{epi}}/\Out(G)$, and
$\mathcal N_G=X_G^{\mathrm{epi}}$ when $\Out(G)=1$, as for $S_4$. When
$\Out(G)\ne1$, the cycle type on $\mathcal N_G$ is not determined by the cycle
type on $X_G$ (\cref{rem:wreathneeded}).

\begin{lemma}[(Levels and exponents)]\label{lem:exponent}
Let $G$ be a finite group, and write $\exp G$ for its exponent, the least
$n\ge1$ with $g^{n}=1$ for every $g\in G$, and recall
$X_G=\Hom(F_2,G)/\Inn(G)$ from \cref{def:level}. Then
\[
\sigma_G(R)^{n}(g,h)=(g,g^{n}h),\qquad \sigma_G(L)^{n}(g,h)=(gh^{n},h)
\]
on $X_G$, where $(g,h)\in G^2$ stands for the homomorphism $a\mapsto g$,
$b\mapsto h$, and each of $\sigma_G(R)^{n}$ and $\sigma_G(L)^{n}$ is the
identity if and only if $\exp G$ divides $n$. If two words have block exponents that agree
modulo $\exp G$, then they induce the same permutation of $X_G$, and $\exp G$
is the least integer for which this holds.
\end{lemma}

\begin{proof}
If $\exp G$ divides $n$, then $g^{n}=1$ for every $g\in G$, and the two maps
are the identity already on $\Hom(F_2,G)$. Conversely, let $g\in G$ and
consider the pair $(g,1)$. One has $\sigma_G(R)^{n}(g,1)=(g,g^{n})$, and this
is $\Inn(G)$-equivalent to $(g,1)$ only if some $u\in G$ satisfies
$ugu^{-1}=g$ and $u\,1\,u^{-1}=g^{n}$, that is, only if $g^{n}=1$. So
$\sigma_G(R)^{n}$ is the identity on $X_G$ only if $\exp G$ divides $n$. The
same argument applies to $\sigma_G(L)$, with the pair $(1,g)$.
\end{proof}

\begin{remark}[(A single level may need less)]\label{rem:levelmodulus}
On the invariant subset $\mathcal N_G$ a smaller integer can suffice. For
$G=A_4$ the permutation $\sigma_{A_4}(R)$ of the four kernels has order $3$, while
$\exp A_4=6$; on $\mathcal N_{A_4}$ the block exponents therefore matter only
modulo $3$. The counts of homomorphisms read all of $X_G$, and there $\exp G$
is the least integer that works.
\end{remark}

\begin{lemma}[(Counting)]\label{lem:count}
For an Anosov matrix $A\in\GL_2\Z$ and $k\in\Z_{\ge1}$,
$\#\Hom(\Gamma_{A^k},G)=\#G\cdot\#\Fix\bigl(A^k\curvearrowright X_G\bigr)$.
Hence the cycle type of $A$ on $X_G$ is determined by the numbers of homomorphisms to $G$ from the
cyclic covers $\Gamma_{A^k}$, $k\ge1$. These are also, up to the factor $(\#G)^{k-1}$, the numbers of
homomorphisms $\Gamma_A\to G\wr\Z/k\Z$ that map $F_2$ into the base group
$G^k$ and map $t$ to an element lying over $1\in\Z/k\Z$. Here $t\in\Gamma_A$ is the generator $1$ of the $\Z$-factor, so that
conjugation by $t$ induces $A$ on $F_2^{\mathrm{ab}}$.
\end{lemma}

\begin{proof}
A homomorphism $\Gamma_{A^k}=F_2\rtimes_{A^k}\Z\to G$ is a pair $(\rho,g)$ with
$\rho\in\Hom(F_2,G)$ and $g\in G$ such that $\rho\circ\varphi^k=c_g\circ\rho$,
where $\varphi\in\Aut(F_2)$ lifts $A$. Group the pairs by the $\Inn(G)$-orbit of $\rho$:
an orbit contributes $\#G$ if it is fixed by $A^k$ (the admissible $g$ form a
coset of the centralizer of $\rho$) and $0$ otherwise. For the last statement,
take a homomorphism $\Gamma_A\to G\wr\Z/k\Z$ of this kind, restrict it to $F_2$,
and read off the coordinates $\rho_1,\dots,\rho_k\colon F_2\to G$: the
relation imposed by $t$ determines $\rho_2,\dots,\rho_k$ from $\rho_1$ and
from $k-1$ entries of the wreath element, which are free, and the closing
relation around the cycle makes $\rho_1$, paired with the product of the
entries, a homomorphism $\Gamma_{A^k}\to G$; the count is therefore
$(\#G)^{k-1}\cdot\#\Hom(\Gamma_{A^k},G)$.
\end{proof}

\begin{remark}[(The total count)]\label{rem:totalcount}
The total number of homomorphisms $\Gamma_A\to G\wr\Z/k\Z$ is not determined by
the cycle type of $A$ on $X_G$. A homomorphism whose composite
$\chi\colon\Gamma_A\to\Z/k\Z$ is nontrivial on $F_2$ corresponds to
homomorphisms to $G$ from $\ker\chi$, a subgroup of finite index in $\Gamma_A$
that is not of the form $\Gamma_{A^k}$. For the pair of \cref{sec:puzzle}, the
group $A_4$, and $k=3$, the total numbers are $974\,592$ and $808\,704$,
although $A_4$ is metabelian and the two cycle types on $X_{A_4}$ agree
(\cref{prop:below24}). The difference comes from the four homomorphisms
$\chi$ that are nontrivial on $F_2$ and on $t$: each subgroup $\ker\chi$ has
$648$ homomorphisms to $A_4$ for $A$ and $360$ for $B$.
\end{remark}

\begin{remark}[(The two certificates)]\label{rem:notcount}
By \cref{lem:count} the cycle type on $X_{\SL_2\F_q}$ is determined by the
numbers $\#\Hom(\Gamma_{A^k},\SL_2\F_q)$ for $k\ge1$. The trace map
$X_{\SL_2\F_q}\to\F_q^3$ is equivariant and surjective but not injective,
and the cycle type of $\sigma_q(A)$ on $\F_q^3$ is a different invariant.
Detection by a prime $q$ therefore certifies
$\wh{\Gamma}_A\not\cong\wh{\Gamma}_B$ through \cref{lem:muexist,lem:mu}, without naming a finite group that receives
different numbers of homomorphisms from the two groups; \cref{q:count} asks
for one. Conversely, a finite group that receives different numbers of
homomorphisms, which \cref{thm:frame} guarantees, need not yield a detecting
prime; whether every genuine pair has one is open (\cref{def:pmin}).
\end{remark}

\subsection{The dictionary}\label{sec:translation}

A once-punctured torus bundle over $S^1$ with Anosov monodromy $A$ is a
one-cusped hyperbolic $3$-manifold, orientable exactly when $\det A=1$.
Conversely, by Stallings' fibration theorem and
\cite[Theorems B and D]{BridsonReid2020AMS}, among compact $3$-manifold groups
the property of being the group of such a bundle, together with the fiber
rank, is visible in the profinite completion when $b_1=1$. The objects of this
paper admit four descriptions, summarized below.

\begin{center}
\small
\renewcommand{\arraystretch}{1.25}
\setlength{\tabcolsep}{4pt}
\begin{tabular}{|>{\raggedright\arraybackslash}p{3.65cm}|>{\raggedright\arraybackslash}p{3.6cm}|>{\raggedright\arraybackslash}p{3.7cm}|>{\raggedright\arraybackslash}p{3.8cm}|}
\hline
Classical (Gauss) & Geodesic & $3$-manifold & Group theory\\
\hline\hline
class of disc.\ $t^2-4d$ & closed geodesic & $\Sigma_{1,1}$-bundle, $\tr=t$ &
the group $\Gamma_A$\\
\hline
automorph $A$ & holonomy matrix & monodromy & class of $A$ in $\Out(F_2)$\\
\hline
cycle type of $\sigma_q(A)$ & Frobenius data & finite-quotient invariant &
action on $X_G$ and on $\F_q^3$\\
\hline
ambiguous class, cyclic palindrome ($\det A=1$) & geodesic equal to its reverse modulo
$\PGL_2\Z$ & self-homeomorphism of $M_A$ reversing the base &
$A\sim A^{-1}$ in $\Out(F_2)$\\
\hline
\end{tabular}
\end{center}

\section{The congruence layer}\label{sec:bound}

\subsection{Orders and splitting}
The following facts are classical; we state them for later use. For an
Anosov matrix $A\in\GL_2\Z$ write $K_A=K_{f_A}$ for its quadratic field and,
for a prime $p$, $\overline{A}_p\in\GL_2\F_p$ for the reduction of $A$.

\begin{lemma}\label{lem:split}
Let $A\in\GL_2\Z$ be Anosov and let $p$ be a prime not dividing
$D_A=f_0^2\,\mathrm{disc}(K_A)$.
\begin{enumerate}
\item Suppose $\det A=1$. If $p$ splits in $K_A$, then the eigenvalues of
$\overline{A}_p$ lie in $\F_p^\times$ and $\ord\overline{A}_p\mid p-1$; if $p$ is inert
in $K_A$, then they lie in $\F_{p^2}\setminus\F_p$ and $\ord\overline{A}_p\mid p+1$.
\item Suppose $\det A=-1$ and $p$ is odd. If $p$ splits in $K_A$, then $\ord\overline{A}_p\mid p-1$; if $p$ is inert in $K_A$, then $\ord\overline{A}_p\mid 2(p+1)$ and
$\ord\overline{A}_p\nmid p+1$.
\end{enumerate}
\end{lemma}

\begin{proof}
At such a $p$ the two eigenvalues of $A$ remain distinct modulo a prime of
$K_A$ above $p$, so $\overline{A}_p$ is semisimple, with eigenvalues the
reductions of the eigenvalues of $A$ at a prime of $K_A$ above $p$, and
the splitting type of $p$ decides whether they lie in $\F_p^\times$ or in
$\F_{p^2}^\times\setminus\F_p^\times$; the divisibilities follow. For the
last clause of \textup{(2)}, at an odd inert $p$ the Frobenius interchanges
the two eigenvalues, whose product is $-1$, so $\lambda^{p}=-\lambda^{-1}$
and $\lambda^{p+1}=-1\ne1$.
\end{proof}

The orders $\ord\overline{A}_p$ determine the polynomial, by a theorem of
Corrales-Rodrig\'a\~nez and Schoof on the support problem.

\begin{lemma}\label{lem:orders}
Let $A,B\in\GL_2\Z$ be Anosov, and suppose that $\ord\overline{A}_p=\ord\overline{B}_p$
for all but finitely many primes $p$. Then $\det A=\det B$ and
$|\tr A|=|\tr B|$; if moreover $\det A=1$, then $\tr A=\tr B$.
\end{lemma}

\begin{proof}
Suppose first that $\det A=\det B=1$. Let $\lambda_A\in K_A$ and $\lambda_B\in K_B$
be eigenvalues of $A$ and $B$, and let $F=K_AK_B$. For a prime $p$ not
dividing $D_AD_B$ and a prime $\mathfrak P$ of $F$ above $p$, the
eigenvalues $\lambda_A^{\pm1}$ of $A$ are distinct modulo $\mathfrak P$, so
$\overline{A}_p$ is conjugate over $O_F/\mathfrak P$ to
$\mathrm{diag}(\lambda_A,\lambda_A^{-1})$, and $\ord\overline{A}_p$ is the order of
$\lambda_A$ in $(O_F/\mathfrak P)^\times$; likewise $\ord\overline{B}_p$ is the
order of $\lambda_B$. Hence, for all $n\in\Z_{\ge1}$ and all but finitely many
primes $\mathfrak P$ of $F$, one has $\lambda_A^n\equiv1\bmod\mathfrak P$ if
and only if $\lambda_B^n\equiv1\bmod\mathfrak P$. By
\cite[Theorem~1]{CorralesRodriganezSchoof1997JNT}, $\lambda_B$ is a power of
$\lambda_A$ and $\lambda_A$ is a power of $\lambda_B$: $\lambda_B=\lambda_A^k$ and
$\lambda_A=\lambda_B^l$ with $k,l\in\Z$. Then $\lambda_A^{kl-1}=1$, and since
$|\lambda_A|\ne1$ we get $kl=1$, so $\lambda_B=\lambda_A^{\pm1}$ and $\tr B=\tr A$.

In general, apply this to $A^2$ and $B^2$, which are Anosov of determinant
$1$; their orders $\ord(\overline{A}_p^{\,2})=\ord\overline{A}_p/\gcd(2,\ord\overline{A}_p)$ are
determined by those of $A$ and $B$, so $\tr A^2=\tr B^2$, that is,
$t_A^2-2d_A=t_B^2-2d_B$ with $t=\tr$ and $d=\det$. If $d_A\ne d_B$, then
$t_A^2-t_B^2=\pm4$, whose only integer solutions have $\{|t_A|,|t_B|\}=\{2,0\}$;
these are excluded because $A$ and $B$ are Anosov. Hence $d_A=d_B$ and
$|t_A|=|t_B|$.
\end{proof}

\begin{remark}\label{rem:orders}
For a prime $p\nmid D$, the least $m$ such that $\Gamma_A$ has a quotient
$(\Z/p\Z)^2\rtimes\Z/m\Z$ in which $\Z/m\Z$ acts faithfully and $F_2$ maps onto $(\Z/p\Z)^2$ is $\ord\overline{A}_p$, so the orders $\ord\overline{A}_p$ are determined by the
tower of abelian-fiber quotients, and \cref{lem:orders} recovers
$(\det A,|\tr A|)$, hence $f$ up to $X\mapsto-X$, from that tower.
\cref{thm:torsion} below does the same from two torsion orders, without
input from Chebotarev-type theorems, and it is the approach we use.

The tower also determines the congruence equivalence class, in the form
stated in \cref{sec:orders}. Let $A,B\in\GL_2\Z$ be Anosov. The towers of $A$
and $B$ are isomorphic exactly when
$\hZ^2\rtimes_A\hZ\cong\hZ^2\rtimes_B\hZ$, and the argument of
\cref{lem:muexist} shows that this holds exactly when $A$ is conjugate in
$\GL_2\hZ$ to $B^\mu$ for some $\mu\in\hZ^\times$. In that case
$u_m(A)=u_m(B)$ for every $m$, so \cref{thm:torsion} gives $\det A=\det B$
and $|\tr A|=|\tr B|$, with $\tr A=\tr B$ if $\det A=1$. Moreover
$\mathcal O(A)=\mathcal O(B)$, because $\Q_p[B^\mu]=\Q_p[B]$ for every prime
$p$. By \cref{thm:bound}, the matrix $A$ is then congruence equivalent to $B$
if $\tr A=\tr B$, and to $-B$ if $\tr A=-\tr B$. Conversely, if $\det B=-1$,
then $-B^{-1}=tI-B$ is congruence equivalent to $B$, and $-B$ and $-B^{-1}$
define isomorphic groups, so the towers of $B$ and $-B$ are isomorphic.
\end{remark}

\subsection{Conjugacy over $\hZ$ and the multiplicator ring}
The next lemma is a form of the Latimer--MacDuffee correspondence over $\hZ$;
the multiplicator-ring condition is essential, as the example after
\cref{lem:conductor} shows.

\begin{lemma}\label{lem:hzconj}
Let $A,B\in\GL_2\Z$ share the irreducible characteristic polynomial $f$. Then $A$ and
$B$ are conjugate in $\GL_2\hZ$ if and only if $\mathcal{O}(A)=\mathcal{O}(B)$.
\end{lemma}

\begin{proof}
Necessity ($\Longrightarrow$): $\mathcal{O}(A)\otimes\Z_p$ is determined by the
$\GL_2\Z_p$-class of $A$ for every $p$, and an integral ring in $K_f$ is determined by its localizations. Sufficiency ($\Longleftarrow$): write $\mathcal{O}'=\mathcal{O}(A)=\mathcal{O}(B)$. For each $p$, the modules
$V_A\otimes\Z_p$ and $V_B\otimes\Z_p$ are $\mathcal{O}'\otimes\Z_p$-lattices with
multiplicator exactly $\mathcal{O}'\otimes\Z_p$. Such a lattice is invertible:
written as $\lambda(\Z_p+\Z_p\tau)$ with $a\tau^{2}+b\tau+c=0$ and
$\gcd(a,b,c)=1$, it has multiplicator ring $\Z_p+\Z_p a\tau$, and its product
with the conjugate lattice is $(\lambda\overline{\lambda}/a)(\Z_p+\Z_p a\tau)$.
An invertible lattice over the semilocal ring $\mathcal{O}'\otimes\Z_p$ is
principal, so the two are isomorphic over
$\mathcal{O}'\otimes\Z_p$, and
an isomorphism of $O_f\otimes\Z_p$-modules is exactly a $P_p\in\GL_2\Z_p$ with
$AP_p=P_pB$. Then $\wh{P}=(P_p)_p\in\GL_2\hZ$ conjugates $A$ to $B$.
\end{proof}

The multiplicator ring can be read off from a single congruence. Write
$D=f_0^2d_K$ with $d_K$ the discriminant of $K$, so that $f_0$ is the
conductor of $O_f$ in $O_K$.

\begin{lemma}[(The multiplicator ring modulo the conductor)]\label{lem:conductor}
For a matrix $A=(a_{ij})\in\GL_2\Z$ put
\[
\mathrm{cont}(A)=\gcd(a_{12},\,a_{21},\,a_{11}-a_{22}),
\]
the largest $g\in\Z_{\ge1}$ such that $A$ is congruent to a scalar matrix
modulo $g$. If $A$ is Anosov with characteristic polynomial $f$, then
$\mathrm{cont}(A)$ divides $f_0$, and $\mathcal O(A)$ is the integral ring of
conductor $f_0/\mathrm{cont}(A)$. In particular $\mathcal O(A)$ depends only on
$A$ modulo $f_0$.
\end{lemma}

\begin{proof}
Put $g=\mathrm{cont}(A)$. The matrix $(A-a_{11}I)/g$ is integral, so
$(X-a_{11})/g\in\mathcal O(A)$. Hence $\mathcal O(A)$ contains the integral
ring $\Z[(X-a_{11})/g]$, in which $O_f$ has index $g$; therefore $g$ divides
$f_0$, and the conductor of $\mathcal O(A)$ divides $f_0/g$. Conversely, write
$f_0/h$ for the conductor of $\mathcal O(A)$. Since $O_f=\Z+f_0O_K$, there is
$c\in\Z$ with $(X-c)/f_0\in O_K$, and then $(X-c)/h$ lies in the integral ring
$\Z+(f_0/h)O_K=\mathcal O(A)$. So $(A-cI)/h$ is an integral matrix, that is,
$A\equiv cI$ modulo $h$, and $h$ divides $g$. Since $f_0/h$ divides $f_0/g$,
we get $h=g$.
\end{proof}

Without the multiplicator condition the conclusion of \cref{lem:hzconj} fails.
Take $f=X^2-38X+1$, which is irreducible because its discriminant
$D=1440=6^2\cdot40$ is not a square; here $f_0=6$ and $d_K=40$. Put
\[
A=\begin{pmatrix}1&36\\1&37\end{pmatrix},\qquad
B=\begin{pmatrix}1&18\\2&37\end{pmatrix}.
\]
Both matrices lie in $\SL_2\Z$ and have characteristic polynomial $f$, and one
has $\mathrm{cont}(A)=1$ and $\mathrm{cont}(B)=2$, so that $\mathcal O(A)=O_f$ while $\mathcal O(B)$ has
conductor $3$. The two matrices are not conjugate modulo $2$, since $B\equiv I$
and $A\not\equiv I$ modulo $2$.

\subsection{The class number bound}
Let $c_f=\#\Pic(O_f)$ denote the class number of the integral ring $O_f$.

\begin{theorem}\label{thm:bound}
Let $A\in\GL_2\Z$ be Anosov with irreducible characteristic polynomial $f$
and multiplicator ring $\mathcal{O}=\mathcal{O}(A)$. For an Anosov matrix
$B\in\GL_2\Z$ the following are equivalent:
\begin{enumerate}[label=\textup{(\roman*)}]
\item $B$ is conjugate to $A$ in $\GL_2(\Z/n\Z)$ for every $n$;
\item $B$ is conjugate to $A$ in $\GL_2\hZ$;
\item $B$ shares with $A$ the characteristic polynomial and the multiplicator
ring;
\item $B$ shares with $A$ the characteristic polynomial and is conjugate to
$A$ in $\GL_2(\Z/f_0\Z)$, where $f_0$ is the conductor of $O_f$; equivalently, $\mathrm{cont}(B)=\mathrm{cont}(A)$ (\cref{lem:conductor}).
\end{enumerate}
The set of $\GL_2\Z$-classes satisfying these conditions is a principal
homogeneous space under $\Pic(\mathcal{O})$, and the corresponding groups
$F_2\rtimes_B\Z$ fall into exactly
$\#\bigl(\Pic(\mathcal{O})/\langle\iota\rangle\bigr)$ isomorphism classes if
$\det A=1$, and into exactly $\#\Pic(\mathcal O)$ isomorphism classes if
$\det A=-1$; in both cases the number is at most $c_f$.
\end{theorem}

\begin{proof}
Each of \textup{(i)} and \textup{(ii)} implies that $A$ and $B$ share $f$,
since their traces and determinants agree modulo every $n$. If $B$ is
conjugate to $A$ in $\GL_2\hZ$, then it is conjugate modulo every $n$. Conversely, the set of $P\in\GL_2(\Z/n\Z)$ with $PAP^{-1}=B$ is finite
and, by assumption, nonempty for every $n$, and these sets form an inverse
system; the inverse limit is therefore nonempty, and any element of it
conjugates $A$ to $B$ over $\hZ$. This gives
\textup{(i)}$\Longleftrightarrow$\textup{(ii)}, and
\textup{(ii)}$\Longleftrightarrow$\textup{(iii)} is \cref{lem:hzconj}. The
implication \textup{(i)}$\Rightarrow$\textup{(iv)} is trivial; for a divisor $g$ of $f_0$, conjugation in $\GL_2(\Z/f_0\Z)$ preserves the
property of being scalar modulo $g$, hence it preserves $\mathrm{cont}(A)$,
so \textup{(iv)} implies \textup{(iii)} by \cref{lem:conductor}.

The
torsor structure is the Latimer--MacDuffee correspondence restricted to the
classes with multiplicator ring $\mathcal{O}$; the bound
$\#\Pic(\mathcal{O})\le c_f$ follows from the surjectivity of the extension
map $\Pic(O_f)\to\Pic(\mathcal O)$. Finally, by
\cite[Corollary 1.2]{BogopolskiMartinoVentura2007CA}, one has
$F_2\rtimes_A\Z\cong F_2\rtimes_B\Z$ if and only if $A\sim B^{\pm1}$ in
$\GL_2\Z$. The inverse of an ideal class is the class of the conjugate ideal,
on which $X$ acts as $\bar X=t-X=dX^{-1}$, that is, by the matrix
$tI-B=dB^{-1}$. If $\det B=1$, then this matrix is $B^{-1}$, which has
characteristic polynomial $f$, so the isomorphism classes are the
orbits of $\iota$. If $\det A=-1$, then $B^{-1}$ has characteristic polynomial
$X^2+tX-1\ne f$, so $F_2\rtimes_A\Z\cong F_2\rtimes_B\Z$ only if $A\sim B$.
\end{proof}

\begin{remark}
Before \cite{Xu2026-fullrigidity-arXiv} it was natural to read \cref{thm:bound} as an upper
bound for the profinite genus, refining the finiteness theorem of
\cite[Theorem 7.1]{BridsonReid2020AMS}: indeed
$\wh{\Gamma}_A\cong\wh{\Gamma}_B$ implies that the towers of abelian-fiber
quotients are isomorphic, which is condition \textup{(i)} for $B$ or for $-B$
(\cref{rem:orders}). After
\cite{Xu2026-fullrigidity-arXiv} the genus is $1$ (\cref{thm:frame}), and
the theorem plays the opposite role: it counts
the distinct groups whose towers of abelian-fiber quotients are isomorphic, that is, the size of the detection task in the congruence layer.
\end{remark}

\begin{remark}[(Where detection lives)]\label{rem:noncongruence}
By Asada's theorem \cite{BuxErshovRapinchuk2011}, the tower of \emph{all}
characteristic finite quotients of $F_2$ induces the full profinite topology
on $\Out(F_2)$; the tower of abelian-fiber quotients, by contrast, retains only
the image in $\GL_2\hZ$, and so does every congruence level
(\cref{prop:congblind}), among them every metabelian $G$ (\cref{prop:metabelian}). Since $\GL_2\Z$ is
virtually free, it admits many non-congruence finite quotients, and
\cref{thm:bound} says that the fibers of the congruence layer have size
governed by class numbers. The detection invariants of this paper are cycle
types on non-congruence levels, and they live in this non-congruence gap.

A characteristic subgroup $K$ of finite index in $F_2$ is a fixed point of
$\sigma_G$ on $\mathcal N_G$, $G=F_2/K$, for every $A$, and on $X_G$ the
class of the quotient map $F_2\to G$ is moved only through the induced
homomorphism $\GL_2\Z\to\Out(G)$. Chen, Lubotzky, and Tiep
\cite{ChenLubotzkyTiep2026CMH} and Hanany \cite{Hanany2025YangBaxter-arXiv}
produce characteristic quotients that are non-abelian simple, among them
infinitely many alternating groups; for $G=A_n$ the group $\Out(A_n)$ is
abelian, so the map $\GL_2\Z\to\Out(A_n)$ factors through
$\GL_2\Z^{\mathrm{ab}}\cong(\Z/2\Z)^2$, so the cycle type of $\sigma_G(A)$ on the orbit of this class is determined by $\det A$ and $A$ modulo $2$.
By \cite[Corollary 1.5]{Hanany2025YangBaxter-arXiv}, every once-punctured
torus bundle has infinitely many finite covers with Galois group alternating
or symmetric, coming from these characteristic quotients.
Characteristic subgroups are plentiful: Hanany and Lubotzky
\cite[Theorem 1.1]{HananyLubotzky2026ArchMath} show that their number up to
index $n$ has growth type $n^{\log n}$, the same type as for all normal
subgroups, and the subgroups realizing this growth lie between consecutive
terms of the Zassenhaus filtration, so the corresponding quotients are
$p$-groups; by \cref{lem:exponent}, such a level depends on the exponents of a
word only modulo a power of $p$.
\end{remark}

\subsection{Determining the polynomial from covers}
Let $A\in\GL_2\Z$ be Anosov and $m\ge1$. The bundle $M_{A^m}$ is the cyclic
cover of degree $m$ of $M_A$ in the bundle direction, that is, the pullback
of $M_A\to S^1$ along the covering $S^1\to S^1$ of degree $m$, and
$\pi_1(M_{A^m})=F_2\rtimes_{A^m}\Z$.

That $\det A$ and $\tr A$ are determined by $\wh{\Gamma}_A$ is stated in
\cite[Proposition 3.2]{BridsonReid2020AMS}, where it is proved from the torsion of $H_1(\Gamma_A)$ and a mod $3$ argument; for free-by-cyclic groups with
$b_1=1$ in general, see Hughes--Kudlinska \cite{HughesKudlinska2023FBC1-arXiv}.
For $\det A=-1$ only $|\tr A|$ can be an invariant, since $A$ and $A^{-1}$
define the same group and have opposite traces. For $\det A=1$ the order
$u_1=|t-2|$ alone does not distinguish the traces $t$ and $4-t$, for instance
$7$ and $-3$. The following variant uses two torsion orders, and the second
one settles the sign.

\begin{theorem}\label{thm:torsion}
One has $H_1(M_{A^m})\cong\Z\oplus\Z^2/(A^m-I)\Z^2$, so
$u_m=\#H_1(M_{A^m})_{\mathrm{tors}}=|\det(A^m-I)|=|d^m-t_m+1|$, where
$t_m=\tr A^m$. The data $(u_1,u_2)$ determines $(\det A,|\tr A|)$, hence
$f$ up to $X\mapsto -X$, and $f$ itself when $\det A=1$. Explicitly, for $\det A=1$ one has $u_1=|t-2|$ and
$u_2=|t^2-4|$, the discriminant; for $\det A=-1$, $u_1=|t|$ and $u_2=t^2$.
\end{theorem}

\begin{proof}
The homology of $F_2\rtimes_{A^m}\Z$ is $\Z\oplus\mathrm{coker}(A^m-I)$, and
$\det(A^m-I)=\det A^m-\tr A^m+1$. For $\det A=1$ the equality $u_2=u_1^2$
would read $|t+2|=|t-2|$, which forces $t=0$; so $u_2=u_1^2$ holds exactly
when $\det A=-1$, and then $|t|=u_1$. Otherwise $\det A=1$, and from
$|t-2|=u_1$ and $|t+2|=u_2/u_1$ the sign of $t$, hence $t$ itself, follows.
\end{proof}

By \cref{lem:muexist} the subgroups $\Gamma_{A^m}$ correspond under every
isomorphism of profinite completions, so $u_1$ and $u_2$ are invariants of
$\wh{\Gamma}_A$, and they determine $f$ up to $X\mapsto-X$. The abelian-fiber
quotients then determine the congruence equivalence class, up to the sign of
\cref{rem:orders}. All further detection therefore takes place inside one
congruence equivalence class, whose size is given by \cref{thm:bound}; this is
the subject of the next sections.

\begin{remark}[(Sign)]\label{rem:sign}
The element $-I\in\GL_2\Z$ is the class of $a\mapsto a^{-1}$,
$b\mapsto b^{-1}$, which fixes every trace triple. Hence $\sigma_q$ factors
through $\PGL_2\Z$, and $\sigma_q(-A)=\sigma_q(A)$ for every $q$. That
factorization has a classical form. Let $\Sigma\cong(\Z/2\Z)^2$ denote the
group of \emph{even sign changes} of a trace triple, those that reverse the
signs of an even number of the three coordinates. By a theorem of Horowitz
\cite[Theorems 1 and 2]{Horowitz1975TransAMS}, in the form recorded by Goldman
\cite[Abstract and Appendix]{Goldman2003GT}, the automorphism group of the
polynomial $\kappa$ is $\PGL_2\Z\ltimes\Sigma$; the sign changes are not
induced by automorphisms of $F_2$, and $\PGL_2\Z$ permutes them, so the
product is semidirect.
These sign changes return in \cref{sec:signtwist}.

For $\det A=1$ the sign of $A$ is nevertheless recovered by $u_1$, as the
proof of \cref{thm:torsion} shows. For $\det A=-1$ it is not. One has
$u_m(A)=u_m(-A)$ for all $m$, and also
$\ord\overline{A}_p=\ord(-\overline{A}_p)$ for every prime $p$. Indeed, since
$\det\overline{A}_p=-1$, a power $\overline{A}_p^{\,j}$ can equal $\pm I$ only
for even $j$, and then $(-\overline{A}_p)^{j}=\overline{A}_p^{\,j}$; so the two
orders agree. The homology groups of the cyclic covers agree as well. For
even $m$ one has $(-A)^m=A^m$. For odd $m$ the matrix $C=A^m$ has determinant
$-1$; a congruence $C\equiv\pm I$ modulo $g$ then forces $g\mid2$, and
$C\equiv I$ modulo $2$ is the same condition as $C\equiv-I$ modulo $2$, so that
$\mathrm{coker}(C-I)\cong\mathrm{coker}(C+I)$.

Since $-A^{-1}=tI-A$ is the automorph of the conjugate class
$\overline{\mathfrak a}$, one has $\Gamma_A\cong\Gamma_{-A}$ exactly when the
class $\mathfrak a$ is ambiguous. When it is not, the pair
$(\Gamma_A,\Gamma_{-A})$ is invisible to the congruence layer and to the cycle
types on $\F_q^3$. This is why the experiments of
\crefrange{sec:records}{sec:capacity} are in the family $\det=1$, and why
\cref{def:pmin} counts classes modulo inversion. The levels $X_G$ are not
subject to this restriction: the class of $-I$ acts on $X_G$ by
$(g,h)\mapsto(g^{-1},h^{-1})$, which is not the identity in general.

An example is $t=15$, where $D=229$ and the class number is $3$, with the
nonprincipal class of
$A=\left(\begin{smallmatrix}1&5\\3&14\end{smallmatrix}\right)$. We compared
the numbers of homomorphisms from $\Gamma_A$ and from $\Gamma_{-A}$ to a range
of groups of order at most $720$, among them the symmetric and alternating
groups up to $S_6$, the dihedral and Frobenius groups, $\GL_2\F_3$,
$\SL_2\F_5$, $\SL_2\F_7$, and $\GL_2\F_5$. They were equal. The two groups are
nevertheless distinguished by a small computation. Each of them has four
conjugacy classes of subgroups of index $4$. Three of the four abelianizations
agree, and the remaining one is
$\Z\oplus\Z/2\Z\oplus\Z/3\Z\oplus(\Z/5\Z)^2$ for $\Gamma_A$ and
$\Z\oplus\Z/2\Z\oplus(\Z/3\Z)^2\oplus\Z/5\Z$ for $\Gamma_{-A}$. The
abelianizations of the subgroups of a given finite index are invariants of the
profinite completion, so $\wh{\Gamma}_A\not\cong\wh{\Gamma}_{-A}$, and this
certificate does not use \cref{thm:frame}; compare \cref{q:middle}.
\end{remark}

\subsection{Examples}\label{sec:examples}

\begin{example}[(Congruence equivalent pairs)]\label{ex:fake}
\begin{enumerate}
\item The pair $A,B$ of \cref{sec:puzzle}: $\det=1$, $f=X^2-8X+1$, $D=60$, a
fundamental discriminant, so $\mathcal O=O_f=\Z[\sqrt{15}]$ is maximal, of
class number $2$, and \cref{thm:bound} says these are the only two
classes with this $f$ and that they are conjugate in $\GL_2\hZ$. The mapping tori share $H_1\cong\Z\oplus\Z/6\Z$, the numbers of
homomorphisms to every group of order less than $24$
(\cref{prop:below24}), and also the numbers $\#\Hom(\Gamma_A,S_4)=216$ and
$\#\Hom(\Gamma_A,\SL_2\F_3)=144$. No group of order less than $48$ has
different counts, since $S_4$ and $\SL_2\F_3$ are the only such groups that are
not metabelian (\cref{prop:metabelian}). Six groups of order $48$ are not
metabelian, and exactly two of them have different counts: $\GL_2\F_3$, with
$480$ against $576$, and the binary octahedral group, with $384$ against
$288$. The products $\Z/2\Z\times S_4$ and $\Z/2\Z\times\SL_2\F_3$ have equal
counts, since the count of homomorphisms to a direct product is the product of
the counts. The groups $A_5$ and $S_5$ distinguish the pair as well, with
$600$ against $960$ and $1800$ against $2160$.
\item The pair $A'=\left(\begin{smallmatrix}3&10\\1&3\end{smallmatrix}\right)$,
$B'=\left(\begin{smallmatrix}3&5\\2&3\end{smallmatrix}\right)$: Anosov, $\det=-1$,
$f=X^2-6X-1$, and $\Z[\sqrt{10}]$ has class number $2$
\cite[Example 3.2]{ConradK2012matrixconj}. Here the counts to $S_3,A_4,D_4,D_5,D_6,Q_8$
agree ($30$, $72$, $48$, $40$, $120$, and $16$), while those to $S_4$ and to
$\SL_2\F_3$ already
differ ($240$ against $312$, and $240$ against $144$).
\end{enumerate}
\end{example}

\begin{example}[(Certification)]\label{ex:detect}
For $G=S_4$ one has $\#\mathcal{N}_{S_4}=9$. The images of the pair $A,B$ of
\cref{sec:puzzle} in $\Sym(\mathcal{N}_{S_4})\cong S_9$ have cycle types
$[6,2,1]$ and $[2,2,2,2,1]$. Each fixes one kernel, and the non-surjective strata agree by
\cref{prop:below24}, so the numbers of homomorphisms to $S_4$ agree. The squares have types $[3,3,1,1,1]$ and
$[1,1,1,1,1,1,1,1,1]$, with $3$ and $9$ fixed kernels, so the double covers $\Gamma_{A^2},\Gamma_{B^2}$ have
different numbers of homomorphisms to $S_4$, namely $744$ and $888$, and the
total numbers of homomorphisms to $S_4\wr\Z/2\Z$ are $88\,704$ and $89\,856$
(compare \cref{rem:totalcount}). Hence the
classes are not conjugate in $\Out(\wh{F_2})$, and since cycle types are unchanged
under $B\mapsto B^{\mu}$ (\cref{lem:mu}), $\wh{\Gamma}_A\not\cong\wh{\Gamma}_B$.
This is an elementary certificate, independent of
\cite{Xu2026-fullrigidity-arXiv}, at a single level, attached to a group of
order $24$. For the
pair $A',B'$ of \cref{ex:fake}(2) the types are $[4,3,2]$ and
$[4,2,1,1,1]$, with $0$ and $3$ fixed kernels, which is the difference
$312-240=3\cdot24$; for the squares they are $[3,2,2,1,1]$ and
$[2,2,1,1,1,1,1]$.
\end{example}

\begin{remark}\label{rem:nery}
Nery \cite[Theorem 1.1]{Nery2020CA} states that the profinite genus of
$\Z^2\rtimes_A\Z$ equals the class number of the field $\Q(\lambda)$, where
$\lambda$ is an eigenvalue of $A$. The argument counts the classes of
matrices with the characteristic polynomial of $A$ by the correspondence of
Latimer and MacDuffee, which counts ideal classes of the integral ring
$\Z[\lambda]$ rather than of the maximal order, and it does not take into
account that $\Z^2\rtimes_B\Z\cong\Z^2\rtimes_{B^{-1}}\Z$; the revised version
arXiv:1811.07202v2 gives bounds in terms of the ideal classes of
$\Z[\lambda]$. In the terms of this paper, the groups $\Z^2\rtimes_B\Z$ with
the same profinite completion as $\Z^2\rtimes_A\Z$ are those with $B$
congruence equivalent to $A$, or, when $\det A=-1$, to $-A$
(\cref{rem:orders}), and two of them
are isomorphic exactly when the matrices are conjugate up to inversion. This
is \cite[Proposition 1.2 and Remark 4.1]{Funar2013GT} when $|\tr B|\ne2$; in
general the subgroup $\Z^2$ is characteristic when $B$ has no eigenvalue $1$
\cite[Lemma 2.1]{Nery2020CA}, and the conjugacy up to inversion follows as
in \cite[Lemmas 2.2 and 2.3]{Nery2020CA}. So, among the groups
$\Z^2\rtimes_B\Z$ with $B\in\GL_2\Z$, the number of isomorphism classes with
the same profinite completion as $\Z^2\rtimes_A\Z$ is the number of
isomorphism classes in \cref{thm:bound}:
$\#(\Pic\mathcal O(A)/\langle\iota\rangle)$ if $\det A=1$, and
$\#\Pic\mathcal O(A)$ if $\det A=-1$.
\end{remark}

\section{Detection within a polynomial: certificates, records, and two laws}\label{sec:records}

\subsection{Genuine pairs and detection}\label{sec:genuine}
Throughout this section and the next we work in the family $\det=1$,
$f=X^2-TX+1$ with $T\ge3$, $D=T^2-4$. We consider the $\GL_2\Z$-conjugacy
classes whose multiplicator ring is $O_f$ itself, that is, the classes of the
primitive forms of discriminant $D$. These are the classes enumerated in
\cref{sec:protocol}, and by \cref{thm:bound} they form a single fiber of the
congruence layer, a torsor under $\Pic(O_f)$ of size $c_f$. If $f_0>1$, then
there are further classes with the same characteristic polynomial and a larger
multiplicator ring, and the congruence invariant $\mathrm{cont}(A)$ of \cref{lem:conductor}
takes a different value on those classes. We leave them aside, and
$p_{\min}(D)$ always refers to the fiber with multiplicator ring $O_f$
(\cref{def:pmin}). The fibers with a larger multiplicator ring are discussed
in \cref{rem:imprimitive}.

The cycle type of $\sigma_q(A)$ is unchanged under $A\mapsto A^{-1}$, so it
does not separate a class $\mathfrak a$ from its inverse $\mathfrak a^{-1}$,
the class of $A^{-1}$. Since $\Gamma_A\cong\Gamma_B$ if and only if
$\mathfrak b=\mathfrak a^{\pm1}$ (\cref{thm:frame}), the pairs
$\{\mathfrak a,\mathfrak a^{-1}\}$ are the isomorphism classes of the groups in
the fiber, and we count classes modulo inversion in the tables below; their
number is $k(D)$. A pair of classes $\mathfrak a,\mathfrak b$ is said to be
\emph{genuine} if $\mathfrak a\neq\mathfrak b^{\pm1}$; it is then a pair of
distinct groups inside a single fiber of the congruence layer.

\begin{definition}\label{def:pmin}
Let $(\mathfrak a,\mathfrak b)$ be a genuine pair with automorphs $A,B$. A prime $q$
\emph{detects} the pair if the cycle types of $\sigma_q(A)$ and $\sigma_q(B)$
on $X(\F_q)=\F_q^3$ differ; otherwise $q$ is said to be \emph{blind} to the
pair. A prime admitted as a candidate for detection is called a
\emph{witness}. For a general finite level, replace
$\sigma_q$ by $\sigma_G$; we then say that the quotient level $G$ detects
the pair. We write $p_{\min}(\mathfrak a,\mathfrak b)$ for the least
detecting prime of the pair, with $p_{\min}(\mathfrak a,\mathfrak b)=\infty$
if no prime detects it. We write
$p_{\min}(D)=\max_{(\mathfrak a,\mathfrak b)}p_{\min}(\mathfrak a,\mathfrak b)$
for the maximum over the genuine pairs of discriminant $D$ with
multiplicator ring $O_f$, that is, over the fiber of \cref{sec:genuine}, as
in \cref{sec:results}; it is defined when such a pair exists.

For $\det A=-1$, that is, for $f=X^2-tX-1$, the same definitions are used
with the fiber of $f$: classes are counted modulo inversion, a pair of classes
is genuine if $\mathfrak a\ne\mathfrak b^{\pm1}$, and $k(D)$ and
$p_{\min}(D)$ are defined as above. The inverse of the class of $A$ is the
class of $tI-A=dA^{-1}$ (proof of \cref{thm:bound}), which is $A^{-1}$ for
$\det A=1$ and $-A^{-1}$ for $\det A=-1$; in both cases the cycle type of
$\sigma_q(A)$ is unchanged, since $\sigma_q(-A)=\sigma_q(A)$
(\cref{rem:sign}). For $\det A=-1$ the pair $\{\mathfrak a,\mathfrak a^{-1}\}$
thus consists of the two groups $\Gamma_A$ and $\Gamma_{-A^{-1}}\cong\Gamma_{-A}$
of \cref{rem:sign}, which no prime separates, and a genuine pair is a pair of
groups in the fiber that are distinct up to this sign.
\end{definition}

By \cref{lem:mu}, detection certifies $\wh{\Gamma}_A\not\cong\wh{\Gamma}_B$.
Whether $p_{\min}(\mathfrak a,\mathfrak b)=\infty$ occurs is open, and
\cref{conj:effective} would rule it out.

\begin{remark}[(The fibers with a larger multiplicator ring)]\label{rem:imprimitive}
Recall from \cref{lem:conductor} the integer $\mathrm{cont}(A)$, the largest
$g\in\Z_{\ge1}$ such that $A$ is congruent to a scalar matrix modulo $g$, and
that the multiplicator ring of $A$ has conductor $f_0/\mathrm{cont}(A)$. Under
the correspondence of \cref{sec:orders}, $\mathrm{cont}(A)$ is the content of
the associated form. The quantity $\mathrm{cont}(A)$ is invariant under conjugation
in $\GL_2\Z$. The fiber studied in this section is the one with
$\mathrm{cont}(A)=1$. If $\mathrm{cont}(A)=g>1$, then $A=aI+gB$ for a matrix
$B\in M_2(\Z)$ of content $1$ and of discriminant $D/g^{2}$.

We have run the scan of \cref{sec:protocol} over the fibers with
$\mathrm{cont}(A)>1$ in the range $T\le771$. There are $725$ such fibers
containing at least two classes modulo inversion, and every genuine pair in them
is detected, with $p_{\min}\le11$. The value $11$ occurs once, at $T=524$. In
$46$ of these fibers the value exceeds the one attained at the same trace in
the fiber with multiplicator ring $O_f$, and for that reason the records of
\cref{sec:recordstable} are stated for the latter fiber alone.

One feature of these fibers deserves mention. If a prime $q$ divides
$\mathrm{cont}(A)$, then every class of the fiber reduces to one and the same
scalar matrix modulo $q$, so that the classes are already equal at level $q$.
Their cycle types on $X(\F_q)$ nevertheless differ in many cases. Among the
$261$ fibers in the range with $3\mid\mathrm{cont}(A)$, the prime $3$ detects
a genuine pair in $132$ of them and distinguishes all the classes in $33$, and
among the $81$ fibers with $5\mid\mathrm{cont}(A)$, the prime $5$ detects a
genuine pair in all $81$ and distinguishes all the classes in $66$. The smallest instance
is $T=38$, where the two classes are
$\left(\begin{smallmatrix}13&-18\\-18&25\end{smallmatrix}\right)$ and
$\left(\begin{smallmatrix}1&-6\\-6&37\end{smallmatrix}\right)$. Both are
congruent to the identity modulo $3$, while their cycle types on $X(\F_3)$ are
$1^{7}\,2^{10}$ and $1^{15}\,2^{6}$. These fibers therefore show, in an
explicit form, that $X(\F_q)$ is not a congruence level: the classes agree
modulo $q$, yet $q$ detects them, which \cref{prop:congblind} forbids for a
congruence level.
\end{remark}

\begin{remark}[(Level refinement)]\label{rem:levelwise}
The permutation $\sigma_q(A)$ preserves each level set
$X_\kappa(\F_q)=\{x^2+y^2+z^2-xyz=\kappa\}$, and the $q$-tuple of cycle
types on the level sets is a finer invariant, again unchanged under
$A\mapsto A^{\mu}$ by \cref{lem:mu}. We write $N'(q)$ for the number of such
$q$-tuples realized by the image of $\sigma_q$. Refining can only lower $p_{\min}$, so every upper bound
on $p_{\min}$ in this paper, and in particular the scans of
\cref{sec:records}, holds for the refined invariant as well; the
blindness constructions of \cref{sec:limits} produce equal or conjugate
permutations and so are blind for the refined invariant too. The one
statement that changes is the capacity bound, \cref{prop:capacity},
where the exponent drops from $2/5$ to $1/3$. We work with the cycle type on
$X(\F_q)$ throughout, since the computations use it.
\end{remark}

\subsection{Protocol}\label{sec:protocol}
For each $T$ we enumerate the classes of discriminant $D=T^2-4$ by reduced forms
and continued-fraction cycles, realize automorph representatives through the
Latimer--MacDuffee correspondence, and compare the cycle types of
the induced permutations of $\F_q^3$ for $q=3,5,7,\dots$ in turn. For large $T$
the computation is organized by the block structure of the automorph word. By
\cref{lem:fiber}, a power $R^a$ or $L^a$ acts fiberwise by a power of
a fixed matrix in $\SL_2\F_q$, so its cycle data depend on $a$ only modulo
$\exp\SL_2\F_q$. This reduces traces of size $10^{6}$ and beyond to uniformly
bounded computations. For a single class of period $2k$ the cycle type of
$\sigma_q(A)$ is obtained by applying the word once to each of the $q^3$
points, in time $O(q^3\,k\log T)$, which is the polynomial-time claim of
\cref{sec:results}. The code and the data accompany the paper. The repository is
organized by the claims it supports, and its README gives, for each numerical
statement, the script that produces it. The enumeration of classes and the
Vieta action are implemented twice, and every statement below was checked
against both implementations.

\subsection{The rule: the first few primes suffice}
Our scan reaches $T=20\,000$, hence $4\times10^8$ in discriminant and $976$ in
the number of classes modulo inversion; the class number itself reaches
$1920$, at $T=19\,930$. Throughout that range \emph{every} genuine pair is detected,
with $p_{\min}\le 13$, and $p_{\min}=13$ occurs at only three traces,
$T=18\,476$, $18\,480$, and $18\,484$.
The scan is gap-free, and we record it in \cref{tab:rule} by decades of $T$, the natural scale
since $\log D=2\log T+O(T^{-2})$. The column $\#D$ counts the discriminants in
the range whose fiber contains a genuine pair. The eight that are excluded,
all with $T\le21$, have a single class.

\begin{table}[ht]
\caption{The distribution of $p_{\min}$ over the gap-free scan of all traces
$T\le20\,000$.}\label{tab:rule}
\centering
\begin{tabular}{@{}lrrrrrrr@{}}
\toprule
& & \multicolumn{5}{c}{$p_{\min}$} & max.\ no.\\
\cmidrule(lr){3-7}
range of $T$ & $\#D$ & $3$ & $5$ & $7$ & $11$ & $13$ & of classes\\
\midrule
$<10^{3}$            & $989$   & $12$ & $441$ & $536$  & $0$   & $0$ & $56$\\
$10^{3}$--$10^{4}$   & $9\,000$  & $0$  & $118$ & $8\,616$ & $266$ & $0$ & $544$\\
$10^{4}$--$2\cdot10^{4}$ & $10\,001$ & $0$  & $0$   & $9\,409$ & $589$ & $3$ & $976$\\
\midrule
total                & $19\,990$ & $12$ & $559$ & $18\,561$ & $855$ & $3$ & \\
\bottomrule
\end{tabular}
\end{table}

The distribution shifts by one prime per decade: $q=5$ falls from $45\%$ to
$1.3\%$ to nothing, $q=7$ takes over, $q=11$ grows steadily, and $13$ appears
only near the end of the range. The last column of \cref{tab:rule} shows the contrast: the number
of classes grows by more than an order of magnitude across the same range,
while $p_{\min}$ does not follow it. Detection is limited by the size of $D$, not by the size of the class
group. This is consistent with \cref{thmA}, and it shows that the
capacity bound of \cref{thmF} is far from binding here. (A caution about sampling: taking ``round'' traces, say $T\equiv0\bmod 10$,
forces $5\nmid D$ and underestimates $p_{\min}$ slightly. In the range
$4000<T\le20\,000$ the value $p_{\min}=11$ occurs at $5.1\%$ of all traces and
at $4.3\%$ of the round ones, and for $T\le4000$ no such effect is visible.
Sparse sampling at large $T$ overestimates $p_{\min}$. \Cref{tab:rule} comes
from a gap-free scan.) The statistics use the
cycle type on all of $X(\F_q)$, as in \cref{def:pmin}; for the
level refinement of \cref{rem:levelwise} the table is an upper bound
throughout, and the records of \cref{sec:recordstable} are the same for
either normalization.

\begin{remark}[(Ramified primes detect)]\label{rem:ramdetect}
Ramified primes are admitted as witnesses throughout, and they are effective:
at $T=243$, where $q=5$ ramifies, the seven classes already receive seven
distinct cycle types at $q=5$, and the same happens at $q=7$ for
$T=240$, $250$, $268$, and $278$. Ramification is therefore no obstruction to detection.
\end{remark}

\subsection{Records of simultaneous blindness}\label{sec:recordstable}
By \cref{thm:pigeon}, for every finite set $S$ of primes some genuine
pair is missed by every prime in $S$; the records in \cref{tab:records} show how early this
happens. A discriminant $D$, or its trace $T$, is said to be \emph{blind at
$S$} if some genuine pair of discriminant $D$ is detected by no $q\in S$; for
the initial segments $S=\{q\le p\}$ used below this says $p_{\min}(D)>p$. Blindness is thus a statement about the existence of one
undetected pair, not about all pairs failing.

For a prime $p$, let $M(p)$ denote the least trace that is blind at $\{q\le p\}$, and put
$D(p)=M(p)^2-4$. Here $\Lambda_p=\mathrm{lcm}\{e(q):q\le p\}$, as in
\cref{thmD}.

\begin{table}[ht]
\caption{Records of simultaneous blindness: the least trace $M(p)$ blind at
every $q\le p$.}\label{tab:records}
\centering
\small
\begin{tabular}{@{}rrrrrrl@{}}
\toprule
$p$ & $M(p)$ & $\log M(p)$ & $M(p)/\Lambda_p$ & $p_{\min}(D(p))$
& $p_{\min}/\log D(p)$ & status\\
\midrule
$3$  & $8$              & $2.1$  & $0.67$ & $5$  & $1.22$ & minimal\\
$5$  & $63$             & $4.1$  & $1.05$ & $7$  & $0.84$ & minimal\\
$7$  & $1\,350$         & $7.2$  & $1.61$ & $11$ & $0.76$ & minimal\\
$11$ & $18\,476$        & $9.8$  & $2.00$ & $13$ & $0.66$ & minimal\\
$13$ & $240\,236$       & $12.4$ &        &      &        & least known (\cref{cor:Mp})\\
$17$ & $24\,504\,476$   & $17.0$ &        &      &        & least known (\cref{cor:Mp})\\
\bottomrule
\end{tabular}
\end{table}

The first four records are minimal by a gap-free search of every $T\le20\,000$. At each trace of \cref{tab:records}, exactly one pair of classes is detected by no prime $q\le p$, where $p$ is the prime of its row. At $T=63$ the two classes have periods $2$ and $4$.

The records are close to linear in $\log T$, and the construction of
\cref{sec:twoblock} explains why. For the pair of \cref{cor:Mp} one has
$\log T_p=(1+o(1))p$, while $p_{\min}(T_p^2-4)$ is at least the prime
following $p$; the family therefore satisfies
\[
p_{\min}\ \ge\ (1+o(1))\log T=(1+o(1))\tfrac12\log D.
\]
For every prime $p$ in \cref{tab:twoblock}, the least prime detecting
this pair is the prime following $p$, so equality holds there.

The family is not always the best possible. Two of the certified entries can
be compared with it, and they show how close it comes. At $p=7$ the least
blind trace is $1350$, below $T_7=1676$. At $p=11$ the least blind trace is
$18\,476$, which is $T_{11}$ itself.
Below $20\,000$ exactly three traces are blind at $\{3,5,7,11\}$, namely
$18\,476$, $18\,480$, and $18\,484$, and these are the members $k=3$, $k=1$,
and $k=-1$ of the family. We know of no family with a larger ratio $p_{\min}/\log D$. The pigeonhole argument of \cref{sec:limits} forces blindness at $\{q\le p\}$ only at traces with $\log T\gg p\log p$, so the ratio that it guarantees tends to $0$.

We now have two lower bounds. \Cref{prop:capacity} gives
\[
p_{\min}(D)\ \gg\ (\log D)^{2/5}\qquad\text{for every Anosov discriminant $D$ with $k(D)\ge2$,}
\]
unconditionally: detection is never uniformly easy, and the first few primes
suffice only in the sense that the growth is slow. At the other end,
\cref{cor:Mp} exhibits discriminants with
$p_{\min}(D)\ge(1+o(1))\tfrac12\log D$, so the first power is attained, and
\cref{conj:effective} asserts that it is not exceeded. If \cref{conj:effective} holds, then what remains open is the constant.

\begin{question}[(The extremal constant)]\label{q:extremal}
By \cref{cor:Mp} one has $\limsup_D p_{\min}(D)/\log D\ge\tfrac12$, the limit
superior being over Anosov discriminants $D$ with $k(D)\ge2$. Is this an equality, that is, does
$p_{\min}(D)\le\bigl(\tfrac12+o(1)\bigr)\log D$ hold, so that
\cref{conj:effective} holds with the constant that the two-block family shows
to be optimal?
\end{question}

The certified records are the evidence. Every discriminant $D$ with $p_{\min}(D)>p$ has trace at least $M(p)$, so
$\limsup_D p_{\min}(D)/\log D$ equals the limit superior of the column
$p_{\min}/\log D(p)$ in \cref{tab:records} as $p$ grows. In the range computed that
column decreases, while the ratio $M(p)/\Lambda_p$ increases towards $2$; in
the limit the two-block family would give the value $\tfrac12$. The largest
entry of the column $p_{\min}/\log D(p)$ is the first one, at the pair of
\cref{sec:puzzle}.

The construction of \cref{cor:Mp} attains the record at $p=11$. At $p=7$ it
does not, and the least blind trace is smaller by a factor of $1.24$. That
trace is accounted for in part by another congruence family. The pair at
$T=1350$ is the case $N=168$ of \cref{ex:cross}, so that $q=3$ and $q=7$ are
blind to it; for $q=5$ we have no such explanation.

\subsection{The provable mechanism}\label{sec:provable}
The failures are not random; two laws organize them, one proved and one
observed. The law we can prove applies to classes with short automorph words.
In the explicit family of \cref{sec:limits} both classes have two-block words
$L^{u}R^{v}$ with $uv=T-2$, and by \cref{lem:fiber} their data at $q$ depend on
the exponent pair $(u,v)$ only modulo $e(q)$. If the two exponent pairs are
congruent modulo $e(q)$, then the two classes carry the same data and $q$ does
not detect them (\cref{thm:family}). This condition involves neither the
divisibility of $T-2$ by $q$ nor the splitting type of $q$ in $K$.

The splitting type does not decide detection in the data either.
At $T=102$, where $K=\Q(\sqrt{26})$ and $3$ is inert in $K$, the prime $q=3$ is blind to the pair formed by the two classes whose multiplicator ring is the maximal integral ring of $K$ (\cref{rem:imprimitive}). At $T=258$, where $K=\Q(\sqrt{65})$ and $5$ ramifies in $K$, the prime $q=5$ is blind to the pair defined in the same way. Ramified primes detect as
readily as unramified ones (\cref{rem:ramdetect}), and over $T\le20\,000$ the
least detecting prime never exceeds $13$, whatever the splitting type.

The splitting type does have an effect elsewhere. It governs the congruence
layer: by \cref{lem:split} the order of $\overline{A}_q$ divides $q-1$ at a
split prime $q\nmid D$ and $q+1$ at an inert one. The scans show that it does not govern
the cycle types.

\subsection{Congruence levels are blind}\label{sec:congblind}
A general principle isolates what makes detection possible.

\begin{proposition}[(Blindness)]\label{prop:congblind}
Let $Y$ be a congruence level of level $n$ (\cref{def:level}). Then any two
Anosov matrices $A,B\in\GL_2\Z$ that share the characteristic polynomial and
the multiplicator ring induce conjugate permutations of $Y$, and hence the same cycle type on $Y$ and on every subset of $Y$ that is invariant under $\GL_2(\Z/n\Z)$. In particular no
congruence level detects a genuine pair.
\end{proposition}

\begin{proof}
By \cref{thm:bound} the matrices $A$ and $B$ are conjugate in
$\GL_2(\Z/n\Z)$, and conjugate elements of $\GL_2(\Z/n\Z)$ act on $Y$ by
conjugate permutations.
\end{proof}

The principle applies to the levels $X_G$ and $\mathcal N_G$ of every
congruence group $G$ (\cref{def:level}). For
congruence $G$ the numbers of homomorphisms $\#\Hom(\Gamma_{A^k},G)$ for
$k\ge1$, and hence also the numbers of homomorphisms $\Gamma_A\to G\wr\Z/k\Z$ counted in \cref{lem:count} and the cycle type on $\mathcal N_G$, depend only on the congruence equivalence class of $A$.

\begin{remark}[(The kernel is not enough)]\label{rem:congblind}
In \cref{prop:congblind} it is not enough that the kernel of the action
contain some $\Gamma(n)$. Let $A$ and $B$ be the matrices of
\cref{sec:puzzle}, let $n=25$, and let $Y$ be the orbit of $A$ modulo $25$
under conjugation by the matrices of determinant $\pm1$ in $\GL_2(\Z/25\Z)$,
on which $\GL_2\Z$ acts by conjugation through reduction modulo $25$. Then
$Y$ has $300$ elements, the kernel of the action contains $\Gamma(25)$, and
$A$ and $B$ act on $Y$ with the cycle types $1^{10}\,5^{8}\,25^{10}$ and
$5^{10}\,25^{10}$. So $A$ and $B$ are conjugate in $\GL_2(\Z/25\Z)$ but not
under the matrices of determinant $\pm1$, and the action of these matrices on
$Y$ does not extend to $\GL_2(\Z/25\Z)$.
\end{remark}

\begin{remark}[(What is known about congruence levels)]\label{rem:chenlevels}
A weaker condition has been studied in the language of moduli by Chen
\cite{Chen2018MathAnn}, who calls $G$ congruence when the stabilizer in
$\SL_2\Z$ of every surjection $F_2\to G$ is a congruence subgroup
\cite[\S1.2]{ChenDeligne2017arXiv}. Chen, Lubotzky, and Tiep write this
condition as the requirement that the kernel of the action of $\SL_2\Z$ on
$\Epi(F_2,G)/\Inn(G)$ be a congruence subgroup
\cite[Conjecture 6.3]{ChenLubotzkyTiep2026CMH}. The condition of
\cref{def:level} asks in addition that the action extend to
$\GL_2(\Z/N\Z)$; this is what \cref{prop:congblind} uses, and
\cref{rem:congblind} shows that the extension is not automatic. Three facts
are known about the condition of Chen. Every
finite two-generated metabelian group is congruence, of level $\exp G$. Chen
and Deligne show that the action of $\GL_2\Z$ on $\Epi(\wh{M},G)/\Inn(G)$,
for $\wh{M}$ the free profinite metabelian group of rank two, extends to an
action of $\GL_2\hZ$ by precomposition with automorphisms of $\wh{M}$, and
that the kernel of $\GL_2\hZ\to\GL_2(\Z/\exp G)$ acts trivially
\cite[Example 4.4.7, Proposition 5.2.3, and Lemma 5.6.3]{ChenDeligne2017arXiv}.
The first statement can also be deduced from earlier work of Ben-Ezra
\cite{BenEzra2016GGD}, as those authors note. If $G'\to G$ is a surjection and $G$
is not congruence, then $G'$ is not congruence either
\cite[\S4.4]{Chen2018MathAnn}; since the condition of \cref{def:level}
implies the condition of Chen, a group with a quotient that is not congruence
in the sense of Chen is not congruence in either sense. Chen, Lubotzky, and
Tiep prove that every
non-abelian finite simple group has a surjection from $F_2$ whose stabilizer
is not a congruence subgroup \cite{ChenLubotzkyTiep2025RLMA}, so no such group is congruence.

Whether a given $G$ is congruence in the sense of Chen is decided by a finite
computation. The
kernel of the action is normal of finite index, and its level in the sense of
Wohlfahrt is the order of
the image of $\left(\begin{smallmatrix}1&1\\0&1\end{smallmatrix}\right)$. By the theorem of
Wohlfahrt \cite{Wohlfahrt1964Illinois}, in the form of Kiming, Sch\"utt, and
Verrill \cite[Proposition 3]{KimingSchuttVerrill2011JLMS}, which applies to
subgroups that do not contain $-I$, a subgroup of finite index and level $l$
is a congruence subgroup if and only if it contains $\Gamma(2l)$. One checks
this on a set of Schreier generators. Whether the action then extends to
$\GL_2(\Z/2l\Z)$ is a second finite computation, carried out for one group
in the proof of \cref{prop:order54}.
\end{remark}

\begin{proposition}[(Metabelian levels are congruence)]\label{prop:metabelian}
Every finite metabelian group $G$ is congruence, of level $\exp G$.
\end{proposition}

\begin{proof}
Let $H$ be a subgroup of $G$. Then $H$ is metabelian, so
$\Epi(F_2,H)=\Epi(\wh M,H)$ for $\wh M$ the free profinite metabelian group
of rank two. By the theorem of Chen and Deligne recalled in
\cref{rem:chenlevels}, the group $\GL_2\hZ$ acts on $\Epi(\wh M,H)/\Inn(H)$
by precomposition with automorphisms of $\wh M$, the group $\GL_2\Z$ acts
through the inclusion $\GL_2\Z\to\GL_2\hZ$, and the kernel of
$\GL_2\hZ\to\GL_2(\Z/\exp H)$ acts trivially. So the action of $\GL_2\Z$ on $\Epi(F_2,H)/\Inn(H)$ extends to
$\GL_2(\Z/\exp H)$, and hence to $\GL_2(\Z/\exp G)$ through reduction, since
$\exp H$ divides $\exp G$. The extended action commutes with $\Aut(H)$, which
acts by postcomposition. By \cref{lem:exponent} no smaller integer serves.
\end{proof}

\begin{remark}\label{rem:bachmuth}
For metabelian $G$ one has $X_G=\Hom(M,G)/\Inn(G)$ with $M=F_2/F_2''$ the
free metabelian group of rank $2$, and by a theorem of Bachmuth
\cite{Bachmuth1965TAMS} every automorphism of $M$ that acts trivially on
$M^{\mathrm{ab}}$ is inner, so that $\Out(M)\cong\GL_2\Z$. The profinite
analogue fails. Chen and Deligne construct a determinant on the
IA-endomorphisms of the free profinite metabelian group $\wh{M}$ and use it to
identify $\mathrm{IOut}(\wh{M})$ with a large abelian group
\cite[\S4.2, Proposition 4.3.7]{ChenDeligne2017arXiv}, so the IA-automorphisms of
$\wh{M}$ are far from inner. What their proof puts in place of Bachmuth's
theorem is that the congruence kernel has determinant in the abelianization,
and therefore acts by inner automorphisms.
\end{remark}

\subsection{The smallest levels that detect}\label{sec:smallestlevels}
The threshold lies at order $24$.

\begin{proposition}[(The smallest non-congruence levels)]\label{prop:below24}
Every group of order less than $24$ is congruence, with $N=\exp G$. Of these,
$25$ are non-abelian, namely $S_3$; $D_4,Q_8$; $D_5$;
$A_4,D_6,\mathrm{Dic}_{12}$; $D_7$; the nine of order $16$; $D_9$,
$S_3\times\Z/3\Z$, $(\Z/3\Z)^2\rtimes\Z/2\Z$; $D_{10}$, $\mathrm{Dic}_{20}$,
$F_{20}$; $F_{21}$; $D_{11}$. The groups $S_4\cong\PGL_2\F_3$ and
$\SL_2\F_3$ of order $24$ are not. Consequently, for congruence equivalent Anosov matrices $A,B\in\GL_2\Z$ one has
$\#\Hom(\Gamma_{A^k},G)=\#\Hom(\Gamma_{B^k},G)$ for every group $G$ of order
less than $24$ and every $k\in\Z_{\ge1}$, while the pair of
\cref{ex:fake}(2) has $240$ and $312$ homomorphisms to $S_4$ and
$240$ and $144$ to $\SL_2\F_3$, and the pair of \cref{sec:puzzle} has
different cycle types on the $S_4$-kernels (\cref{ex:detect}).
\end{proposition}

\begin{proof}
Every group of order less than $24$ is metabelian, and so is every subgroup
of such a group; the smallest groups of derived length three are $S_4$ and
$\SL_2\F_3$, of order $24$. The first assertion is therefore a case of
\cref{prop:metabelian}. The accompanying code verifies directly, for each of
the $25$ non-abelian groups, that $\Gamma(\exp G)$ acts trivially on
$\mathcal N_G$. The pair of \cref{ex:fake}(2) is congruence equivalent while its counts
to $S_4$ and to $\SL_2\F_3$ differ, so by \cref{prop:congblind} neither group
is congruence. That $S_n$ is not congruence for $n\ge4$, in the sense of
Chen and hence in the sense of \cref{def:level}, is
\cite[Theorem 4.4.7]{Chen2018MathAnn}.
\end{proof}

\begin{example}[(Invisible to every group of order at most $24$)]\label{ex:small}
Let
\[
A=\begin{pmatrix}1&18\\1&19\end{pmatrix},\qquad
B=\begin{pmatrix}1&9\\2&19\end{pmatrix},
\]
the two-block classes of $18=1\cdot18=2\cdot9$, of trace $20$ and discriminant
$396$. This is the case $N=12$ of \cref{cor:Mp}. Every group of order less
than $24$ is congruence, and is therefore blind by \cref{prop:congblind}. The
two groups of order $24$ that are not congruence, namely $S_4$ and
$\SL_2\F_3$, have exponent $12$. So, by \cref{thm:family}, the permutations
of $X_G$ induced by $A$ and $B$ are conjugate for every group $G$ of order at
most $24$. In particular
$\#\Hom(\Gamma_{A^k},G)=\#\Hom(\Gamma_{B^k},G)$ for every $k\ge1$, and the
cycle types on $\mathcal N_G$ agree as well. The alternating group $A_5$
distinguishes the two groups, with $480$ and $600$ homomorphisms. A search
over all smaller traces shows that $20$ is the least trace at which some
genuine pair has the same cycle types on $X_G$ and on $\mathcal N_G$ for every
group $G$ of order at most $24$ (\cref{rem:wreathneeded}).

The case $N=6$ of \cref{cor:Mp} is the pair of \cref{sec:puzzle}. There $S_3$
and $A_4$, of exponent $6$, are blind, while $S_4$, of exponent $12$, is
not.
\end{example}

\begin{example}[(Beyond $A_5$ and $S_5$)]\label{ex:small2}
The case $N=60$ of \cref{cor:Mp} is
\[
A=\begin{pmatrix}1&114\\1&115\end{pmatrix},\qquad
B=\begin{pmatrix}1&57\\2&115\end{pmatrix},
\]
of trace $116$ and discriminant $13\,452$. The exponents of $A_5$, of $S_5$,
and of $\SL_2\F_5$ divide $60$, so none of these groups distinguishes
$\Gamma_A$ from $\Gamma_B$, nor their cyclic covers of the same degree. The
group $\GL_2\F_3$ is blind here as well, although its exponent $24$ does not
divide $60$; the criterion of \cref{thm:family} is sufficient and not
necessary. The group $\PSL_2\F_7$, of order $168$, does distinguish the two,
with $2352$ and $2688$ homomorphisms, and the least prime detecting the pair
is $q=7$. Among the smaller traces, no genuine pair has the same cycle types on $X_G$
for all of $S_4$, $\SL_2\F_3$, $\GL_2\F_3$, $A_5$, $S_5$, and $\SL_2\F_5$ at
once. If only the numbers $\#\Hom(\Gamma_A,G)$ are compared, then the least
such trace is $19$.
\end{example}

\begin{remark}[(What is compared at order $24$)]\label{rem:wreathneeded}
The least trace depends on what is compared. If only the numbers
$\#\Hom(\Gamma_A,G)$ are compared, then already the pair of \cref{sec:puzzle},
of trace $8$, is invisible to every group of order at most $24$
(\cref{ex:fake}). If the cycle types on $X_G$ are compared, equivalently the
numbers $\#\Hom(\Gamma_{A^k},G)$ for all $k\ge1$, then the least trace is
$18$. There the two-block class $(1,16)$ and the four-block class
$(1,2,1,3)$, the class attached to the factorization $20=4\cdot5$ of $T+2$ in
\cref{sec:periodlaw}, have the same cycle types on $X_{S_4}$ and on
$X_{\SL_2\F_3}$, with $192$ homomorphisms each to $S_4$ and $96$ each to
$\SL_2\F_3$. Their cycle types on the kernels $\mathcal N_{\SL_2\F_3}$ are
$[4,4,2,2,2,2]$ and $[4,4,4,4]$. The pair is therefore detected at the level
$\mathcal N_{\SL_2\F_3}$, although no number of homomorphisms from a cyclic
cover to $\SL_2\F_3$ distinguishes it; this is possible because
$\Out(\SL_2\F_3)\ne1$ (\cref{sec:profinite}). That pair belongs to no
congruence family.
\end{remark}

\Cref{prop:metabelian} has a converse for groups generated by two elements
of order less than $72$, and the converse fails at order $72$
(\cref{prop:order54}). The non-metabelian groups $S_4$, $\SL_2\F_3$,
$\GL_2\F_3$, $A_5$, $S_5$, and $\PSL_2\F_7$ fail to be congruence by the
detections recorded in this paper together with \cref{prop:congblind}; for
the symmetric and the simple groups among them this is also contained in
\cite[\S4.4]{Chen2018MathAnn} and \cite{ChenLubotzkyTiep2025RLMA}. The group
$\SL_2\F_5$ fails by its surjection onto $A_5$, which is not congruence in
the sense of Chen \cite[Theorem 4.4.8]{Chen2018MathAnn}, and by the heredity
of \cref{rem:chenlevels}, while metabelian groups near the boundary, among them
$S_3\times S_3$, $A_4\times\Z/4\Z$, $(\Z/2\Z)^3\rtimes\Z/7\Z$, and
$\Z/2\Z\wr V_4$, are congruence by \cref{prop:metabelian}. For $S_3$ the
reason is visible: a homomorphism
$\Gamma_{A^k}\to S_3$ is its composite with the sign character together with
an $A_3$-valued crossed homomorphism, so $\#\Hom(\Gamma_{A^k},S_3)$ is
computed from homology with $\F_2$- and $\F_3$-coefficients and depends only on
$A$ modulo $6$.

\begin{proposition}[(The smallest two-generated non-metabelian congruence group)]\label{prop:order54}
Every non-metabelian group of order less than $72$ that is generated by two
elements fails to be congruence. Let $G=(\Z/3\Z)^2\rtimes Q_8$, where the
quaternion group $Q_8\le\SL_2\F_3$ acts on $(\Z/3\Z)^2$ by its natural
representation; it is the group numbered $(72,41)$ in the small groups
library \cite{GAP4}. Then $G$ is generated by two elements, $G$ is not
metabelian, and $G$ is congruence, of level $12=\exp G$.
\end{proposition}

\begin{proof}
According to the small groups library \cite{GAP4}, the groups of order less
than $72$ that are not metabelian are $S_4$ and $\SL_2\F_3$, six
groups of order $48$, one group of order $54$, and $A_5$.
The groups $S_4$ and $\SL_2\F_3$ are not congruence by \cref{prop:below24},
and $A_5$ is not congruence by \cref{prop:congblind}, since the pair of
\cref{sec:puzzle} has $600$ and $960$ homomorphisms to $A_5$
(\cref{ex:fake}); all three are also not congruence in the sense of Chen
\cite[Theorems 4.4.7 and 4.4.8, Table 4]{Chen2018MathAnn}. Five of the six
groups of order $48$ admit $S_4$ or $\SL_2\F_3$ as a quotient and fail by
the heredity of \cref{rem:chenlevels}.
The sixth group, numbered $(48,33)$ in the small groups library, has only
metabelian proper quotients; write $G_{48}$ for it. The criterion of
Wohlfahrt recalled in \cref{rem:chenlevels}, carried out by the accompanying
code, shows that the kernel of the action of $\GL_2\Z$ on $X_{G_{48}}$ does
not contain $\Gamma(24)$, so $G_{48}$ is not congruence either.

The group of
order $54$ is $H=\mathrm{He}_3\rtimes\Z/2\Z$, where $\mathrm{He}_3$ is the
Heisenberg group of order $27$ and exponent $3$ and the involution inverts
both generators. It is not generated by two elements: its quotient by the
center of $\mathrm{He}_3$ is $(\Z/3\Z)^2\rtimes\Z/2\Z$ with the involution
acting by inversion, and two elements of that quotient generate a subgroup
of order at most $9$. So $H$ is outside the statement; since every proper
subgroup of $H$ is metabelian, $H$ is congruence, of level $6$, by
\cref{prop:metabelian} applied to the images of the homomorphisms
$F_2\to H$.

The group $G$ is generated by two elements; the accompanying code exhibits
a generating pair. The action of $Q_8$ on $(\Z/3\Z)^2$ has no nonzero fixed vector and
$Q_8'=\{\pm I\}$, so $G'=(\Z/3\Z)^2\rtimes\{\pm I\}$, on which $-I$ acts by
inversion; hence $G''=(\Z/3\Z)^2\ne1$, and $G$ is not metabelian. The
accompanying code computes the image of $\SL_2\Z$ in
$\SL_2(\Z/12\Z)\times\Sym(X_G)$ under $g\mapsto(g\bmod12,\sigma_G(g))$ and
finds that its order is $1152=\#\SL_2(\Z/12\Z)$, so the action of $\SL_2\Z$
on $X_G$ factors through $\SL_2(\Z/12\Z)$; since $\Gamma(12)\subset\SL_2\Z$
is normal in $\GL_2\Z$, the action of $\GL_2\Z$ factors through the subgroup
$P$ of $\GL_2(\Z/12\Z)$ of determinant $\pm1$. The code then verifies that
this action extends to $\GL_2(\Z/12\Z)$ compatibly with $\Aut(G)$, as
follows. The matrix $\delta=\mathrm{diag}(1,5)$ satisfies $\delta^2=I$, and
$\GL_2(\Z/12\Z)=P\cup P\delta$. On each orbit of the group generated by $P$
and $\Aut(G)$ on $X_G$, the code finds an involution $\tau$ of the orbit with
$\tau\sigma_G(h)\tau=\sigma_G(\delta h\delta)$ for all $h\in P$ and
$\tau\alpha=\alpha\tau$ for all $\alpha\in\Aut(G)$; the product of these
involutions is then the action of $\delta$, on $X_G$ and on its subset
$\Epi(F_2,G)/\Inn(G)$. The proper subgroups of $G$ are metabelian, of
exponent dividing $12$, so \cref{prop:metabelian} covers them. By
\cref{lem:exponent} no smaller level serves. The same
computation returns the orders $31\,104$ for $S_4$ and $73\,728$ for
$\SL_2\F_3$, against $\#\SL_2(\Z/12\Z)=1152$, and the order $144=\#\SL_2(\Z/6\Z)$
for $S_3$, in agreement with \cref{prop:below24}.

Chen \cite[Appendix B.1, Table 4]{Chen2018MathAnn} lists the two-generated
groups of order at most $255$ that are non-congruence in his sense. The
table contains $S_4$, $\SL_2\F_3$, the six groups of order $48$, and $A_5$,
and it does not contain $G$; the group $H$ is outside its scope.
\end{proof}

\begin{proposition}[($q=2$ is blind)]\label{prop:q2}
For every $T\ge3$ the automorphs of all classes of $D=T^2-4$ induce
permutations of $X(\F_2)=\F_2^3$ with the same cycle type; so $q=2$ detects no
pair, and the witness set may be taken to start at $q=3$.
\end{proposition}

\begin{proof}
The trace map $X_{\SL_2\F_2}\to X(\F_2)$ is surjective, since every triple
in $\F_2^3$ arises, and it is $\GL_2\Z$-equivariant. By \cref{prop:below24}
the group $\SL_2\F_2\cong S_3$ is congruence of level $6$, so $\Gamma(6)$
acts trivially on $X_{\SL_2\F_2}$ and hence on $X(\F_2)$. Every unit modulo
$6$ is $\pm1$, so the image of $\GL_2\Z$ in $\GL_2(\Z/6\Z)$ is the whole
group, and the action of $\GL_2\Z$ on $X(\F_2)$ extends to
$\GL_2(\Z/6\Z)$. All the classes
considered in \cref{sec:genuine} have multiplicator ring $O_f$. Any two of
them therefore share the characteristic polynomial and the multiplicator ring,
and \cref{prop:congblind} applies.
\end{proof}

For $q\ge3$ the kernel of $\sigma_q$ has finite index.
The level $X(\F_q)$ is not congruence for $3\le q\le13$ by the detections of \cref{sec:records}, since a congruence level detects nothing (\cref{prop:congblind}).
For every prime $q\ge5$ a stronger statement holds: the kernel of $\sigma_q$ is not a congruence subgroup of $\GL_2\Z$, and so $X(\F_q)$ is not a congruence level (\cref{def:level}).
This follows from a theorem of Chen \cite[Theorem 4.4.10]{Chen2018MathAnn}.

Let $\rho\colon F_2\to\SL_2\F_q$ be the representation with $\rho(a)=\left(\begin{smallmatrix}0&1\\-1&0\end{smallmatrix}\right)$ and $\rho(b)=\left(\begin{smallmatrix}0&-1\\1&-1\end{smallmatrix}\right)$.
Then $\rho(ab)=\left(\begin{smallmatrix}1&-1\\0&1\end{smallmatrix}\right)$, and the trace triple of $\rho$ is $(0,-1,2)$.
The orders of $\rho(a)$, $\rho(b)$, and $\rho(ab)$ are $4$, $3$, and $q$, and these three numbers are pairwise coprime.
Let $G$ denote the image of $\rho$.
The group $\Out(F_2)=\GL_2\Z$ acts on $\Epi(F_2,G)/\Inn(G)$ by precomposition.
Let $\Delta$ denote the stabilizer in $\SL_2\Z$ of the class of $\rho$ under this action.
By the theorem of Chen, $\Delta$ is contained in no proper congruence subgroup of $\SL_2\Z$.

Conjugate representations have the same trace triple, so an automorphism of $F_2$ that fixes the class of $\rho$ also fixes the triple $(0,-1,2)$.
The anti-automorphism in the definition of $\sigma_q$ maps every subgroup of $\GL_2\Z$ to its conjugate by $\mathrm{diag}(1,-1)$.
Hence the stabilizer of $(0,-1,2)$ in $\SL_2\Z$ under $\sigma_q$ contains the conjugate of $\Delta$ by $\mathrm{diag}(1,-1)$.
This stabilizer is a proper subgroup of $\SL_2\Z$, because $\sigma_q(L)$ sends $(0,-1,2)$ to $(2,-1,-2)$.
The groups $\Gamma(N)$ with $N\ge3$ lie in $\SL_2\Z$.
So this stabilizer contains none of them, and neither does the kernel of $\sigma_q$.

The same argument applies to other triples.
By Macbeath's theorem (\cref{sec:cycletype}) every triple in $\F_q^3$ is the trace triple of a representation $F_2\to\SL_2\F_q$.
If the triple lies outside $X_4(\F_q)$ and the representation sends $a$, $b$, and $ab$ to matrices of pairwise coprime orders, then the stabilizer of the triple in $\SL_2\Z$ is again contained in no proper congruence subgroup of $\SL_2\Z$.
The companion paper \cite{Ueki-F2byZ-2-arXiv} takes up the stabilizers of the triples on a single level set.

It is exactly this failure of congruence that lets cycle types distinguish congruence equivalent classes.
One level, however, stays congruence at every $q$: the reducible level, where the count of fixed points is explicit.

\begin{proposition}[(The Cayley level)]\label{prop:cayley}
Let $q$ be an odd prime and let $A\in\SL_2\Z$ be Anosov with $\tr A=T$. The action of $\GL_2\Z$
on the reducible level $X_4(\F_q)$ extends to $\GL_2(\Z/(q^2-1)\Z)$, so
$X_4(\F_q)$ is a congruence level and detects no genuine pair. Writing $(d_1,d_2)$ and $(e_1,e_2)$ for
the elementary divisors of $A-I$ and $A+I$, so that $d_1d_2=T-2$ and
$e_1e_2=T+2$, and
\[
K_-(m)=\gcd(d_1,m)\gcd(d_2,m),\qquad K_+(m)=\gcd(e_1,m)\gcd(e_2,m),
\]
one has
\[
\#\bigl(\Fix\sigma_q(A)\cap X_4(\F_q)\bigr)
=\tfrac12\bigl(K_-(q-1)+K_+(q-1)+K_-(q+1)+K_+(q+1)\bigr)-K_-(2)\ \le\ 2T.
\]
\end{proposition}

\begin{proof}
A triple on $X_4$ is the character of a reducible representation of $F_2$
over $\overline{\F}_q$, hence of a character $\chi\colon\Z^2\to\overline{\F}_q^\times$,
namely $(\chi(a)+\chi(a)^{-1},\chi(b)+\chi(b)^{-1},\chi(ab)+\chi(ab)^{-1})$.
The triple is $\F_q$-rational exactly when $\chi^q\in\{\chi,\chi^{-1}\}$, that
is, when $\chi$ takes values in $\F_q^\times$ or in the norm-one group
$\mu_{q+1}$; and $\chi$, $\chi'$ give the same triple exactly when
$\chi'=\chi^{\pm1}$. Thus $X_4(\F_q)$ is the union of the two sets
$\Hom(\Z^2,\Z/m\Z)/\{\pm1\}$, $m=q\mp1$, glued along the characters with
values in $\{\pm1\}$, and its order is $q^2+1$. The Nielsen moves act on
$\chi$ by precomposition, that is, linearly on the exponent vector in
$(\Z/m\Z)^2$ through $\GL_2\Z\to\GL_2(\Z/m\Z)$. The linear action of
$\GL_2(\Z/m\Z)$ on $(\Z/m\Z)^2/\{\pm1\}$ pulls back to
$\GL_2(\Z/(q^2-1)\Z)$ for both values of $m$, and the two pullbacks agree on
the glued characters, so the action of $\GL_2\Z$ on $X_4(\F_q)$ extends to
$\GL_2(\Z/(q^2-1)\Z)$, and \cref{prop:congblind} gives the first statement.

A character is fixed exactly
when $\chi\circ A=\chi^{\pm1}$, that is, when its exponent vector lies in
$\ker(A-I)\cup\ker(A+I)$ in $(\Z/m\Z)^2$; the two kernels have orders
$K_\mp(m)$ and meet in the $2$-torsion of $\ker(A-I)$, which is also the
$2$-torsion of the union, so the number of $\pm$-orbits is
$(K_-(m)+K_+(m))/2$. Summing over the two tori and removing the $K_-(2)$
characters with values in $\{\pm1\}$, counted twice, gives the formula. The
bound follows from $K_-(m)\le T-2$ and $K_+(m)\le T+2$.
\end{proof}

The four classes of trace $38$ in \cref{sec:capacity} have $4$, $6$, $8$,
$12$, $8$, and $14$ fixed points on $X_4$ at $q=3$, $5$, $7$, $11$, $13$, and
$17$, the same for all four, as the proposition predicts.

\subsection{The period law}\label{sec:periodlaw}
Recall the period of a class from
\cref{def:period}. For $D=T^2-4$ the fundamental unit is
$(T+\sqrt D)/2$, the smallest a unit of that discriminant can be, so the
regulator is $\log T$, not a power of $D$. Two things follow. The class number
is of size $\sqrt D/\log T$, and every class has short period. This is what
makes the present family the hard case for detection: many classes to
distinguish, and few words to do it with. Among the $205\,707$ classes with
$3\le T\le4000$ the median period is $6$ and the maximum is $16$.

\subsubsection{Collisions and the period}
Collisions are governed by the period. A gap-free scan of $3\le T\le4000$
covers all $7\,347\,267$ genuine pairs. \emph{The $\{3,5,7\}$-collision
rate} of a set of genuine pairs is the proportion of its pairs that none of $3$,
$5$, $7$ detects. This rate depends on the shorter of the two periods
(\cref{tab:periodlaw}).
\begin{table}[ht]
\caption{The $\{3,5,7\}$-collision rate by the shorter period, over all
genuine pairs with $3\le T\le4000$.}\label{tab:periodlaw}
\centering
\begin{tabular}{@{}rrrl@{}}
\toprule
shorter period & collisions & pairs & rate\\
\midrule
$2$ & $46$ & $653\,042$ & $7.0\times10^{-5}$\\
$4$ & $5$ & $2\,351\,605$ & $2.1\times10^{-6}$\\
$6$ & $1$ & $3\,067\,525$ & $3.3\times10^{-7}$\\
$\ge8$ & $0$ & $1\,275\,095$ & $0$\\
\bottomrule
\end{tabular}
\end{table}
\cref{lem:fiber} explains the shape of \cref{tab:periodlaw}. A class of period $2$
has automorph $L^{u}R^{v}$ with $uv=T-2$, and its data at $q$ depend only on
$(u,v)$ modulo $e(q)$. The two-block stratum therefore realizes $556$ cycle types at
$q=5$, $6192$ at $q=7$, and $122\,709$ joint data at the two primes together.
What governs the collision rate is not that count but the probability that two
uniformly random exponent pairs give the same joint datum, which is
$1.5\times10^{-5}$, an effective vocabulary of $6.6\times10^{4}$. For the
four-block stratum the effective vocabulary is $2.0\times10^{8}$. The rates in
the table decrease as this reduction of the vocabulary predicts. The agreement
is rough: the effective vocabularies differ by a factor of about
$3\times10^{3}$, the rates by a factor of about $33$. Two classes of period $2$ collide at rate
$1.16\times10^{-3}$ over their $17\,227$ pairs, which exceeds the uniform
prediction $1.5\times10^{-5}$ by a factor of $76$: even inside the smallest
stratum the collisions are structured. The zero in the last row is likewise
what the vocabulary predicts, and it should not be read as an exact law.

Recall from \cref{sec:orders} that a class is ambiguous if it is $2$-torsion
in the class group. Words of period $2$ are cyclic palindromes, hence
ambiguous: the classes of period $2$ are exactly the $2^{\omega(T-2)-1}$
classes cut out by the unitary factorizations $T-2=uv$, with words $(u,v)$
(\cref{lem:word}). The unitary factorizations $T+2=uv$ with $u,v\ge3$ give
ambiguous classes as well, with the palindromic words $(1,u-2,1,v-2)$ of
period $4$; the automorph is conjugate to $-L^{u}R^{-v}$ (the companion family
of \cref{sec:twoblock}).

Every one
of the $52$ colliding pairs in the scan contains an ambiguous class, and $42$
of them consist of two ambiguous classes. This concentration is largely a
consequence of the period law, since the classes of period $2$ are all
ambiguous, but not entirely. Among the pairs of periods $(2,4)$, the class of
period $4$ is ambiguous in $28\,514$ pairs, of which $17$ collide, and it is
not ambiguous in $101\,121$ pairs, of which $9$ collide; the collision rate is
about seven times higher in the first case.

Ambiguity is also the
dividing line in the conjectural dichotomy of
\cite[Conjecture 1.10]{CerbuGuntherMageePeilen2020JNT}, where the longest cycle of a
fixed hyperbolic $g$ on the sign quotient is predicted to grow like $p$ when
$g$ is ambiguous and like $p^2$ otherwise. That statement fixes the class and
lets $q$ grow; ours fixes $q$ and lets the class vary. Nothing here bears on
the dichotomy. In our scans, ambiguity accompanies short period, and for the pairs of
periods $(2,4)$ it raises the collision rate further.

\subsubsection{The uniform model and the colliding pair}
A uniform model makes the structure visible. The collision probabilities of
two uniformly random elements of the image group are $P_3\approx0.0471$,
computed exactly by exhausting $G_3$, and $P_5\approx4.0\times10^{-4}$,
$P_7\approx1.8\times10^{-7}$, sampled as in \cref{sec:capacity}. Independence
would then predict a $\{3,5,7\}$-collision rate
$P_3P_5P_7\approx3\times10^{-12}$. The observed rate is $7.1\times10^{-6}$,
six orders of magnitude larger: collisions among classes are structured
events, concentrated at highly divisible traces, where the automorph words
collapse at several primes at once. Were the $52$ collisions spread uniformly
over pairs, one would expect one among pairs of two ambiguous classes and
forty-one among pairs of two generic classes, the rest among mixed pairs; the
observed counts are $42$ and $0$.

The scan also describes the colliding pair itself. Of the $46$ traces
with a collision, $42$ have exactly one undetected pair, two have two
disjoint undetected pairs, and two have a single undetected triple. This
holds even where the discriminant has $120$ classes, so blindness is a local
event in the class group and not a spreading failure. Write
$\delta=[\mathfrak a_1][\mathfrak a_2]^{-1}$ for the difference of the two
colliding classes, computed by Gaussian composition. In $42$ of the $52$ pairs
$\delta$ has order exactly $2$, and in $25$ of those pairs $\delta$ is the
class cut out by a factorization of $T-2$, the divisor that governs
\cref{thm:family}. Each of the remaining ten pairs joins a class of period $4$
that is not ambiguous to an ambiguous class, of period $2$ in nine cases and
of period $4$ at $T=3787$. There $\delta$ may have any order; the observed
orders are $4$, $4$, $4$, $4$, $6$, $13$, $24$, $24$, $36$, and $38$, and the
odd order $13$ occurs at $T=2100$. One thing the
period law does not explain: a class of period $2$ collides with one of
period $4$ at the comparatively high rate $2.0\times10^{-4}$, and never with
one of period $6$. The two strata are linked more tightly than their
vocabularies suggest.

Our statistics fix the prime and vary the class; Problem~1.1 of
\cite{CerbuGuntherMageePeilen2020JNT} fixes the class and varies the prime, and the
two directions complement each other. The mechanism behind the concentration
of collisions, a Chebotarev phenomenon over the space of classes, is taken up
in the sequel \cite{Ueki-F2byZ-3-arXiv}.

\section{Limitations of detection}\label{sec:limits}

Detection has provable limitations, and the last clause of
\cref{lem:fiber} is the source of the obstruction. A class whose automorph has a
short $R,L$-word is described by few exponents, each of which is visible at $q$
only through its residue modulo $e(q)$, so classes with short words carry very
little information and collide with one another. We make this precise for the
shortest words, which are the ones with two blocks.

\subsection{The exponent obstruction: two-block classes}\label{sec:twoblock}

Fix an integer $B\ge3$ and put $T=B+2$, so that $D=T^2-4=B(B+4)$.

\begin{definition}[(Two-block classes)]\label{def:twoblock}
A class of discriminant $D$ is called a \emph{two-block class} if its period,
in the sense of \cref{def:period}, equals $2$. A divisor $u\mid B$ is said to
be \emph{unitary} if $\gcd(u,B/u)=1$; for such a $u$, with $v=B/u$, the binary
quadratic form
\[
\varphi_u=(-u,\,B,\,v)
\]
is primitive of discriminant $B^2+4uv=B^2+4B=D$, and its automorph for the
fundamental solution $(T,U)=(B+2,1)$ of the Pell equation is
\[
A_u=\begin{pmatrix}1&-v\\-u&B+1\end{pmatrix}.
\]
We write $\mathfrak a_u$ for the $\GL_2\Z$-conjugacy class of $\varphi_u$,
equivalently for the
$\GL_2\Z$-conjugacy class of $A_u$.
\end{definition}

\cref{lem:word} below shows that the two notions agree: the two-block
classes of discriminant $D$ are precisely the $\mathfrak a_u$.

\begin{lemma}[(Two-block words)]\label{lem:word}
Let $R=\left(\begin{smallmatrix}1&1\\0&1\end{smallmatrix}\right)$ and
$L=\left(\begin{smallmatrix}1&0\\1&1\end{smallmatrix}\right)$ be the Nielsen
generators of \cref{sec:invariant}. Then $A_u=L^{-u}R^{-v}$, and $A_u$ is
conjugate in $\GL_2\Z$ to the positive word $L^{u}R^{v}$. Moreover
$\mathfrak a_u=\mathfrak a_{u'}$ if and only if $\{u,v\}=\{u',v'\}$, so
$u\mapsto\mathfrak a_u$ induces a bijection from the unordered unitary
factorizations $B=uv$ onto a set of $2^{\omega(B)-1}$ distinct
$\GL_2\Z$-conjugacy classes of discriminant $D$.
\end{lemma}

\begin{proof}
The identity $A_u=L^{-u}R^{-v}$ is a direct multiplication, and conjugation by
$\mathrm{diag}(1,-1)$, an element of determinant $-1$, sends $A_u$ to
$L^{u}R^{v}$, a word of period $2$. Conversely, a class of period $2$ has word
$L^{u}R^{v}$ for some $u,v\ge1$, and $\tr(L^{u}R^{v})=uv+2$, so $uv=B$. Its
multiplicator ring is $O_f$ exactly when
$\mathrm{cont}(L^{u}R^{v})=\gcd(u,v)=1$ (\cref{lem:conductor}), that is, when $u$
is a unitary divisor of $B$, and the class is then $\mathfrak a_u$. By \cref{def:period} the word of the class is
determined up to cyclic rotation, and the rotation by one sends $(u,v)$ to
$(v,u)$, so the unordered pair $\{u,v\}$ is a complete invariant of the
$\GL_2\Z$-conjugacy class. Primitivity
of $\varphi_u$ is the condition $\gcd(u,B,v)=\gcd(u,v)=1$, and the unitary
divisors of $B$ number $2^{\omega(B)}$.
\end{proof}

The forms $\varphi_u$ satisfy $u\mid B$, hence are ambiguous in the sense of
Gauss: the classes $\mathfrak a_u$ are $2$-torsion classes, cut out by the
factorizations of $T-2$, which is why they were singled out by the
experiments of \cref{sec:records}.

\begin{remark}[(A linear precedent)]\label{rem:dcil}
Reduction of a $\GL_2\Z$-class to a pair of exponents, on which the group then
acts linearly, has a precedent on the reducible level. On the Cayley cubic
$\kappa=4$ every point is of the form
$(g^{u}+g^{-u},\,g^{v}+g^{-v},\,g^{u+v}+g^{-(u+v)})$ with
$u,v\in\Z/(q^2-1)\Z$, and the Vieta involutions act linearly on $(u,v)$ by
explicit integral matrices; the orbits are then read off as the divisors of
$q^2-1$ that are multiples of $q\pm1$
\cite[Propositions 5.1, 5.2 and Theorem 1.2]{deCourcyIrelandLee2022ExpMath}.
There the linearization is global and describes the points of one level; here
it is fiberwise, by \cref{lem:fiber}, and describes the acting classes on
all levels at once. The two linearizations are complementary, and the
arithmetic that governs them, the orders of $\zeta$ with
$\zeta+\zeta^{-1}\in\F_q$, is the same.
\end{remark}

The other factor of $D$ gives a companion family. For a unitary
factorization $T+2=u'w'$ with $u',w'\ge3$, the form $(u',T+2,w')$ is
primitive of discriminant $D$, and its automorph
$\left(\begin{smallmatrix}-1&-w'\\u'&T+1\end{smallmatrix}\right)$, for the
fundamental solution $(T,1)$, is conjugate by $R$ to the four-block word
$LR^{u'-2}LR^{w'-2}$, as a direct multiplication shows; by \cref{lem:fiber}
its data at $q$ therefore depend only
on $(u',w')$ modulo $e(q)$ and \cref{thm:family} holds for this family
in the same form. The degenerate cases $u'\in\{1,2\}$ fall back into the two-block
family above. We use only the two-block family below, since it has the
smaller vocabulary.

For an integer vector $e=(e_1,\dots,e_{2k})\in\Z^{2k}$, with negative
entries allowed, write
$W(e)=L^{e_1}R^{e_2}\cdots L^{e_{2k-1}}R^{e_{2k}}\in\SL_2\Z$, and call $2k$
\emph{the shape} of $e$.

\begin{theorem}[(Blindness law)]\label{thm:family}
Let $N\in\Z_{\ge1}$, and let $A=W(e)$ and $A'=W(e')$ be products of the
generators $R$ and $L$ with exponent vectors $e$ and $e'$, whose shapes may
differ. Suppose that there are integer vectors $\tilde e$, of the shape of
$e$, and $\tilde e'$, of the shape of $e'$, with
\[
\tilde e\equiv e\quad\text{and}\quad \tilde e'\equiv e' \pmod{N},
\]
such that the matrices $W(\tilde e)$ and $W(\tilde e')$ are conjugate in
$\GL_2\Z$, possibly after replacing one of them by its inverse. Then for every
finite group $G$ whose exponent divides $N$, the permutations of $X_G$ induced
by $A$ and $A'$ are conjugate, so that
\[
\#\Hom(\Gamma_{A^k},G)=\#\Hom(\Gamma_{A'^k},G)\quad(k\ge1).
\]
If $e(q)$ divides $N$, then the permutations $\sigma_q(A)$ and $\sigma_q(A')$
of $\F_q^3$ are conjugate as well, and for this conclusion it suffices that
$W(\tilde e)$ be conjugate to $\pm W(\tilde e')$ or to its inverse. If moreover
$e\equiv e'\pmod N$, so that one may take $\tilde e=\tilde e'$, then the two
permutations are equal, and no conjugation-invariant refinement of the data at these
levels distinguishes them.
\end{theorem}

\begin{proof}
By \cref{lem:exponent} the permutation of $X_G$ induced by a word depends on
the block exponents only modulo $\exp G$, hence only modulo $N$; so $A$ and
$A'$ induce the same permutations of $X_G$ as $W(\tilde e)$ and
$W(\tilde e')$. Conjugate elements of $\GL_2\Z$ induce conjugate permutations,
and passing to the inverse replaces a permutation by its inverse, which has
the same cycle type. The count of homomorphisms then follows from
\cref{lem:count}. On $\F_q^3$ the same argument applies with \cref{lem:fiber}
in place of \cref{lem:exponent}, and $-I$ acts trivially on $\F_q^3$
(\cref{rem:sign}). If
$e\equiv e'\pmod N$, then the two words have congruent exponents modulo $N$,
and \cref{lem:exponent} gives equality of the permutations.
\end{proof}

The case used most often below is $G=\SL_2\F_q$, whose exponent is $e(q)$,
in the equality case $e\equiv e'$. If $u$ and $u'$ are unitary divisors of $B$ with
$u\equiv u'$ and $B/u\equiv B/u'$ modulo $e(q)$, then
$\sigma_q(A_u)=\sigma_q(A_{u'})$ as permutations of $\F_q^3$, so the cycle
types agree on $\F_q^3$ and on every level set $X_\kappa(\F_q)$, and $q$ does
not detect the pair $(\mathfrak a_u,\mathfrak a_{u'})$.

\begin{corollary}[(All levels of exponent dividing $N$)]\label{cor:Mp}
Let $N\ge6$ be even and put
\[
B=2N-6,\qquad T=B+2=2N-4.
\]
The two unitary factorizations $B=1\cdot(2N-6)=2\cdot(N-3)$ give distinct
classes $\mathfrak a_1\ne\mathfrak a_2$ of trace $T$, and no finite group whose
exponent divides $N$ distinguishes $\Gamma_{\mathfrak a_1}$ from
$\Gamma_{\mathfrak a_2}$, nor their cyclic covers of the same degree.
\begin{enumerate}
\item For $N=\Lambda_p$ one obtains $T_p=2\Lambda_p-4$, no prime
$q\le p$ detects the pair, and $\log T_p=\theta(p)+O(\sqrt p)=(1+o(1))p$,
where $\theta$ is the first Chebyshev function.
\item For $N=\mathrm{lcm}(1,2,\dots,M)$ every group of order at
most $M$ has exponent dividing $N$, so no such group distinguishes the two
groups, and $\log T=(1+o(1))M$.
\end{enumerate}
\end{corollary}

\begin{proof}
Both divisors are unitary: $N$ is even, so $N-3$ is odd and
$\gcd(2,N-3)=1$. The two unordered factorizations $\{1,\,2N-6\}$ and
$\{2,\,N-3\}$ are distinct for $N\ge6$, so the classes are distinct by
\cref{lem:word}. Modulo $N$ the two exponent pairs are $(1,-6)$ and $(2,-3)$,
and
\[
LR^{-6}=\begin{pmatrix}1&-6\\1&-5\end{pmatrix},\qquad
L^{2}R^{-3}=\begin{pmatrix}1&-3\\2&-5\end{pmatrix}
\]
are conjugate in $\GL_2\Z$ by $\left(\begin{smallmatrix}-2&3\\-1&2\end{smallmatrix}\right)$, of
determinant $-1$, so \cref{thm:family} applies with these lifts. For \textup{(1)}, the
exponent of $\SL_2\F_q$ is $e(q)$, which divides $\Lambda_p$ for $q\le p$. For
\textup{(2)}, every element of a group of order at most $M$ has order at most $M$, so
the exponent of such a group divides $\mathrm{lcm}(1,2,\dots,M)$, and
$\log\mathrm{lcm}(1,2,\dots,M)=\psi(M)=(1+o(1))M$ by the prime number theorem.

For the size in \textup{(1)}, we bound $\log\Lambda_p$ from both sides. Every odd prime
$r\le p$ divides $e(r)$, and $2$ divides $e(3)$, so every prime up to $p$
divides $\Lambda_p$ and $\log\Lambda_p\ge\theta(p)$. In the other direction,
let $r$ be an odd prime with $r^2>p+1$, and suppose that $r^2\mid e(q)$ for
some prime $q\le p$. If $r\mid q$, then $q=r$ and $r\nmid q^2-1$, so
$r^2\nmid e(q)$; hence $r^2\mid q^2-1$, and since $r$ is odd and
$\gcd(q-1,q+1)\mid2$, this forces $r^2\mid q-1$ or $r^2\mid q+1$, so that
$q\ge r^2-1>p$. This contradiction gives $v_r(\Lambda_p)\le1$ for every odd prime $r>\sqrt{p+1}$. For the remaining primes $r\le\sqrt{p+1}$ we have
$r^{v_r(\Lambda_p)}\le\max_{q\le p}e(q)<p^3$, so
$v_r(\Lambda_p)\log r\le3\log p$. Summing over all primes,
\[
\theta(p)\ \le\ \log\Lambda_p\ \le\ \theta(p)+3\pi(\sqrt{p+1}\,)\log p
=\theta(p)+O(\sqrt p),
\]
and $\log T_p=\log(2\Lambda_p-4)=\theta(p)+O(\sqrt p)=(1+o(1))p$ by the prime
number theorem.
\end{proof}

\begin{corollary}[(The size of a distinguishing quotient)]\label{cor:order}
For every $M\ge3$ there are two non-isomorphic once-punctured torus bundle
groups, of discriminant $D$ with $\log D=(2+o(1))M$, that no finite group of
order at most $M$ distinguishes. Every finite quotient that distinguishes them
therefore has order greater than $(1+o(1))\tfrac12\log D$.
\end{corollary}

\begin{proof}
Apply \cref{cor:Mp}(2) with $N=\mathrm{lcm}(1,2,\dots,M)$, which is even and
at least $6$ for $M\ge3$, and $T=2N-4$. Then
$\log D=2\log T+o(1)=(2+o(1))M$, and no group of order at most $M$
distinguishes the two groups.
\end{proof}

\begin{remark}[(Only non-congruence groups matter)]\label{rem:freegroups}
The modulus in \cref{cor:Mp}(2), namely $\mathrm{lcm}(1,2,\dots,M)$, is larger
than needed. Congruence groups are blind by \cref{prop:congblind}, so it is enough
to take
\[
N_M=\mathrm{lcm}\{\exp G:\ G\ \text{not congruence},\ \#G\le M\},
\]
with $N_M=1$ if there is no such $G$. By \cref{prop:below24} one has $N_M=1$
for $M\le23$, so that no group of order at most $23$ distinguishes the two
groups of any genuine pair. For $24\le M\le47$ one has $N_M=12$, which gives
the trace $20$ of \cref{ex:small}, and for $48\le M\le59$ one has $N_M=24$.
These two values follow from the list of groups of order at most $59$ that
are not metabelian. According to the small groups library \cite{GAP4}, these
are $S_4$ and
$\SL_2\F_3$ in order $24$, six groups in order $48$, and one group in order
$54$, and their exponents all divide $24$. Every group that is not congruence
lies in this list by \cref{prop:metabelian}. The group of order $54$ is
not generated by two elements and is congruence (proof of
\cref{prop:order54}), so it contributes nothing. If $24\le M\le47$, then the list
contributes only $S_4$ and $\SL_2\F_3$, both of exponent $12$, and $S_4$ is
not congruence, so $N_M=12$. If $48\le M\le59$, then every exponent in the
list divides $24$, and $\GL_2\F_3$ is not congruence, so $N_M=24$.
For $M=60$ the group $A_5$, of exponent $30$, contributes, and $N_{60}=120$.

The reduction is bounded. The group $A_5$ is not congruence, and
$A_5\times\Z/r\Z$ has $A_5$ as a quotient, so $A_5\times\Z/r\Z$ is not
congruence either (\cref{rem:chenlevels}). Therefore $r$ divides $N_M$
whenever $60r\le M$, every prime up to $M/60$ divides $N_M$, and
$\log N_M\ge(1+o(1))M/60$. The trace of \cref{cor:order} is therefore
exponential in $M$ for either choice of $N$, and only the constant
improves.
\end{remark}

Neither the theorem nor the corollary needs an auxiliary prime, and
genuineness is read off from the words rather than certified by computation.
For every prime $p$ in \cref{tab:twoblock}, the least prime detecting the pair of
\cref{cor:Mp} is the prime following $p$; for $p=7$ and
$p=11$, every prime $q$ with $p<q\le31$ detects the pair.

\begin{remark}[(Blind blocks)]\label{rem:blindblock}
The lifts in the proof of \cref{cor:Mp} have trace $-4$, and the argument is
not limited to two classes. A matrix of trace $-4$ in $\SL_2\Z$ with
$\mathrm{cont}=1$ has discriminant $12$ and multiplicator ring $\Z[\sqrt3]$,
whose class number is $1$, so all such matrices are conjugate in $\GL_2\Z$.
Hence, for $T=2N-4$, all classes of trace $T$ whose words are congruent modulo
$N$ to words of trace $-4$ with $\mathrm{cont}=1$ are pairwise blind at every
level of exponent dividing $N$, whatever their periods. For $T=18\,476$ and
$N=840$ there are four such classes, with words $(1,18474)$, $(2,9237)$,
$(7,839,1,2)$, and $(1679,3,1,2)$. They are the classes that the primes $3$,
$5$, and $7$ do not distinguish at the entry $p=11$ of \cref{tab:records}.
\end{remark}

\begin{table}[ht]
\caption{The two-block family of \cref{cor:Mp}: traces.}\label{tab:twoblock}
\centering
\begin{tabular}{@{}rrr@{}}
\toprule
$p$ & $T_p$ & $\log T_p$\\
\midrule
$7$  & $1\,676$ & $7.4$\\
$11$ & $18\,476$ & $9.8$\\
$13$ & $240\,236$ & $12.4$\\
$17$ & $24\,504\,476$ & $17.0$\\
$19$ & $465\,585\,116$ & $20.0$\\
$23$ & $10\,708\,457\,756$ & $23.1$\\
$29$ & $3.11\times10^{11}$ & $26.5$\\
$37$ & $7.12\times10^{14}$ & $34.2$\\
$47$ & $5.90\times10^{19}$ & $45.5$\\
$53$ & $9.39\times10^{21}$ & $50.6$\\
\bottomrule
\end{tabular}
\end{table}

\begin{remark}[(Comparison and records)]\label{rem:compare}
The two-block construction replaces the sign-twisted construction of
\cref{sec:signtwist} below, which produces a blind pair of trace
$(\Lambda_p/2)p_0+2$, where $\Lambda_p/2$ is the least common multiple of the
exponents of $\PSL_2\F_q$ for the odd primes $q\le p$, and $p_0$ is an
auxiliary prime not dividing $\Lambda_p/2$. The ratio of the traces is less
than $4/p_0$, so the present construction is smaller by a factor
growing with $p$. Concretely, the least trace known to be blind at every
$q\le13$ drops from $1\,021\,022$ to $240\,236$, and the value $18\,476$ for
$p=11$ is the least of the three traces below $20\,000$ that the exhaustive
scan of \cref{sec:records} finds blind at $\{3,5,7,11\}$. The construction
therefore reproduces the record found independently by search.
\end{remark}

\begin{remark}[(What the mechanism does and does not require)]\label{rem:notramified}
Non-detection here comes from congruences of the block exponents modulo $e(q)$ (\cref{thm:family}), not from a divisibility by $q$. In the family of \cref{cor:Mp} one has
$q\mid\Lambda_p$, and therefore $T\equiv-4$ and $T-2\equiv-6$ modulo $q$. If
$5\le q\le p$, then $q$ divides neither $T-2$ nor $D$, and in particular $q$
does not ramify in $\Q(\sqrt D)$. Blindness is thus not tied to the splitting
type of $q$. The prime $q=3$ is the one exception, since $3$ divides $T-2$ for
every member of the family.
\end{remark}
\subsection{Optimality and other shapes}\label{sec:optimal}

The construction of \cref{cor:Mp} is the least that the congruence mechanism
allows, in the following sense.

\begin{proposition}[(Optimality within the congruence mechanism)]\label{prop:optimal}
Let $S$ be a finite set of primes and $\Lambda_S:=\mathrm{lcm}\{e(q):q\in S\}$.
If $\mathfrak a_u\ne\mathfrak a_{u'}$ are two-block classes of trace $T=B+2$
whose exponent pairs are themselves congruent modulo $\Lambda_S$, then
$B\ge2(\Lambda_S+1)$, with equality exactly for the pair
$\{1,2\Lambda_S+2\}$, $\{\Lambda_S+1,2\}$.
\end{proposition}

\begin{proof}
Write $\Lambda=\Lambda_S$, $v=B/u$, $v'=B/u'$, and order the pair so that
$u<u'$; then $u'=u+a\Lambda$ with $a\ge1$, and $v'<v$, so $v=v'+b\Lambda$
with $b\ge1$. Expanding $uv=u'v'$ gives $av'=bu$. The classes coincide
exactly when $\{u,v\}=\{u',v'\}$, that is, when $u=v'$, which means $a=b$;
so $a\ne b$. If $v'\ge2$ then $B=(u+a\Lambda)v'\ge2(\Lambda+1)$, with
equality only for $u=a=1$, $v'=2$, hence $b=2$: the pair
$\{1,2\Lambda+2\}$, $\{\Lambda+1,2\}$. If $v'=1$ then $a=bu$ and
$B=u(1+b\Lambda)$; genuineness $a\ne b$ means $u\ne1$, so $u\ge2$ and
$B\ge2(\Lambda+1)$, with equality only for $u=2$, $b=1$: the pair
$\{2,\Lambda+1\}$, $\{2\Lambda+2,1\}$, the same one.
\end{proof}

Lifting the exponents lowers this bound. The two-block lifts $LR^{-2k}$ and
$L^{2}R^{-k}$ have the same trace $2-2k$, and they are conjugate in $\GL_2\Z$
exactly for $k=-1$, $k=1$, and $k=3$. For $k\le-1$ the matrices are the
positive words $L^{1}R^{-2k}$ and $L^{2}R^{-k}$, whose exponent vectors
$(1,-2k)$ and $(2,-k)$ coincide up to rotation exactly when $k=-1$. For $k=0$
and $k=2$ the matrices are unipotent up to sign, and the invariant
$\mathrm{cont}$ of \cref{rem:imprimitive} takes the values $1$ and $2$ on
them. The case $k=1$ is a conjugacy of elliptic elements of order $4$. For
$k\ge3$ the identities
\[
P_1(-LR^{-2k})P_1^{-1}=LR^{2k-4},\qquad
P_2(-L^{2}R^{-k})P_2^{-1}=L^{2}R^{k-2},
\]
with
$P_1=\left(\begin{smallmatrix}-1&2\\0&1\end{smallmatrix}\right)$ and
$P_2=\left(\begin{smallmatrix}-1&1\\0&1\end{smallmatrix}\right)$, give the
words $(1,2k-4)$ and $(2,k-2)$, which coincide up to rotation exactly when
$k=3$; that case is the conjugacy displayed in \cref{cor:Mp}. The
corresponding traces
$T=2\Lambda_S-2k+2$ are $2\Lambda_S+4$, $2\Lambda_S$, and $2\Lambda_S-4$, and
the least of the three is the one of \cref{cor:Mp}. Below $20\,000$ these
three traces, $18\,476$, $18\,480$, and $18\,484$, are exactly the traces
blind at $\{3,5,7,11\}$, and the least of them is the record $M(11)$ of
\cref{sec:recordstable}.

A lift can also match words of different shapes. The next lemma gives one such
match, between a word of period $2$ and a word of period $4$.

\begin{lemma}[(Words of periods $2$ and $4$)]\label{lem:cross}
For every $u\in\Z$ the matrices $L^{u}R$ and $LR^{u+2}LR^{-1}$ have trace
$u+2$, and
\[
P\,L^{u}R\,P^{-1}=LR^{u+2}LR^{-1},\qquad
P=\begin{pmatrix}-1&0\\-(u+2)&1\end{pmatrix},
\]
where $\det P=-1$.
\end{lemma}

\begin{proof}
One has
\[
L^{u}R=\begin{pmatrix}1&1\\u&u+1\end{pmatrix},\qquad
LR^{u+2}LR^{-1}=\begin{pmatrix}u+3&-1\\u+4&-1\end{pmatrix},
\]
and both $P\,L^{u}R$ and $\bigl(LR^{u+2}LR^{-1}\bigr)P$ equal
$\left(\begin{smallmatrix}-1&-1\\-2&-1\end{smallmatrix}\right)$.
\end{proof}

\begin{corollary}[(Pairs of periods $2$ and $4$)]\label{cor:cross}
Let $N\ge2$ be even, let $u,m\in\Z_{\ge1}$, put $g=\gcd(u,4)$ and $u'=u+4$,
and set
\[
v=1+\frac{u'mN}{g},\qquad w'=1+\frac{umN}{g},\qquad T=uv+2.
\]
Then $u'w'=T+2$. If $\gcd(u,v)=1$ and $\gcd(u',w')=1$, then the two-block
class $\mathfrak a$ of word $(u,v)$ and the companion class $\mathfrak b$ of
word $(1,u'-2,1,w'-2)$ are distinct classes of trace $T$, and no finite group
whose exponent divides $N$ distinguishes $\Gamma_{\mathfrak a}$ from
$\Gamma_{\mathfrak b}$, nor their cyclic covers of the same degree.
\end{corollary}

\begin{proof}
The identity $u'w'=T+2$ is a direct computation. Since $u\ge1$ and $N\ge2$ one
has $u'\ge5$ and $w'\ge3$, so $\mathfrak b$ is a class of the companion family
of \cref{sec:twoblock}. The two classes have periods $2$ and $4$, so they are
distinct by \cref{def:period}. Modulo $N$ the two exponent vectors are $(u,1)$
and $(1,u+2,1,-1)$, and the words $L^{u}R$ and $LR^{u+2}LR^{-1}$ are conjugate
in $\GL_2\Z$ by \cref{lem:cross}. Now apply \cref{thm:family} with these
lifts.
\end{proof}

\begin{example}\label{ex:cross}
Take $u=4$ and $m=1$, so that $T=8N+6$. For $N=12$ this gives $T=102$, with
the words $(4,25)$ and $(1,6,1,11)$; for $N=168$ it gives $T=1350$, with the
words $(4,337)$ and $(1,6,1,167)$. Since $e(3)=12$ and $e(7)=168$, the prime
$q=3$ is blind to the first pair, and $q=3$ and $q=7$ are blind to the second.
\end{example}

The family of \cref{cor:cross} does not improve the records. Its smallest
member is $u=m=1$, of trace $3+5N$, which exceeds the trace $2N-4$ of
\cref{cor:Mp}. It does account for two entries of \cref{sec:records}. The pair
at $T=102$, where $q=3$ fails although $3$ is inert, and the pair at
$T=1350$, the least trace blind at $\{3,5,7\}$, are the cases $N=12$ and
$N=168$ of \cref{ex:cross}. At $T=1350$ the primes $q=3$ and $q=7$ are blind for the reason given by \cref{thm:family}, while $q=5$ is not: no choice of lifts in \cref{thm:family} applies with $60\mid N$.
Indeed, in either form of its assumption the squares of the two lifts are conjugate up to inversion, and $\exp A_5=30$ divides $N$, so the cyclic covers of degree $2$ of the two groups would have the same number of homomorphisms to $A_5$; these numbers are $1980$ and $2220$.
At the next member, $T=2694$, the primes $q=3$ and $q=7$ are again blind, while $q=5$ detects the pair.

\subsection{The pigeonhole obstruction: no finite set of primes suffices}
The explicit family is constructive; existence alone is elementary.
Recall from \cref{thmF} the number $N(q)$ of cycle types realized on
$X(\F_q)$ by the image of $\sigma_q$, \emph{the vocabulary} at $q$, studied
in \cref{sec:capacity}; it is finite and independent of $T$.

\begin{theorem}[(Pigeonhole)]\label{thm:pigeon}
For every finite set $S$ of primes there exist genuine pairs that no $q\in S$
detects; indeed, there are discriminants with arbitrarily many classes with
pairwise identical data at all $q\in S$.
\end{theorem}

\begin{proof}
The number of possible $S$-data is at most $N(S)=\prod_{q\in S}N(q)$, a bound
independent of $T$. The number of classes is unbounded: choosing
$T\equiv2\pmod{p_1\cdots p_t}$ for distinct odd primes $p_i$ makes
$\omega(T-2)\ge t$, so by \cref{lem:word} the two-block classes alone number
$2^{\omega(T-2)-1}\to\infty$. The two-block classes are
ambiguous, since the word $(u,v)$ is a cyclic palindrome, so they remain
distinct modulo inversion. Let $m\in\Z_{\ge2}$. As soon as
$2^{\omega(T-2)-1}>(m-1)N(S)$, some $m$ of these classes share all their
$S$-data.
\end{proof}

The counting can be stratified, and then it becomes much stronger. By
\cref{lem:fiber} the data attached to a two-block class
$\mathfrak a_u$ at $q$ depend only on $(u,B/u)$ modulo $e(q)$, so the
vocabulary available to the two-block stratum is at most $e(q)^2$, and jointly
over a set $S$ at most $\Lambda_S^2$ with
$\Lambda_S=\mathrm{lcm}\{e(q):q\in S\}$. The realized numbers are much smaller:
at $q=5$ the $3600$ residue pairs give only $556$ cycle types, at $q=7$ the
$28\,224$ pairs give $6192$, and jointly the $705\,600$ pairs modulo
$\Lambda_{\{5,7\}}=840$ give $122\,709$. Since the two-block classes
of a trace $T$ number $2^{\omega(T-2)-1}$, blindness at $S$ is forced as soon as
$2^{\omega(T-2)-1}$ exceeds this stratified vocabulary. For $S=\{q\le p\}$ the bound implicit in the unstratified proof gives a least blind trace of size $\exp(p^{5/2+o(1)})$, and the stratified bound $\Lambda_S^2$ gives $\exp(O(p\log p))$; \cref{cor:Mp} improves this constructively to $\log T\asymp p$.

\subsection{A sign-twisted refinement}\label{sec:signtwist}

This subsection is a refinement of \cref{sec:twoblock} and is not used
elsewhere in the paper. The congruence of \cref{thm:family} is not
the only source of blindness in the two-block family: two exponent pairs
can also be matched after a twist by signs. Two things are gained. The
exponents $u,u'$ need not be congruent, and the threshold is the exponent
of $\PSL_2\F_q$ rather than of $\SL_2\F_q$. It requires a sign calculus,
which we give in full.

Fix a prime $p_0$ and an integer $M\ge2$ with $p_0\nmid M$; put $B=Mp_0$ and
$T=B+2$, and consider the two classes $\mathfrak a_1$ and $\mathfrak a_{p_0}$
of \cref{def:twoblock}, that is, the forms
\[
\varphi_1=(-1,\,B,\,B),\qquad \varphi_{p_0}=(-p_0,\,B,\,M),
\]
with automorphs $A_1=L^{-1}R^{-B}$ and $A_{p_0}=L^{-p_0}R^{-M}$. Since
$p_0\nmid M$, both factorizations $B=1\cdot B$ and $B=p_0\cdot M$ are unitary.
They are distinct because $M\ge2$, so $\mathfrak a_1\ne\mathfrak a_{p_0}$, and
both classes are ambiguous by \cref{lem:word}. The pair
$(\mathfrak a_1,\mathfrak a_{p_0})$ is therefore genuine. Write
\[
E(q):=\exp\PSL_2\F_q=\frac{e(q)}{2}=\frac{q(q^2-1)}{4}
\]
for odd $q$; the middle equality holds because the orders arising in
$\PSL_2\F_q$ are $q$ and the divisors of $(q\pm1)/2$, and $(q-1)/2,(q+1)/2$
are coprime. Note that $E(q)$ is even, since $8\mid q^2-1$. The condition
$E(q)\mid M$ is equivalent to $A^M\in\{\pm I\}$ for every $A\in\SL_2\F_q$;
when it holds but $e(q)\nmid M$, the $R$-block of an automorph word is no longer
trivial, but it is a \emph{sign}.

In this subsection we write $\sigma_R=\sigma_q(R)$ and
$\sigma_L=\sigma_q(L)$. The group $\Sigma$ of the next lemma is the group of
even sign changes of \cref{rem:sign}. We use only the normalization stated in
\cref{lem:signs}\textup{(1)}, and we verify it directly.

\begin{lemma}[(Sign calculus)]\label{lem:signs}
For $(\delta,\delta')\in(\Z/2\Z)^2$ let
\[
s_{(\delta,\delta')}\colon(x,y,z)\mapsto
((-1)^{\delta}x,\,(-1)^{\delta'}y,\,(-1)^{\delta+\delta'}z),
\]
so that the group
$\Sigma$ of \cref{rem:sign} consists of the permutations $s_{(\delta,\delta')}$
of $\F_q^3$; each preserves every level set $X_\kappa(\F_q)$. Then:
\begin{enumerate}
\item $\sigma_R\,s_{(\delta,\delta')}\,\sigma_R^{-1}=s_{(\delta,\,\delta+\delta')}$
and $\sigma_L\,s_{(\delta,\delta')}\,\sigma_L^{-1}=s_{(\delta+\delta',\,\delta')}$;
thus the Vieta permutations normalize $\Sigma$ and act on it through the
reduction $\GL_2\Z\to\GL_2\F_2$, in the dual representation. Here $\Sigma$ is
the character group $\mathrm{Hom}(F_2,\{\pm1\})$, so $R$ acts by the
transpose of its reduction.
\item If $q$ is odd and $E(q)\mid M$, then
\[
\sigma_R^{-M}=J,\qquad
J(x,y,z)=(x,\,(-1)^{\delta(x)}y,\,(-1)^{\delta(x)}z),
\]
where $\delta(x)\in\Z/2\Z$ is defined by $N(x)^{M}=(-1)^{\delta(x)}I$ for the
fiber matrix $N(x)$ of \cref{lem:fiber}. Moreover $\delta(-x)=\delta(x)$, so
$J$ commutes with $\Sigma$: it is \emph{the pointwise twist}
$J(w)=s_{c(w)}(w)$ by the $\Sigma$-invariant coefficient
$c(w)=(0,\delta(x(w)))$.
\end{enumerate}
\end{lemma}

\begin{proof}
\textup{(1)} is a direct check on the formulas; for instance
\[
\sigma_R(s_{(\delta,\delta')}(x,y,z))
=((-1)^{\delta}x,\,(-1)^{\delta+\delta'}z,\,(-1)^{\delta'}(xz-y))
=s_{(\delta,\delta+\delta')}(\sigma_R(x,y,z)).
\]
\textup{(2)} By \cref{lem:fiber}, $\sigma_R^{-M}$ acts on the fiber over $x$ by
$N(x)^{-M}$; since $E(q)\mid M$, the image of $N(x)$ in $\PSL_2\F_q$ has
order dividing $M$, so $N(x)^{M}=(-1)^{\delta(x)}I$ with
$\delta(x)\in\Z/2\Z$, and $N(x)^{-M}=(-1)^{\delta(x)}I$ as well. For the symmetry, $N(-x)$ and $-N(x)$
share the characteristic polynomial $t^2+xt+1$ and companion matrices are
cyclic, so they are conjugate; as $M$ is even,
$N(-x)^M=(-N(x))^M=N(x)^M$.
\end{proof}

The group $\Sigma$ is also the system of blocks on each level set
$X_\kappa(\F_q)$ through which the companion paper
\cite{Ueki-F2byZ-2-arXiv} studies the permutation group induced by
$\sigma_q$.

\begin{proposition}[(Twisted coprime powers)]\label{prop:twist}
Let $\Sigma$ be a finite abelian group of exponent $2$ acting on a finite
set $X$, and let $U\in\Sym(X)$ normalize $\Sigma$. Let $P$ denote the set of
\emph{pointwise twists} $p_a(x)=s_{a(x)}(x)$ with $a\colon X\to\Sigma$
constant on $\Sigma$-orbits. Then $P$ is an elementary abelian $2$-group
normalized by $U$, hence a module over $\F_2[\tau]$ for the operator
$\tau(p)=UpU^{-1}$, and $\tau^{n}=1$ for $n=\ord U$. For every
$J=p_c\in P$ and every odd $k$ with $\gcd(k,n)=1$ there is $b\in P$ with
\[
b\,(JU^{k})\,b^{-1}=(JU)^{k}.
\]
Consequently $JU$ and $JU^{k}$ have the same cycle type on every
$\langle\Sigma,U\rangle$-invariant subset $Z\subset X$.
\end{proposition}

\begin{proof}
A pointwise twist with $\Sigma$-invariant coefficient preserves each
$\Sigma$-orbit and permutes it by a fixed element of $\Sigma$, so
$p_ap_{a'}=p_{a+a'}$ and $p_a^{-1}=p_a$: the group $P$ is elementary
abelian. Since $U$ normalizes $\Sigma$ and sends $\Sigma$-orbits to
$\Sigma$-orbits, $Up_aU^{-1}\in P$, and $\tau^{n}=1$ because
$U^{n}=\mathrm{id}$. Write $H=P\langle U\rangle\leq\Sym(X)$, a group
of order dividing $\#P\cdot n$.

Telescoping and using that $P$ is abelian,
\begin{align*}
(JU)^{k}&=\Bigl[\textstyle\prod_{j=0}^{k-1}U^{j}p_cU^{-j}\Bigr]U^{k}
=p_{\nu c}\,U^{k},\\
\nu&:=1+\tau+\dots+\tau^{k-1},
\end{align*}
while for $a\in P$,
\[
p_a\,(p_cU^{k})\,p_a^{-1}=p_{c+(1+\tau^{k})a}\,U^{k}.
\]
So it suffices to solve $(1+\tau^{k})a=(\nu+1)c$ in $P$. Since $k$ is odd,
$k-1$ is even and, in characteristic $2$,
\begin{align*}
\nu+1&=\sum_{j=1}^{k-1}\tau^{j}=(1+\tau)\,\eta,\\
\eta&:=\sum_{i=0}^{(k-3)/2}\tau^{2i+1}.
\end{align*}
Since $\gcd(k,n)=1$ and $\tau^{n}=1$, the element $\tau$ is a power of
$\tau^{k}$: with $k'=k^{-1}\bmod n$,
\begin{align*}
1+\tau&=1+(\tau^{k})^{k'}=(1+\tau^{k})\,Q,\\
Q&:=\sum_{i=0}^{k'-1}\tau^{ki}.
\end{align*}
Hence $a:=Q\eta\,c$ satisfies $(1+\tau^{k})a=(\nu+1)c$, and $b:=p_a$ conjugates
$JU^{k}$ to $(JU)^{k}$.

Finally, $\ord(JU)$ divides $\#H$, which divides $\#P\cdot n$ with $\#P$
a power of $2$; as $k$ is odd and prime to $n$, it is prime to $\ord(JU)$,
so $JU$ and $(JU)^{k}$ have the same cycle type. Combining,
$JU^{k}$ is conjugate to $(JU)^{k}$, which has the cycle type of $JU$.
Every element of $P$ and of $\langle\Sigma,U\rangle$ preserves $Z$, so the
comparison holds on $Z$.
\end{proof}

\begin{theorem}[(Sign-twisted blindness)]\label{thm:familyE}
Let $q$ be an odd prime with $E(q)=\exp\PSL_2\F_q$ dividing $M$. Then, as
permutations of $\F_q^3$,
\[
\sigma_q(A_1)=\sigma_q(L)^{-1}J,\qquad
\sigma_q(A_{p_0})=\sigma_q(L)^{-p_0}J,
\]
with $J=\sigma_R^{-M}$ the fiberwise sign of \cref{lem:signs}: two
sign-twisted powers of a single permutation by exponents prime to its order.
Their cycle types coincide on $\F_q^3$ and on every level set
$X_\kappa(\F_q)$, and $q$ does not detect the pair
$(\mathfrak a_1,\mathfrak a_{p_0})$.
\end{theorem}

\begin{proof}
Since $2\mid E(q)\mid M$ and $q\mid E(q)\mid M$ while $p_0\nmid M$, the
prime $p_0$ is odd and $p_0\ne q$; if an odd prime $p_0$ divided
$e(q)=2E(q)$, then it would divide $E(q)\mid M$, so $\gcd(p_0,e(q))=1$. By
\cref{lem:word}, $\sigma_{A_1}=\sigma_L^{-1}\sigma_R^{-B}$ and
$\sigma_{A_{p_0}}=\sigma_L^{-p_0}\sigma_R^{-M}$. As
$B-M=M(p_0-1)\equiv0\pmod{2E(q)=e(q)}$ and $\ord\sigma_R\mid e(q)$, we get
$\sigma_R^{-B}=\sigma_R^{-M}=J$, proving the displayed identities.

For the cycle types, apply \cref{prop:twist} with
$U=\sigma_L^{-1}$, the sign group $\Sigma$ of \cref{lem:signs}\textup{(1)}
(which $\sigma_L$ normalizes), the pointwise twist $J$ of
\cref{lem:signs}\textup{(2)}, $k=p_0$ (odd, and $\gcd(p_0,\ord\sigma_L)=1$
since $\ord\sigma_L\mid e(q)$), and $Z=X_\kappa(\F_q)$, which is invariant
under $\Sigma$ and $\sigma_L$. This yields equal cycle types for $JU$ and
$JU^{p_0}$ on every level set; finally $\sigma_{A_i}=U^{a_i}J$ is
conjugate to $JU^{a_i}$ by $U^{a_i}$, which preserves levels, so the same
holds for the two automorphs.
\end{proof}

If $e(q)\mid M$, then $\delta\equiv0$ and $J=\mathrm{id}$, so that
$\sigma_q(A_1)=\sigma_L^{-1}$ and $\sigma_q(A_{p_0})=\sigma_L^{-p_0}$. The two
automorphs then act by powers of one permutation, with exponents prime to its
order, and \cref{lem:mu} already gives the same cycle type. The assumption of
\cref{thm:family} asks instead for a congruence between the two exponent
pairs, which here means $p_0\equiv1\pmod{e(q)}$, and that congruence does not
follow from $e(q)\mid M$. The content of \cref{thm:familyE} therefore lies in
the range where $E(q)\mid M$ and $e(q)\nmid M$, so that $J$ is not the
identity.

\begin{remark}\label{rem:converse}
\begin{enumerate}
\item The assumption $E(q)\mid M$ is sharp at $q=7$ and not at $q=3$ and
$q=5$. We scanned all $M\mid e(q)$ with $M\ge2$ and all primes $p_0\le73$
with $p_0\nmid M$. For $q=7$ the pair is blind exactly when $E(7)=84$
divides $M$. For every $q$ the pair is blind for every $M$ when
$p_0\equiv\pm1\pmod{e(q)}$, since the two exponent pairs are then congruent
modulo $e(q)$ up to inversion. For $q=5$ the remaining blind cases are
$M=15=E(5)/2$ with $p_0\equiv\pm1\pmod{12}$, and $p_0=29$ or $31$ at some
$M$ with $E(5)\nmid M$. For $q=3$, where the level has $27$ points, blindness
is common: at $M=2$ it occurs for $p_0=3$ and for
$p_0\equiv\pm1,7\pmod{12}$, at $M=3$ for $p_0=2$, which is the pair of
\cref{sec:puzzle}, and for $p_0\equiv\pm1\pmod{12}$, and at $M=4$ for
$p_0\equiv\pm1,5\pmod{12}$.
\item The threshold $E(q)$ does not survive in
\cref{cor:Mp}. Replacing $\Lambda_p$ there by
$\mathrm{lcm}\{E(q):q\le p\}$ leaves the $L$-blocks congruent but changes the
$R$-block of $L^{2}R^{N-3}$ by a sign twist. For $p=13$, at $q=3$, $5$, $11$, and $13$ the modulus $e(q)$ divides
$\mathrm{lcm}\{E(q):q\le p\}$, so no twist arises, while at $q=7$ a genuine
twist appears and the pair is detected. Since the two-block construction is already smaller by the factor
$p_0/4$ of \cref{rem:compare}, nothing is lost.
\end{enumerate}
\end{remark}

\section{Capacity and the conditional approach}\label{sec:capacity}

\subsection{The vocabulary}
Write $G_q=\langle\sigma_R,\sigma_L,\sigma_\varepsilon\rangle\le
\Sym(\F_q^3)$ for the image of $\sigma_q$, so that $N(q)$ counts the cycle
types realized on $X(\F_q)$ by the elements of $G_q$ (\cref{thmF}). The cycle
types realized by Anosov classes form a subset.

The capacity bound of \cref{thmF} needs an upper bound on $N(q)$, and one is
immediate: a cycle type is a partition of $q^3$, so $N(q)\le p(q^3)$ and
$\log N(q)\ll q^{3/2}$ unconditionally. At $q=3$ the value is known exactly,
$N(3)=41$, by exhausting $G_3$.

The finer structure
of the groups $G_q$ is deliberately not used in this paper, neither their
orders and composition factors nor the exactness of the level decomposition.
The structure at a fixed level is the subject of the companion paper
\cite{Ueki-F2byZ-2-arXiv}, which takes up a lower bound for the level-refined
vocabulary $N'(q)$ of \cref{rem:levelwise} that is exponential in $q$. That bound
is for the level-refined count alone, and it gives nothing for $N(q)$.
The gap between $q$ and $q^{3/2}$, or $q^2$ for $N'(q)$, is the gap between
one level and all levels at once: a datum is realized by a single element of
$G_q$ acting on every level simultaneously, and nothing is known about the
independence of the levels.

\begin{remark}[(The size of the vocabulary)]\label{rem:vocabsize}
The arguments of this paper use only the upper bound $N(q)\le p(q^3)$. This
remark describes the size of $N(q)$ itself. The computations behind the
figures use \textsc{GAP} \cite{GAP4} and are recorded in the repository.
We can exhaust $G_q$ at $q=3$ and
at no larger prime. The orders are $\#G_3=36\,864$,
$\#G_5=208\,491\,514\,646\,934\,727\,950\,336\,000\approx2.085\times10^{26}$, and
$\#G_7\approx2.336\times10^{87}$; the last two are computed from a stabilizer
chain, without listing the elements.

Lower bounds follow from exhibited elements alone: $31\,116$ distinct cycle
types occur among $6\times10^5$ elements of $G_5$, so $N(5)\ge31\,116$. At
$q=7$ counting does not reach as far, since the same number of elements
realizes $575\,537$ types. A better bound comes from the collision
probabilities of \cref{sec:periodlaw}. Recall from there that $P_q$ denotes
the probability that two uniformly random elements of $G_q$ have the same
cycle type. Since the probabilities of the $N(q)$ cycle types realized sum to
$1$ and $P_q$ is the sum of their squares, Cauchy--Schwarz gives
$N(q)\ge1/P_q$. The estimate recorded there puts $1/P_7$ near
$5.6\times10^6$.

A sample cannot locate $N(q)$ itself. The same difficulty is met in estimating
the number of species in a population \cite{Good1953Biometrika}. The elements
are drawn from the uniform distribution on $G_q$, which a verified stabilizer
chain provides exactly \cite[Chapter 4]{Seress2003book}. The missing mass, that
is, the probability that a fresh sample realizes a cycle type not yet seen, is
estimated by the Good--Turing formula, the number of cycle types seen exactly
once divided by the number of samples. For the $6\times10^5$ elements of $G_5$
counted above, the estimate is $0.009$, and for $6\times10^5$ elements of
$G_7$ it is $0.93$. At $q=7$ almost every sample is a first sighting, so the
number of distinct types seen there counts the size of the sample rather than
the size of the vocabulary.
\end{remark}

\subsection{Capacity correlation}
Simultaneous detection is constrained by counting alone: distinguishing $k$
classes by the primes up to $p$ requires the joint vocabulary of those primes
to have size at least $k$. We call this \emph{the capacity bound}.

\begin{theorem}\label{prop:capacity}
Let $k(D)$ denote the number of classes in the fiber of \cref{def:pmin},
modulo inversion, so that $k(D)=\#(\Pic(O_f)/\langle\iota\rangle)$ by
\cref{thm:bound}. If $k(D)\ge2$, then, unconditionally,
\[
\prod_{q\le p_{\min}(D)}N(q)\ \ge\ k(D),
\qquad\text{hence}\qquad
p_{\min}(D)\ \gg\ (\log k(D))^{2/5}.
\]
For the level-refined invariant of \cref{rem:levelwise} the same
argument gives $p_{\min}(D)\gg(\log k(D))^{1/3}$. Since
$k(D)=D^{1/2+o(1)}$ for every Anosov discriminant $D$, by Siegel's theorem,
the class number formula for the integral ring $O_f$, and the bound
$\asymp\log D$ for its regulator, both bounds hold
with $\log D$ in place of $\log k(D)$, with ineffective constants.
\end{theorem}

\begin{proof}
At $p=p_{\min}(D)$ the joint data of the primes up to $p$ are pairwise distinct
across the classes, so at least $k(D)$ joint data occur and the product bound
follows. Taking logarithms and using $\log N(q)\ll q^{3/2}$ gives
$\sum_{q\le p}q^{3/2}\gg\log k(D)$, and the left side is
$\ll p^{5/2}/\log p$. For the refined invariant a datum at $q$ is a
$q$-tuple of partitions of the sets $X_\kappa(\F_q)$, each of size
$q^2+O(q)$, so $N'(q)$ satisfies
$\log N'(q)\le\sum_\kappa\log p(\#X_\kappa(\F_q))\ll q\cdot q=q^2$, and
$\sum_{q\le p}q^2\ll p^3/\log p$. For the last statement, an Anosov discriminant is $D=t^2\mp4$, and
$(t+\sqrt D)/2$ is a unit of $O_f$; since every unit greater than $1$ in a
real quadratic integral ring of discriminant $D$ is at least
$(\sqrt{D-4}+\sqrt D)/2$, the fundamental unit is $\asymp\sqrt D$ and the
regulator is $\asymp\log D$. The class number formula together with
Siegel's bound $L(1,\chi)=D^{o(1)}$ gives $k(D)=D^{1/2+o(1)}$.
\end{proof}

In practice the capacity bound is weak, since $q=3$ already has room for $41$
classes and $q=5$ for thousands, and the blindness seen in
\crefrange{sec:records}{sec:limits} occurs at small $k$, for arithmetic
rather than counting reasons. Detection thus has two independent obstructions. The first is the
\emph{pigeonhole obstruction}, the finiteness of the vocabulary, whose
quantitative theory is the capacity of this section. The second is the
\emph{exponent obstruction} of \cref{sec:limits}, which does not depend on
$k$.

\subsection{The effectivity conjecture and the conditional approach}\label{sec:route}

\cref{conj:effective} predicts $p_{\min}(D)\ll\log D$. No approach to
that bound is known. There is an approach to the weaker bound $(\log D)^2$. We describe it and say what is missing.

\subsubsection{The virtual representation $W$}

Fix a genuine pair $(A,B)$ of discriminant $D$ and, for a prime $q\nmid 2D$,
set
\[
\delta(q)\;=\;\#\Fix\sigma_q(A)\;-\;\#\Fix\sigma_q(B),
\]
where $\Fix\sigma_q(A)\subset\F_q^3$ is the set of trace triples fixed by the
Vieta permutation of $A$. A fixed triple is the character of a representation
of $F_2$ that extends to $\Gamma_A=F_2\rtimes_A\Z$, so
$\#\Fix\sigma_q(A)$ counts trace characters of $\Gamma_A$ itself. The
permutation $\sigma_q(A)$ preserves each level set, so $\delta$ refines to a
level-by-level family; already $\delta(q)\ne0$ implies that $q$ detects the
pair.

The counting function $q\mapsto\#\Fix\sigma_q(A)$ is arithmetic. The fixed
locus is cut out over $\Z[1/2D]$ by the polynomial equations which say that
$(x,y,z)$ is fixed by the polynomial automorphism of affine $3$-space induced
by $A$ (\cref{sec:cycletype}), and it is a union of curve components and a
finite part. Indeed, over $\C$ and for $\det A=1$, the fixed locus is the image
of the restriction map from the character variety of $M_A$
\cite[Lemma 11]{TillmannYao2025AGT}, every component of that variety which
contains an irreducible character is one-dimensional
\cite[Proposition 14]{TillmannYao2025AGT}, and the reducible level $\kappa=4$
contains finitely many fixed points. In the examples computed below, no curve
component is contained in a level, so each of them contributes to many levels
at once; the sequel \cite{Ueki-F2byZ-3-arXiv} takes up the general statement
that $\kappa$ is finite on the fixed locus. The reducible level
$\kappa=4$ contains at most $2T$ fixed points, the same number for both
classes (\cref{prop:cayley}).

For good $q$,
therefore,
\[
\delta(q)\;=\;\sum_{C}\#C(\F_q)\;-\;\sum_{C'}\#C'(\F_q)
\;+\;\tr\bigl(\Frob_q\mid W_{\mathrm{fin}}\bigr),
\]
where $C$, $C'$ run over the $\Frob_q$-stable geometric curve components of
the two fixed loci and $W_{\mathrm{fin}}$ is the difference of the
permutation Galois modules of the finite parts. We write $W$ for the virtual
Galois representation whose trace at $\Frob_q$ is $\delta(q)$; it has a
component layer, a layer carried by the curves themselves, and the finite
layer $W_{\mathrm{fin}}$. The first and the last are governed by Artin
representations: the number of $\Frob_q$-stable components is the
trace of $\Frob_q$ on the permutation module of components, and
$\#C(\F_q)=q+O(\sqrt q)$ on each stable component.

\subsubsection{Three examples}

For the pairs of \cref{sec:puzzle} and of \cref{ex:fake}(2) we have
decomposed the fixed loci completely, by primary decomposition in
\textsc{Singular} \cite{DGPS-Singular,GianniTragerZacharias1988JSC}, and the
structure is then visible exactly. For the pair of \cref{sec:puzzle}
($D=60$) the primary decomposition over $\Q$ gives one curve in each locus:
\begin{align*}
\Fix\sigma_A&=\{\,x=z,\ y\,(x^4-4x^2+2)=x^4-3x^2\,\},\\
\Fix\sigma_B&=\{\,yz=2x,\ y\,(x^2-x-1)=z\,(x-1)\,\}.
\end{align*}
The first is a rational curve, a graph over the $x$-line with the four points
$x^4-4x^2+2=0$ removed; these are the roots $2\cos(\pi/8)$ and its conjugates,
so they lie in $\F_q$ exactly when $q\equiv\pm1\bmod16$.

The second is a curve
of genus $1$ with rational points, hence an elliptic curve $E$. Eliminating
$x$ by the first equation and solving the second for $z$ presents it as the
double cover
\[
w^2=(y^2-2)(5y^2-2)
\]
of the $y$-line, and $E$ is isomorphic over $\Q$ to $y^2=(x-3)(x^2-5)$, of
discriminant $2^{10}\cdot5$, with bad reduction only at $2$ and $5$. On the
smooth model we remove five points. Two of them lie over $y=\infty$, and they
are rational exactly when $5$ is a square modulo $q$. Two of them satisfy
$y^2=2$, and they are rational exactly when $2$ is a square modulo $q$. The
fifth is one of the two points over $y=0$.

This gives, for $q\ge7$,
\begin{align*}
\#\Fix\sigma_q(A)&=q-4\cdot[q\equiv\pm1\bmod 16],\\
\#\Fix\sigma_q(B)&=q-a_q(E)-\Bigl(1+\Bigl(\tfrac{2}{q}\Bigr)\Bigr)-\Bigl(1+\Bigl(\tfrac{5}{q}\Bigr)\Bigr),
\end{align*}
where $a_q(E)=q+1-\#E(\F_q)$; an exhaustive count confirms this for
$7\le q\le61$. Thus
\[
\delta(q)=a_q(E)+\Bigl(1+\Bigl(\tfrac{2}{q}\Bigr)\Bigr)+\Bigl(1+\Bigl(\tfrac{5}{q}\Bigr)\Bigr)-4\cdot[q\equiv\pm1\bmod16]
\]
is the sum of a weight-two coefficient and four Dirichlet characters. Indeed,
$4\cdot[q\equiv\pm1\bmod16]=1+\bigl(\tfrac{2}{q}\bigr)+\psi(q)+\overline{\psi}(q)$
for the two characters $\psi,\overline{\psi}$ of conductor $16$ and order $4$,
so the character of conductor $8$ cancels and
$\delta(q)=a_q(E)+1+\bigl(\tfrac{5}{q}\bigr)-\psi(q)-\overline{\psi}(q)$: the
trivial character, the character of conductor $5$, and the two of conductor
$16$, none of them the character of $K$. The curve layer is here an elliptic
curve, whose automorphy is the modularity theorem, and the component layer is
cyclotomic. Here the pair is detected at $q=5$, although
$\delta(3)=\delta(5)=0$ and $q=7$ is the first prime with
$\delta(q)\ne0$, because detection uses the whole cycle type and not only the
fixed points.

For the pair of \cref{ex:fake}(2), with $D=40$, both loci are unions of
rational curves and points. Here $\#\Fix\sigma_q(A)=2q+3$ and
$\#\Fix\sigma_q(B)=q+2$, so that $\delta(q)=q+1$ for $q\ge5$.

Trace $38$ ($D=1440$) shows the component layer with a nontrivial Galois
action. The four classes with multiplicator ring of discriminant $1440$ have
automorph words $LR^{36}$, $L^4R^9$, $LR^2L^4R^2$, and $LR^3LR^6$, and the
fixed locus of the second one contains the three lines cut out by $y=0$ and
$x^3-3x+1=0$. The leading coefficient of $\#\Fix\sigma_q$ for that class is
therefore $6$ when $q\equiv\pm1\bmod 9$ and $3$ otherwise, as an exhaustive
count for $q\le199$ confirms.

The field that governs the components is thus $\Q(\zeta_9)^+$, and not a ring
class field of $\Q(\sqrt D)$. The same holds for every component we have
decomposed. The equations that cut them out are the minimal polynomials of
$\zeta+\zeta^{-1}$ for roots of unity $\zeta$, and the loci are those on which
some word of $F_2$ acquires finite order under the representation. For a
two-block class $L^uR^v$ this is immediate from \cref{lem:fiber}: if
$N(\xi)^v=I$ and $N(\eta)^u=I$ then $\sigma_q(R)^v$ and $\sigma_q(L)^u$ fix the line
$\{x=\xi,\,y=\eta\}$ pointwise, and $\xi,\eta$ are of the form
$\zeta+\zeta^{-1}$ by the shape of the characteristic polynomial of $N$. We
expect the same to hold in general, so that the components are defined over
totally real abelian fields and the component layer of $W$ is a sum of
Dirichlet characters. We study the general case in
\cite{Ueki-F2byZ-3-arXiv}. The two curves of the $D=60$ example, of genus $0$
and $1$, are the fixed loci of the two-block classes $(u,v)=(1,6)$ and $(2,3)$
of \cref{sec:twoblock}. On the component layer, hypothesis \textup{(i)} of the list below reduces
to a congruence, and hypothesis \textup{(ii)} to class field theory.

\subsubsection{The conditional bound}

Two things are needed for a bound of the shape $(\log D)^2$.
\begin{enumerate}[label=\textup{(\roman*)}]
\item The nonvanishing $W\ne0$.
\item GRH, for the number fields that appear in the argument below.
\end{enumerate}
Neither the automorphy of $W$ nor a bound on its conductor is needed. The
argument is the one by which Serre bounds the first prime at which two
elliptic curves over $\Q$ have different traces of Frobenius
\cite[\S8.3, Th\'eor\`eme 21]{Serre1981PMIHES}, and we sketch it in the
present setting.

Write $W=W^{+}-W^{-}$ with $W^{\pm}$ genuine $\ell$-adic
representations, and let $d$ denote the sum of their ranks. Let $S$ be a finite
set of primes, containing the divisors of $2D$, outside which the fixed loci
have good reduction, so that $W$ is unramified outside $S\cup\{\ell\}$ and
$\tr(\Frob_q\mid W)=\delta(q)$ for $q\notin S\cup\{\ell\}$; put
$N=\prod_{r\in S}r$. Let $q_0$ denote the least prime outside $S$ with
$\delta(q_0)\ne0$, which exists under \textup{(i)} by the Chebotarev density
theorem. Since $|\delta(q_0)|\le q_0^{3}$, there is a prime
$\ell\nmid\delta(q_0)$ with $\ell\ll\log q_0$. Reduce $W^{+}$ and $W^{-}$
modulo $\ell$ along Galois-stable lattices. The two reductions together
define a Galois extension $E/\Q$, unramified outside $S\cup\{\ell\}$, whose
group is a subgroup of $\GL_{d^{+}}(\F_\ell)\times\GL_{d^{-}}(\F_\ell)$ and
has order $n\le\ell^{d^2}$. The Frobenius of $q_0$ lies in the conjugacy
class $C$ of a pair $(s,s')$ with $\tr s\ne\tr s'$ in $\F_\ell$.

Under
\textup{(ii)}, Serre's Th\'eor\`eme 6 \cite[\S2.5]{Serre1981PMIHES}, which
he deduces from the effective Chebotarev theorem of Lagarias--Odlyzko
\cite{LagariasOdlyzko1977}, gives a prime $p\notin S\cup\{\ell\}$ with
$\Frob_p\in C$ and
\[
p\;\le\;c\,n^{2}\Bigl(\log n+\sum_{r\in S\cup\{\ell\}}\log r\Bigr)^{2}
\]
for an absolute constant $c$. Then $\delta(p)\not\equiv0\pmod\ell$, so
$\delta(p)\ne0$, and $q_0\le p$ by the choice of $q_0$. Inserting
$n\le\ell^{d^2}$ and $\ell\ll\log q_0$ and solving for $q_0$ gives
\[
q_0\;\le\;c(d)\,(\log N)^{2}\,(\log\log 2N)^{2d^{2}}.
\]
We expect $S$ to consist of the primes dividing $2D$; then
$\log N\le\log 2D$, and the least detecting prime is at most
$c(d)(\log D)^{2}(\log\log D)^{2d^2}$.

In the $D=60$ example, \textup{(i)} holds because the two curve layers have
different genus. In general we have no method that decides \textup{(i)} from
the two words; the certificate that two fixed loci differ is a witness prime,
and whether every genuine pair has one is the finiteness of $p_{\min}$
(\cref{def:pmin}). When the component layers and the genera agree,
\textup{(i)} asks whether two explicit curves over $\Q$ have non-isogenous
Jacobians.

The constant $c(d)$ depends on the rank $d$ of $W$, that is, on the number of
components of the fixed loci and on the genera of their curves. How these
grow with $D$ is a question about the fixed curves, and the sequel
\cite{Ueki-F2byZ-3-arXiv} takes it up for the two-block classes.

Both \textup{(i)} and \textup{(ii)} are open in general. \cref{conj:effective}
is the analogue of Linnik's theorem in this setting, and the experiments of
\cref{sec:records} are its evidence. Even the qualitative statement behind
(i) is open, namely that every genuine pair is detected by \emph{some} prime:
\cref{thm:frame} guarantees a finite group that receives different numbers of
homomorphisms from the two groups, and \cref{rem:notcount} explains why this
is not a prime.

\section{Outlook}\label{sec:outlook}

\begin{proposition}[(Conjugacy reflection)]\label{conj:reflection}
The inclusion $\wh{\GL}_2\Z\hookrightarrow\Out(\wh{F_2})$ reflects conjugacy
of elements of $\GL_2\Z$: if $A,B\in\GL_2\Z$ are conjugate in
$\Out(\wh{F_2})$, then they are conjugate in $\GL_2\Z$.
\end{proposition}

\begin{proof}
Let $\varphi_A,\varphi_B\in\Aut(F_2)$ lift $A$ and $B$, and suppose that
$\psi\varphi_A\psi^{-1}=c_w\circ\varphi_B$ for some $\psi\in\Aut(\wh{F_2})$
and $w\in\wh{F_2}$, where $c_w$ denotes conjugation by $w$. Then $\psi$
extends to an isomorphism $\wh{\Gamma}_A\to\wh{\Gamma}_B$ that sends $t$ to
$w\,t$. If $A$ is not Anosov, then $B$ is conjugate to $A$ in $\GL_2\Z$ by
\cite[Theorem 3.1]{BridsonReidWilton2017}. If $A$ is Anosov, then
$\Gamma_A\cong\Gamma_B$ by \cref{thm:frame}, so $A$ is conjugate to $B$ or to
$B^{-1}$ in $\GL_2\Z$. In the second case $A$ is conjugate to $A^{-1}$ in $\Out(\wh{F_2})$, and it remains to show that $A$ is then conjugate to $A^{-1}$ in $\GL_2\Z$. The action on the abelianization of $\wh{F_2}$ maps $\Out(\wh{F_2})$ to $\GL_2\hZ$, so $\tr A=\tr A^{-1}$. If $\det A=-1$, then $\tr A^{-1}=-\tr A$, hence $\tr A=0$, and $A$ is not Anosov. Therefore $\det A=1$, and $\Gamma_A$ is a lattice in $\PSL_2\C$.

So let $\psi\varphi_A\psi^{-1}=c_w\circ\varphi_A^{-1}$
with $\psi\in\Aut(\wh{F_2})$ and $w\in\wh{F_2}$. The map $\Psi$ that
restricts to $\psi$ on $\wh{F_2}$ and sends $t$ to $w\,t^{-1}$ is an
automorphism of $\wh{\Gamma}_A$: the relation $txt^{-1}=\varphi_A(x)$ is
preserved, because
$\Psi(t)\psi(x)\Psi(t)^{-1}=w\,\varphi_A^{-1}(\psi(x))\,w^{-1}
=\psi(\varphi_A(x))$, so $\Psi$ is a homomorphism, and it is bijective
because it restricts to the automorphism $\psi$ of $\wh{F_2}$ and induces
$-1$ on the quotient $\wh{\Gamma}_A/\wh{F_2}=\hZ$. By \cite[Theorem 1.6]{Xu2026-fullrigidity-arXiv}, every automorphism of $\wh{\Gamma}_A$ is the completion of an automorphism of
$\Gamma_A$ followed by an inner automorphism; write
$\Psi=\mathrm{Inn}(u)\circ\wh{f}$ with $f\in\Aut(\Gamma_A)$. Since
$b_1(\Gamma_A)=1$, the subgroup $F_2$ is the kernel of the surjection
$\Gamma_A\to\Z$, which is unique up to sign, so $f$ preserves $F_2$ and
induces a sign $\varepsilon$ on $\Gamma_A/F_2=\Z$. The automorphism $\Psi$
induces $-1$ on $\wh{\Gamma}_A/\wh{F_2}=\hZ$ and $\mathrm{Inn}(u)$ induces
the identity, so $\varepsilon=-1$. Hence $f(t)=v\,t^{-1}$ with $v\in F_2$, and
$g=f|_{F_2}\in\Aut(F_2)$ satisfies $g\varphi_Ag^{-1}=c_v\circ\varphi_A^{-1}$,
which says that $A$ is conjugate to $A^{-1}$ in $\Out(F_2)=\GL_2\Z$.
\end{proof}

The proposition was stated as a conjecture in earlier versions of this paper;
the case that it left open, an Anosov $A$ conjugate to $A^{-1}$ in
$\Out(\wh{F_2})$, is settled by the statement on outer automorphism groups in
\cite{Xu2026-fullrigidity-arXiv}.

Between the congruence layer and the full profinite completion sits the
collection of homology groups of all finite covers, without their non-abelian
labels. This layer distinguishes the examples of this paper at small index.
Among the abelianizations of the subgroups of index $3$, the group
$\Z\oplus(\Z/2\Z)^2\oplus\Z/9\Z$ occurs only for $\Gamma_A$ and the group
$\Z^2\oplus\Z/2\Z$ only for $\Gamma_B$, for the pair of \cref{sec:puzzle}.
For the pair of \cref{ex:fake}(2), the group
$\Z\oplus\Z/2\Z\oplus(\Z/3\Z)^2$ occurs only for $\Gamma_{A'}$ and the group
$\Z^2\oplus(\Z/2\Z)^2$ only for $\Gamma_{B'}$, again at index $3$. The pair of
\cref{rem:sign} is distinguished at index $4$.

\begin{question}\label{q:middle}
Do the homology groups of the subgroups of finite index distinguish every
genuine pair, and if so, is the least index that is needed bounded in terms
of $D$? Or are the non-abelian labels essential in general?
\end{question}

\begin{question}\label{q:count}
Is there a finite group, or a finite family of finite groups, whose numbers
of homomorphisms from the cyclic covers $\Gamma_{A^k}$, $k\ge1$, recover the
cycle type of $\sigma_q(A)$ on $\F_q^3$ (\cref{rem:notcount})?
\end{question}

Some data on the dependence on splitting: the group $S_4\cong\PGL_2\F_3$ fails to detect the pair at $T=102$ of \cref{sec:provable}, where $3$ is inert, and $A_5\cong\PSL_2\F_5$ fails to detect the pair at $T=258$, where $5$ ramifies.
The group $\PGL_2\F_7$ detects every genuine pair with $\det A=1$, $T\le4000$, and $c_f=\#\Pic(O_f)\le12$; in this range the least value of $c_f$ at which it fails is $14$, at $T=336$. The sequels announced in \cref{sec:context} take up the
systematic statistics of detection: which primes detect which pairs, the
special role of ambiguous classes, and the growth of $p_{\min}$ in families.

Finally, the $1$-cycles of $\sigma_q(A)$ at the level $\kappa=0$ have a meaning
of their own: they are the $\F_q$-points of the parabolic locus of the relative
character variety fixed by the monodromy, and by Chebotarev their average count
over $q$ computes the number of Galois orbits of fixed parabolic
characters. This is the certification layer of a rigidity program in the
direction of \cite{BridsonMcReynoldsReidSpitler2020}.

\subsection*{Acknowledgements}
The author is grateful to Tamunonye Cheetham-West, Biao Ma, and Youheng Yao for valuable discussions, and to Xiaoyu Xu, whose observation prompted \cref{rem:brw}.
The author also thanks Liam Hanany and Yuya Matsumoto for useful comments on a draft of this paper, and Kennichi Sugiyama for pointing out the relation to the work of Hirzebruch and Zagier on Hilbert modular surfaces (see \cref{rem:minuscf}).
The author has been partially supported by JSPS KAKENHI Grant Number JP23K12969.

\subsection*{Software and data}
The numerical experiments of this paper use \textsc{GAP} \cite{GAP4} and
\textsc{Singular} \cite{DGPS-Singular}, together with code written for the
purpose in Python; the code and the data are in the repository named in
\cref{sec:organization}.

\subsection*{AI Declaration}
This work was conducted as the author's first attempt at active collaboration with AI assistants.
Around May 2026 the author learned the Latimer--MacDuffee correspondence in conversations with Grok (xAI) and Gemini (Google), and learned there that a computer program can distinguish an individual pair of groups by counting homomorphisms to finite groups.
After Xu's theorem appeared in August 2026, the author worked with Claude (Anthropic; models Opus 5 and 5.5 and Fable 5, 5.1, and 5.2) on the formulation of statements and of proofs, on the code for the numerical experiments, and on the drafting of the text.
Everything so obtained has been verified independently by the author, who takes full responsibility for the contents of this paper.

\bibliographystyle{amsalpha}
\bibliography{ju_F2byZa_arXiv.bbl}

\newcommand{\etalchar}[1]{$^{#1}$}
\providecommand{\noopsort}[1]{}\providecommand{\cyr}{}\providecommand{\mathscr}{\mathcal}
\providecommand{\bysame}{\leavevmode\hbox to3em{\hrulefill}\thinspace}
\providecommand{\MR}{\relax\ifhmode\unskip\space\fi MR }
\providecommand{\MRhref}[2]{%
  \href{http://www.ams.org/mathscinet-getitem?mr=#1}{#2}
}
\providecommand{\href}[2]{#2}
\begin{thebibliography}{CMUY26}

\bibitem[Asa01]{Asada2001JPAA}
Mamoru Asada, \emph{The faithfulness of the monodromy representations
  associated with certain families of algebraic curves}, J. Pure Appl. Algebra
  \textbf{159} (2001), no.~2-3, 123--147. \MR{1828935}

\bibitem[Ati87]{Atiyah1987MA}
Michael Atiyah, \emph{The logarithm of the {D}edekind {$\eta$}-function}, Math.
  Ann. \textbf{278} (1987), no.~1-4, 335--380. \MR{909232}

\bibitem[Bac65]{Bachmuth1965TAMS}
Seymour Bachmuth, \emph{Automorphisms of free metabelian groups}, Trans. Amer.
  Math. Soc. \textbf{118} (1965), 93--104. \MR{180597}

\bibitem[Bar91]{Baragar1991PhDthesis}
Arthur Baragar, \emph{The {M}arkoff equation and equations of {H}urwitz}, Ph.D.
  thesis, Brown University, 1991, p.~164. \MR{2686830}

\bibitem[BE16]{BenEzra2016GGD}
David El-Chai Ben-Ezra, \emph{The congruence subgroup problem for the free
  metabelian group on two generators}, Groups Geom. Dyn. \textbf{10} (2016),
  no.~2, 583--599. \MR{3513109}

\bibitem[BER11]{BuxErshovRapinchuk2011}
Kai-Uwe Bux, Mikhail~V. Ershov, and Andrei~S. Rapinchuk, \emph{The congruence
  subgroup property for {${\rm Aut}\,F_2$}: a group-theoretic proof of
  {A}sada's theorem}, Groups Geom. Dyn. \textbf{5} (2011), no.~2, 327--353.
  \MR{2782176}

\bibitem[BGS16]{BourgainGamburdSarnak2016CRM}
Jean Bourgain, Alexander Gamburd, and Peter Sarnak, \emph{Markoff triples and
  strong approximation}, C. R. Math. Acad. Sci. Paris \textbf{354} (2016),
  no.~2, 131--135. \MR{3456887}

\bibitem[BGS26]{BourgainGamburdSarnak2026JAMS}
\bysame, \emph{Strong approximation and {D}iophantine properties of {M}arkoff
  triples}, J. Amer. Math. Soc. \textbf{39} (2026), no.~1, 177--204.
  \MR{4969358}

\bibitem[BMRS20]{BridsonMcReynoldsReidSpitler2020}
Martin~R. Bridson, David~B. McReynolds, Alan~W. Reid, and Ryan Spitler,
  \emph{Absolute profinite rigidity and hyperbolic geometry}, Ann. of Math. (2)
  \textbf{192} (2020), no.~3, 679--719. \MR{4172619}

\bibitem[BMV07]{BogopolskiMartinoVentura2007CA}
Oleg Bogopolski, Armando Martino, and Enric Ventura, \emph{The automorphism
  group of a free-by-cyclic group in rank 2}, Comm. Algebra \textbf{35} (2007),
  no.~5, 1675--1690. \MR{2317637}

\bibitem[BR10]{BouRabee2010JAlg}
Khalid Bou-Rabee, \emph{Quantifying residual finiteness}, J. Algebra
  \textbf{323} (2010), no.~3, 729--737. \MR{2574859}

\bibitem[BR20]{BridsonReid2020AMS}
Martin~R. Bridson and Alan~W. Reid, \emph{Profinite rigidity, fibering, and the
  figure-eight knot}, What's next?---the mathematical legacy of {W}illiam {P}.
  {T}hurston, Ann. of Math. Stud., vol. 205, Princeton Univ. Press, Princeton,
  NJ, 2020, pp.~45--64. \MR{4205635}

\bibitem[BR22]{BridsonReid2022Michigan}
\bysame, \emph{Profinite rigidity, {K}leinian groups, and the cofinite {H}opf
  property}, Michigan Math. J. \textbf{72} (2022), 25--49. \MR{4460248}

\bibitem[Bro25]{Brown2025RNT}
Colby~Austin Brown, \emph{An almost linear time algorithm testing whether the
  {M}arkoff graph modulo {$p$} is connected}, Res. Number Theory \textbf{11}
  (2025), no.~1, Paper No. 6, 20. \MR{4836745}

\bibitem[BRW17]{BridsonReidWilton2017}
Martin~R. Bridson, Alan~W. Reid, and Henry Wilton, \emph{Profinite rigidity and
  surface bundles over the circle}, Bull. Lond. Math. Soc. \textbf{49} (2017),
  no.~5, 831--841. \MR{3742450}

\bibitem[Bue89]{Buell1989book}
Duncan~A. Buell, \emph{Binary quadratic forms}, Springer-Verlag, New York,
  1989, Classical theory and modern computations. \MR{1012948}

\bibitem[{Cam}25]{CamposVargas2025-arXiv}
Jo{\~a}o {Campos-Vargas}, \emph{{M}arkoff triples and generating pairs of
  {${\rm SL}_2(\mathbb{F}_p)$}}, preprint. arXiv:2508.21671, 2025.

\bibitem[CD17]{ChenDeligne2017arXiv}
William~Yun Chen and Pierre Deligne, \emph{Arithmetic monodromy actions on
  pro-metabelian fundamental groups of once-punctured elliptic curves},
  preprint. arXiv:1710.05532, 2017.

\bibitem[CGMP20]{CerbuGuntherMageePeilen2020JNT}
Alois Cerbu, Elijah Gunther, Michael Magee, and Luke Peilen, \emph{The cycle
  structure of a {M}arkoff automorphism over finite fields}, J. Number Theory
  \textbf{211} (2020), 1--27. \MR{4074547}

\bibitem[Che18]{Chen2018MathAnn}
William~Yun Chen, \emph{Moduli interpretations for noncongruence modular
  curves}, Math. Ann. \textbf{371} (2018), no.~1-2, 41--126. \MR{3788845}

\bibitem[Che24]{Chen2024AnnMath}
William~Y. Chen, \emph{Nonabelian level structures, {N}ielsen equivalence, and
  {M}arkoff triples}, Ann. of Math. (2) \textbf{199} (2024), no.~1, 301--443.
  \MR{4681147}

\bibitem[CLT25]{ChenLubotzkyTiep2025RLMA}
William~Y. Chen, Alexander Lubotzky, and Pham~Huu Tiep, \emph{Non-congruence
  presentations of finite simple groups}, Atti Accad. Naz. Lincei Rend. Lincei
  Mat. Appl. \textbf{36} (2025), no.~3, 445--483. \MR{5048958}

\bibitem[CLT26]{ChenLubotzkyTiep2026CMH}
\bysame, \emph{Finite simple characteristic quotients of the free group of rank
  2}, Comment. Math. Helv. \textbf{101} (2026), no.~2, 305--344. \MR{5042351}

\bibitem[CMUY26]{CheethamWestMaUekiYao-taut}
Tamunonye {Cheetham-West}, Biao Ma, Jun Ueki, and Youheng Yao, \emph{Taut
  polynomials from finite quotients of fibered hyperbolic 3-manifold groups},
  preprint. arXiv:2606.21039, 2026.

\bibitem[Con12]{ConradK2012matrixconj}
Keith Conrad, \emph{Ideal classes and matrix conjugation over $\mathbb{Z}$},
  unpublished notes,
  \url{https://kconrad.math.uconn.edu/blurbs/gradnumthy/matrixconj.pdf}, 2012.

\bibitem[CRS97]{CorralesRodriganezSchoof1997JNT}
Capi Corrales-Rodrig{\'a}{\~n}ez and Ren{\'e} Schoof, \emph{The support problem
  and its elliptic analogue}, J. Number Theory \textbf{64} (1997), no.~2,
  276--290. \MR{1453213}

\bibitem[dCIL22]{deCourcyIrelandLee2022ExpMath}
Matthew de~Courcy-Ireland and Seungjae Lee, \emph{Experiments with the
  {M}arkoff surface}, Exp. Math. \textbf{31} (2022), no.~3, 814--829.
  \MR{4477406}

\bibitem[DFPR82]{DixonFormanekPolandRibes1982JPAA}
John~D. Dixon, Edward~W. Formanek, John~C. Poland, and Luis Ribes,
  \emph{Profinite completions and isomorphic finite quotients}, J. Pure Appl.
  Algebra \textbf{23} (1982), no.~3, 227--231. \MR{644274}

\bibitem[DGPS24]{DGPS-Singular}
Wolfram Decker, Gert-Martin Greuel, Gerhard Pfister, and Hans Sch\"onemann,
  \emph{{\sc Singular} 4-4-0 --- {A} computer algebra system for polynomial
  computations}, \url{https://www.singular.uni-kl.de}, 2024.

\bibitem[Dye79]{Dyer1979JLMS}
Joan~L. Dyer, \emph{Separating conjugates in free-by-finite groups}, J. London
  Math. Soc. (2) \textbf{20} (1979), no.~2, 215--221. \MR{551447}

\bibitem[EFL{\etalchar{+}}25]{EddyFuchsLitmanMartinTripeny2025PLMS}
Jillian Eddy, Elena Fuchs, Matthew Litman, Daniel~E. Martin, and Nico Tripeny,
  \emph{Connectivity of {M}arkoff mod-p graphs and maximal divisors}, Proc.
  Lond. Math. Soc. (3) \textbf{130} (2025), no.~2, Paper No. e70027, 37.
  \MR{4866040}

\bibitem[Fal83]{Faltings1983Invent-Finiteness}
Gerd Faltings, \emph{Endlichkeitss\"atze f\"ur abelsche {V}ariet\"aten \"uber
  {Z}ahlk\"orpern}, Invent. Math. \textbf{73} (1983), no.~3, 349--366.
  \MR{718935}

\bibitem[Fun13]{Funar2013GT}
Louis Funar, \emph{Torus bundles not distinguished by {TQFT} invariants}, Geom.
  Topol. \textbf{17} (2013), no.~4, 2289--2344, With an appendix by Funar and
  Andrei Rapinchuk. \MR{3109869}

\bibitem[Gol03]{Goldman2003GT}
William~M. Goldman, \emph{The modular group action on real {${\rm
  SL}(2)$}-characters of a one-holed torus}, Geom. Topol. \textbf{7} (2003),
  443--486. \MR{2026539}

\bibitem[Goo53]{Good1953Biometrika}
Irving~J. Good, \emph{The population frequencies of species and the estimation
  of population parameters}, Biometrika \textbf{40} (1953), 237--264.
  \MR{61330}

\bibitem[Gro75]{Grossman1974JLMS}
Edna~K. Grossman, \emph{On the residual finiteness of certain mapping class
  groups}, J. London Math. Soc. (2) \textbf{9} (1974/75), 160--164. \MR{405423}

\bibitem[GTZ88]{GianniTragerZacharias1988JSC}
Patrizia Gianni, Barry Trager, and Gail Zacharias, \emph{Gr\"obner bases and
  primary decomposition of polynomial ideals}, J. Symbolic Comput. \textbf{6}
  (1988), no.~2-3, 149--167, Computational aspects of commutative algebra.
  \MR{988410}

\bibitem[Han25]{Hanany2025YangBaxter-arXiv}
Liam Hanany, \emph{The {Y}ang--{B}axter equation and characteristic finite
  simple quotients of the free group of rank 2}, preprint. arXiv:2510.03210,
  October 2025.

\bibitem[Han26]{Hanany2026regularity-arXiv}
\bysame, \emph{Regularity of profinite isomorphisms of hyperbolic 3-manifolds},
  preprint. arXiv:2607.04530, July 2026.

\bibitem[Hir73]{Hirzebruch1973EM}
Friedrich E.~P. Hirzebruch, \emph{Hilbert modular surfaces}, Enseign. Math. (2)
  \textbf{19} (1973), 183--281. \MR{393045}

\bibitem[HK23]{HughesKudlinska2023FBC1-arXiv}
Sam Hughes and Monika Kudlinska, \emph{On profinite rigidity amongst
  free-by-cyclic groups {I}: the generic case}, preprint. arXiv:2303.16834,
  2023.

\bibitem[HL26]{HananyLubotzky2026ArchMath}
Liam Hanany and Alexander Lubotzky, \emph{Characteristic subgroup growth},
  Arch. Math. (Basel) (2026), arXiv:2510.04150.

\bibitem[Hor75]{Horowitz1975TransAMS}
Robert~D. Horowitz, \emph{Induced automorphisms on {F}ricke characters of free
  groups}, Trans. Amer. Math. Soc. \textbf{208} (1975), 41--50. \MR{369540}

\bibitem[KN26]{KingsburyNeuschotz2026-arXiv}
Nathaniel Kingsbury-Neuschotz, \emph{Strong approximation for the relative
  character variety of the four-times punctured sphere}, preprint.
  arXiv:2603.04096, 2026.

\bibitem[KSV11]{KimingSchuttVerrill2011JLMS}
Ian Kiming, Matthias Sch\"utt, and Helena~A. Verrill, \emph{Lifts of projective
  congruence groups}, J. Lond. Math. Soc. (2) \textbf{83} (2011), no.~1,
  96--120. \MR{2763946}

\bibitem[Lin44]{Linnik1944RM-lp1}
Yuri~V. Linnik, \emph{On the least prime in an arithmetic progression. {I}.
  {T}he basic theorem}, Rec. Math. [Mat. Sbornik] N.S. \textbf{15/57} (1944),
  139--178. \MR{12111}

\bibitem[Liu23]{YiLiu2023Invent}
Yi~Liu, \emph{Finite-volume hyperbolic 3-manifolds are almost determined by
  their finite quotient groups}, Invent. Math. \textbf{231} (2023), no.~2,
  741--804. \MR{4542705}

\bibitem[Liu25]{YiLiu2025Peking}
\bysame, \emph{Finite quotients, arithmetic invariants, and hyperbolic volume},
  Peking Math. J. \textbf{8} (2025), no.~1, 143--189. \MR{4870949}

\bibitem[LLM17]{LawtonLouderMcReynolds2017GGD}
Sean Lawton, Larsen Louder, and David~B. McReynolds, \emph{Decision problems,
  complexity, traces, and representations}, Groups Geom. Dyn. \textbf{11}
  (2017), no.~1, 165--188. \MR{3641838}

\bibitem[LM33]{LatimerMacDuffee1933}
Claiborne~G. Latimer and Cyrus~C. MacDuffee, \emph{A correspondence between
  classes of ideals and classes of matrices}, Ann. of Math. (2) \textbf{34}
  (1933), no.~2, 313--316. \MR{1503108}

\bibitem[LO77]{LagariasOdlyzko1977}
Jeffrey~C. Lagarias and Andrew~M. Odlyzko, \emph{Effective versions of the
  {C}hebotarev density theorem}, Algebraic number fields: {$L$}-functions and
  {G}alois properties ({P}roc. {S}ympos., {U}niv. {D}urham, {D}urham, 1975),
  Academic Press, London-New York, 1977, pp.~409--464. \MR{447191}

\bibitem[Mac69]{Macbeath1969NT}
Alexander~M. Macbeath, \emph{Generators of the linear fractional groups},
  Number {T}heory ({P}roc. {S}ympos. {P}ure {M}ath., {V}ol. {XII}, {H}ouston,
  {T}ex., 1967), Amer. Math. Soc., Providence, RI, 1969, pp.~14--32.
  \MR{262379}

\bibitem[Mar25a]{Martin2025-MarkoffNielsen-arXiv}
Daniel~E. Martin, \emph{{M}arkoff triples and {N}ielsen equivalence in {${\rm
  SL}_2(\mathbb{F}_p)$}}, preprint. arXiv:2510.07577, 2025.

\bibitem[Mar25b]{Martin2025Invent}
\bysame, \emph{A new proof of {C}hen's theorem for {M}arkoff graphs}, Invent.
  Math. \textbf{241} (2025), no.~2, 623--626. \MR{4929652}

\bibitem[MP18]{MeiriPuder2018Duke}
Chen Meiri and Doron Puder, \emph{The {M}arkoff group of transformations in
  prime and composite moduli}, Duke Math. J. \textbf{167} (2018), no.~14,
  2679--2720, With an appendix by Dan Carmon. \MR{3859362}

\bibitem[MW13]{McCulloughWanderley2013Glasgow}
Darryl McCullough and Marcus Wanderley, \emph{Nielsen equivalence of generating
  pairs of {${\rm SL}(2,q)$}}, Glasg. Math. J. \textbf{55} (2013), no.~3,
  481--509. \MR{3084656}

\bibitem[Ner20]{Nery2020CA}
Genildo de~Jesus Nery, \emph{Profinite genus of fundamental groups of torus
  bundles}, Comm. Algebra \textbf{48} (2020), no.~4, 1567--1576. \MR{4079327}

\bibitem[Neu99]{Neukirch}
J{\"u}rgen Neukirch, \emph{Algebraic number theory}, Grundlehren der
  Mathematischen Wissenschaften [Fundamental Principles of Mathematical
  Sciences], vol. 322, Springer-Verlag, Berlin, 1999, Translated from the 1992
  German original and with a note by Norbert Schappacher, With a foreword by G.
  Harder. \MR{1697859}

\bibitem[Rei18]{Reid2018ProcICM}
Alan~W. Reid, \emph{Profinite rigidity}, Proceedings of the {I}nternational
  {C}ongress of {M}athematicians ---{R}io de {J}aneiro 2018. {V}ol. {II}.
  {I}nvited lectures, World Sci. Publ., Hackensack, NJ, 2018, pp.~1193--1216.
  \MR{3966805}

\bibitem[Sak12]{Sakuma-RIMS2011}
Makoto Sakuma, \emph{Problem session}, Geometric and analytic approaches to
  representations of a group and representation spaces, 2011, RIMS
  K\^{o}ky\^{u}roku, no. 1777, Res. Inst. Math. Sci. (RIMS), Kyoto, February
  2012, pp.~110--112.

\bibitem[Sar07]{Sarnak2007ANT}
Peter Sarnak, \emph{Reciprocal geodesics}, Analytic number theory, Clay Math.
  Proc., vol.~7, Amer. Math. Soc., Providence, RI, 2007, pp.~217--237.
  \MR{2362203}

\bibitem[Ser81]{Serre1981PMIHES}
Jean-Pierre Serre, \emph{Quelques applications du th\'eor\`eme de densit\'e{}
  de {C}hebotarev}, Inst. Hautes \'Etudes Sci. Publ. Math. (1981), no.~54,
  123--201. \MR{644559}

\bibitem[Ser85]{Series1985JLMS}
Caroline Series, \emph{The modular surface and continued fractions}, J. London
  Math. Soc. (2) \textbf{31} (1985), no.~1, 69--80. \MR{810563}

\bibitem[Ser03]{Seress2003book}
\'Akos Seress, \emph{Permutation group algorithms}, Cambridge Tracts in
  Mathematics, vol. 152, Cambridge University Press, Cambridge, 2003.
  \MR{1970241}

\bibitem[Sil26]{Silverman2026NoticeAMS}
Joseph~H. Silverman, \emph{The {M}arkoff equation: past, present, future},
  Notices Amer. Math. Soc. \textbf{73} (2026), no.~5, 367--375. \MR{5061592}

\bibitem[Ste72]{Stebe1972ProcAMS}
Peter~F. Stebe, \emph{Conjugacy separability of groups of integer matrices},
  Proc. Amer. Math. Soc. \textbf{32} (1972), 1--7. \MR{289666}

\bibitem[Tau49]{Taussky1949Canad}
Olga Taussky, \emph{On a theorem of {L}atimer and {M}ac{D}uffee}, Canad. J.
  Math. \textbf{1} (1949), 300--302. \MR{30491}

\bibitem[{The}22]{GAP4}
{The GAP Group}, \emph{{\sc GAP} --- {G}roups, {A}lgorithms, and {P}rogramming,
  {V}ersion 4.12.1}, \url{https://www.gap-system.org}, 2022.

\bibitem[TY25]{TillmannYao2025AGT}
Stephan Tillmann and Youheng Yao, \emph{On the topology of character varieties
  of once-punctured torus bundles}, Algebr. Geom. Topol. \textbf{25} (2025),
  no.~9, 5389--5437. \MR{5005650}

\bibitem[Uek18]{Ueki5}
Jun Ueki, \emph{The profinite completions of knot groups determine the
  {A}lexander polynomials}, Algebr. Geom. Topol. \textbf{18} (2018), no.~5,
  3013--3030. \MR{3848406}

\bibitem[Uek21]{Ueki6}
\bysame, \emph{Profinite rigidity for twisted {A}lexander polynomials}, J.
  Reine Angew. Math. \textbf{771} (2021), 171--192. \MR{4234095}

\bibitem[Uek26a]{Ueki-F2byZ-2-arXiv}
\bysame, \emph{{\noopsort{b}}{T}he permutation group of a {M}arkoff-type
  surface over a finite field -- {E}ffective detection of
  ${F}_2$-by-$\mathbb{Z}$ groups {II} -- (tentative)}, in preparation, 2026.

\bibitem[Uek26b]{Ueki-F2byZ-3-arXiv}
\bysame, \emph{{\noopsort{c}}{T}he fixed curves of {A}nosov mapping classes on
  the {$\mathrm{SL}_2$}-character variety of the once-punctured torus --
  {E}ffective detection of ${F}_2$-by-$\mathbb{Z}$ groups {III} --
  (tentative)}, in preparation, 2026.

\bibitem[Uek26c]{Ueki2026_Code_F2byZ_effective_detection}
\bysame, \emph{Effective detection of {$F_2$}-by-{$\mathbb{Z}$} groups by their
  finite quotients: code and data},
  \url{https://doi.org/10.5281/zenodo.22160564}, 2026, Version 1.2; repository
  at \url{https://github.com/uekijun46/f2byz-effective-detection}.

\bibitem[Woh64]{Wohlfahrt1964Illinois}
Klaus Wohlfahrt, \emph{An extension of {F}. {K}lein's level concept}, Illinois
  J. Math. \textbf{8} (1964), 529--535. \MR{167533}

\bibitem[Xu25]{Xu2025regularity-arXiv}
Xiaoyu Xu, \emph{On regularity of profinite isomorphisms between cusped
  hyperbolic 3-manifolds and the {$A$}-polynomial}, preprint. arXiv:2506.21105,
  2025.

\bibitem[Xu26]{Xu2026-fullrigidity-arXiv}
\bysame, \emph{Profinite rigidity in lattices of ${{\rm PSL}}(2,\mathbb{C})$},
  preprint. arXiv:2608.07350, 2026.

\bibitem[Zag75]{Zagier1975MathAnn}
Don Zagier, \emph{A {K}ronecker limit formula for real quadratic fields}, Math.
  Ann. \textbf{213} (1975), 153--184. \MR{366877}

\bibitem[Zag77]{Zagier1977Asterisque}
\bysame, \emph{Valeurs des fonctions z\^eta des corps quadratiques r\'eels aux
  entiers n\'egatifs}, Journ\'ees {A}rithm\'etiques de {C}aen ({U}niv. {C}aen,
  {C}aen, 1976), Ast\'erisque, vol. No. 41--42, Soc. Math. France, Paris, 1977,
  pp.~135--151. \MR{441925}

\end{thebibliography}

\end{document}